\documentclass[10pt,a4paper]{article}
\usepackage[a4paper,left=22mm,right=22mm,top=22mm,bottom=22mm,headheight=13pt,headsep=6mm,footskip=11mm]{geometry}
\usepackage{amsmath,amssymb,amsthm,mathtools,mathrsfs}
\usepackage{lmodern,microtype,fancyhdr,xcolor}
\usepackage[unicode,colorlinks=true,bookmarksnumbered=true]{hyperref}
\definecolor{link}{HTML}{184260}
\hypersetup{
  pdftitle={The full spectrum of small-amplitude Stokes waves under three-dimensional perturbations},
  pdfauthor={Bing He, Junfei Cao, Huasong Xiao},
  pdfsubject={Spectral stability of small-amplitude Stokes waves under three-dimensional perturbations},
  pdfkeywords={Stokes waves, transverse instability, Bloch decomposition, McLean resonances, continuous spectrum},
  colorlinks=true,linkcolor=link,citecolor=link,urlcolor=link,bookmarksdepth=2
}
\newtheorem{theorem}{Theorem}[section]
\newtheorem{proposition}[theorem]{Proposition}
\newtheorem{lemma}[theorem]{Lemma}
\newtheorem{corollary}[theorem]{Corollary}

\numberwithin{equation}{section}
\allowdisplaybreaks[2]
\newcommand{\av}[1]{\left\langle #1\right\rangle}
\newcommand{\ee}{\varepsilon}
\newcommand{\dd}{\mathrm d}
\newcommand{\R}{\mathbb R}
\newcommand{\C}{\mathbb C}
\newcommand{\diag}{\operatorname{diag}}
\newcommand{\Id}{\mathrm{Id}}

\begin{document}
\setlength{\abovedisplayskip}{8pt plus 2pt minus 4pt}
\setlength{\belowdisplayskip}{8pt plus 2pt minus 4pt}
\title{The full spectrum of small-amplitude Stokes waves\\[3pt]
under three-dimensional perturbations}
\author{Bing He \qquad Junfei Cao \qquad Huasong Xiao\thanks{Corresponding author. E-mail: \texttt{xiaohuasong327@163.com}.}\\[5pt]
\normalsize School of Mathematics, Guangdong University of Education\\
\normalsize Guangzhou 510303, China}
\date{}
\maketitle

\begin{abstract}
We address Berti's problem $P_{3,3}$ by determining the spectrum of the pure gravity water-wave equations linearized about a small periodic Stokes wave. We work on the horizontal plane in the energy space defined by Alinhac's good unknown. At any positive depth, including infinite depth, the spectrum is purely continuous and meets each line $\Im\lambda=X$ in a closed interval of positive length centered on the imaginary axis. The half-width is locally Lipschitz, has a maximum comparable to the square of the amplitude, and satisfies two-sided exponential bounds in $\sqrt{|X|}$ at high frequency. The amplitude threshold depends only on a positive lower bound for the depth. A real determinant criterion rules out gaps. A uniform asymptotic formula for the coupling of distant Fourier modes gives positive width at every frequency. For general finite depth we verify a geometric estimate by interval arithmetic. A separate argument for all sufficiently large depths, including infinite depth, is entirely analytic.
\end{abstract}

\noindent{\small\textit{Keywords.} Stokes waves, transverse instability, Bloch decomposition, McLean resonances, continuous spectrum.}

\section{Introduction}

Berti's problem $P_{3,3}$ asks for the spectrum of the linearization about a Stokes wave under three-dimensional perturbations \cite[p.~16, Problem $P_{3,3}$]{Berti}. The wave travels in one horizontal direction. Its profile is constant along the crests, whereas the perturbations may vary in that direction. On the plane this freedom gives a continuous transverse wave number. We use it to describe every horizontal section of the spectrum, including sections arbitrarily far along the imaginary axis.

Use a time factor $e^{\lambda t}$ and write $\lambda=Y+iX=i\omega$, so $\omega=X-iY$. The growth rate is $Y$. At fixed $X$ two questions arise. Can one pass continuously from an unstable mode to zero growth without changing $X$? Is any positive growth possible at that $X$? The first question controls gaps. The second requires estimates that remain effective when the two interacting Fourier modes are very far apart.

\subsection{Resonances and the role of the transverse wave number}

Consider irrotational pure gravity waves without a background current. Set the gravitational acceleration to one and take longitudinal period $2\pi$ and still-water depth $0<h\le\infty$, with a flat bed at finite depth. At zero amplitude the wave speed is $c_0=\sqrt{\tanh h}$. In the moving frame the two frequencies at longitudinal wave number $k$ and absolute transverse wave number $\alpha$ are
\[
 c_0 k\pm d_\alpha(k),\ d_\alpha(k)=\sqrt{\varrho\tanh(h\varrho)},\ \varrho=\sqrt{k^2+\alpha^2}.
\]
At infinite depth use $d_\alpha(k)=\sqrt{\varrho}$. Periodic coefficients can couple longitudinal modes separated by an integer. A McLean resonance of order $p\ge2$ occurs when
\[
 c_0 k+d_\alpha(k)=c_0(k+p)-d_\alpha(k+p)=X.
\]
For $p=1$, monotonicity and strict concavity of $d_0$ on the positive axis give $d_\alpha(k)+d_\alpha(k+1)\ge c_0$, with equality only for $\alpha=0$ and $k\in\{-1,0\}$. Both collisions belong to the same quadruple root at zero. Even the section $X=0$ admits infinitely many candidate resonances. Taking $k=-p/2$ reduces the equation to $d_\alpha(p/2)=c_0p/2$. For large $p$ the left side increases strictly from $O(\sqrt p)$ to infinity. Its unique solution satisfies $\alpha\sim c_0^2p^2/4$. The size of the coupling at positive amplitude determines whether a collision produces growth.

McLean's computations \cite{McLean} displayed instability regions along these resonance curves. For longitudinal perturbations the analysis of Benjamin--Feir instability \cite{BM}, numerical spectra for general Floquet parameters \cite{DO} and the study of high-frequency isolas \cite{BMV,BCMV,RSY} reveal different mechanisms near and far from zero. For three-dimensional perturbations Creedon, Nguyen and Strauss \cite{CNS,CNSfinite} proved transverse instability under longitudinally co-periodic perturbations at infinite depth and at finite depth outside a finite exceptional set. Jiao, Rodrigues, Sun and Yang \cite{JRSY} proved instability at every finite depth for small waves. Their Remark~4.11 explains how varying two wave numbers produces a region of quadratic thickness near part of the imaginary axis when a second-order coefficient is nonzero.

At infinite depth Berti, Maspero and Radakovic \cite[Theorem~2.13]{BMR} analyze splitting near an entire McLean resonance curve. They fix the mode separation $p$ before choosing an amplitude threshold $\ee^{(p)}$. Positivity of each threshold leaves open whether their infimum is positive. We work on the part of each high-order curve where $\alpha$ is comparable to $p^2$. A single amplitude threshold suffices on these parts, and the intervals of $X$ they cover expand with $p$. This is why the proof does not require a nonvanishing theorem at each longitudinal endpoint.

\subsection{The operator and the main results}

Normalize the physical mean elevation to zero. Write the surface in conformal coordinates as $(Z(z),W(z))$ with $Z-z$ odd and $W$ even. The amplitude $\ee>0$ is the first cosine coefficient of $W$. By Lemma~\ref{lem:wave}, $W=\ee\cos z+O_{C^2}(\ee^2)$, and reversal of amplitude translates the profile by half a period. Thus the crest-to-trough height is $2\ee+O(\ee^3)$.

Let $f,\varphi$ be the variations of surface elevation and surface potential in physical coordinates. With $B$ the surface vertical velocity of the wave, set $g=\varphi-Bf$, Alinhac's good unknown. Use inhomogeneous Sobolev spaces on $\R^2$ and define
\[
 \mathscr E_B=\{(f,\varphi): f\in L^2,\ g\in H^{1/2}\},\ \|(f,\varphi)\|_{\mathscr E_B}^2=\|f\|_2^2+\|g\|_{H^{1/2}}^2.
\]
In the transverse coordinate $y_\perp$ write
\[
 u(z,y_\perp)=iZ'(z)f(Z(z),y_\perp),\ v(z,y_\perp)=g(Z(z),y_\perp).
\]
Here and below composition with $Z$ changes only the longitudinal coordinate. Let $\mathcal L$ be the graph closure of the time generator on Schwartz pairs $(u,v)$ in $L^2\times H^{1/2}$. Section~\ref{sec:resolvent} identifies this closure with the maximal distributional realization and proves that it generates a strongly continuous group.

After transverse Fourier transformation and longitudinal Bloch decomposition, remove $e^{i\mu z}$ with $\mu\in\R/\mathbb Z$. Each fiber acts on periodic functions on $\mathbb T=\R/(2\pi\mathbb Z)$ with normalized measure. The mode $e^{ijz}$ has wave number $k=j+\mu$. Choosing a different real representative of $\mu$ only reindexes the modes. Put $\beta=\alpha^2$ and $D_\mu=-i\partial_z+\mu$. With $c$ the wave speed set
\[
 J_0=Z'^2+W'^2,\ a=c/J_0,\ b=(1+a(aW')')/Z',\ m=a^2/b .
\]
The Dirichlet--Neumann operator $G_{\mu,\alpha}$ takes the negative derivative in downward conformal depth of the bulk extension at the surface. Its flat symbol is $\varrho\tanh(h\varrho)$, equal to $\varrho$ at infinite depth. Section~\ref{sec:phys} derives the fiber generator $iM_{\mu,\alpha}$ and scalar pencil
\[
 M_{\mu,\alpha}=\begin{pmatrix}D_\mu a&G_{\mu,\alpha}\\b&aD_\mu\end{pmatrix},\ P(\omega)=(D_\mu-\omega/a)m(D_\mu-\omega/a)-G_{\mu,\alpha}.
\]
The second row of $M_{\mu,\alpha}(u,v)=\omega(u,v)$ gives $u=b^{-1}(\omega-aD_\mu)v$, reducing the first to $P(\omega)v=0$. A frequency root $\omega$ therefore gives the generator value $i\omega$.

For $Y>0$ assign to a root in a specified fiber the order $p=\operatorname{ind}_-P(X)$, the number of negative eigenvalues of the self-adjoint pencil at $X$, counted with multiplicity. We show that this index agrees with the separation of the colliding flat modes, assigning order two to the cluster at the origin. Write $H_p(h,\ee,X)$ for the supremum of positive growth rates of this order over real fibers at $X$, with empty supremum zero. Set
\[
 \mathcal H_h(X)=\mathcal H(h,\ee;X)=\sup_{p\ge2}H_p(h,\ee,X).
\]
For $Y<0$ use the order at $-Y$ in the same fiber. Several orders may attain the supremum.

\begin{theorem}\label{th:main}
For every $h_*>0$ there exist $\ee_*,c,C>0$ such that for $h_*\le h\le\infty$, $0<\ee<\ee_*$ and every $X\in\R$, writing $L=1+\log(1/\ee)$, we have
\begin{equation}\label{eq:main}
 \sigma(\mathcal L)=\{Y+iX:X\in\R,\ |Y|\le\mathcal H_h(X)\},\ \mathcal H_h(X)=\max_{p\ge2}H_p(h,\ee,X),
\end{equation}
\begin{equation}\label{eq:two-sided}
 e^{-C L(1+\sqrt{|X|})}\le\mathcal H_h(X)\le C e^{-c L(1+\sqrt{|X|})},\ c\ee^2\le\max_X\mathcal H_h(X)\le C\ee^2 .
\end{equation}
The spectrum is purely continuous and homeomorphic to a closed strip. It equals the union of the fiber spectra over real $(\mu,\alpha)$. The same holds for the Schwartz graph closure in the original variables on $\mathscr E_B$. The half-width $\mathcal H_h$ is even and locally Lipschitz, and $\mathcal H_h^2$ is globally Lipschitz with a uniform constant. Every integer $p\ge C(1+\sqrt{|X|})$ satisfies $H_p(h,\ee,X)>0$. Every maximizing order satisfies $p\le C(1+\sqrt{|X|})$. At each off-axis root the pencil $P(X)$ is invertible and its negative index gives the mode separation, with the convention above.
\end{theorem}

\begin{theorem}\label{th:deep-spectrum}
There exist $0<h_d<\infty$ and $\ee_d>0$ such that all conclusions of Theorem~\ref{th:main} hold with common constants for $h_d\le h\le\infty$, $0<\ee<\ee_d$ and every $X\in\R$. The proof uses only analytic estimates and finite algebraic identities.
\end{theorem}

The threshold may decrease as $h_*\to0^+$. At each $X$, infinitely many orders contribute to the interior and only finitely many can attain the boundary. The choice of space matters even for the flat wave. For fixed $\mu$ let $k=j+\mu\to+\infty$ and choose $\alpha$ so $G_0=\varrho\tanh(h\varrho)=c_0^2 k^2$. Then $\varrho\asymp k^2$, and for fixed nonreal $\omega$ the modal inverse is
\[
 \frac{1}{\omega^2-2c_0k\omega}
 \begin{pmatrix}c_0 k-\omega&-G_0\\ -1&c_0 k-\omega\end{pmatrix}.
\]
Its upper right entry grows like $k$ in the unweighted norm. By continuity large inverse norms persist on sets of positive measure. Conjugation by $\diag(1,(1+\varrho^2)^{1/4})$ gives bounded inverses along this sequence. The half derivative is also the weight supplied by the bulk kinetic energy after addition of the squared $L^2$ trace norm.

\subsection{Strategy of the proof}

Two different arguments are needed to describe a horizontal section of the spectrum. The first starts with a growing mode and varies the wave numbers at fixed $X$ until the growth rate vanishes. The second produces a growing mode for every $X$, even where the width is exponentially small.

Section~\ref{sec:operator} identifies the spectrum on the plane with the union of the fiber spectra. The uniform resolvent estimate used there also bounds the growth rate at high frequency. Section~\ref{sec:resonances} constructs the paths to zero growth. The key variable is the square of the growth rate, which remains regular when two roots coalesce. A separate calculation at order two gives the quadratic lower bound for the maximum.

To obtain positive width at every $X$, we study the coupling between modes separated by a large integer $p$. Section~\ref{sec:phase} locates the first singularity of the inverse phase at positive amplitude. Its distance $\Sigma$ from the real axis fixes the exponential scale $e^{-p\Sigma}$. Section~\ref{sec:normal} computes the coupling on this scale and obtains the limiting constant $\sin(\pi/10)/\pi$ after normalization. Section~\ref{sec:synthesis} combines the estimates and determines the leading term at $X=0$ at infinite depth.

\section{Linearization and the spectrum on the plane}\label{sec:operator}
The linearized operator decomposes into a family of nonnormal operators. To recover the spectrum on the plane from their eigenvalues we need a resolvent bound uniform in both wave numbers. We first derive the fiber operators and compare their energy forms at different depths.

Fix $h_*>0$. We use $q_*=e^{-2h}\in[0,e^{-2h_*}]$ to include infinite depth at $q_*=0$. The surface variables depend analytically on $q_*$, although the constant mode in the fluid loses its spectral gap at infinite depth. Unless specified otherwise, estimates are uniform for small amplitude and $h\ge h_*$. Constants may deteriorate as $h_*\to0^+$.

\subsection{The Stokes wave in conformal coordinates}\label{sec:wave}
Use the surface parametrization and amplitude of the introduction. Write $\av f=(2\pi)^{-1}\int_0^{2\pi}f(z)\,\dd z$, indicating the variable by a subscript as in $\av f_z$. Primes denote differentiation in $z$. We write $\widehat f_j$ or $f_j$ for $\av{fe^{-ijz}}$. A matrix entry from mode $j$ to mode $i$ has Fourier shift $i-j$.

With conformal depth $H=h+\av W$ and $Q_H=e^{-2H}=q_*e^{-2\av W}$, harmonic conjugacy, the zero physical mean and Bernoulli's law give
\[
 Z'=1+T_H W,\ (T_H)_j=|j|\frac{1+Q_H^{|j|}}{1-Q_H^{|j|}}\ (j\ne0),\ (T_H)_0=0,\ \av{W Z'}=0,\ 2W+c^2/J_0=D_{\rm B},
\]
where $J_0=Z'^2+W'^2$, $c>0$ is the wave speed and $D_{\rm B}$ is constant. At depth $s$ below the upper boundary the vertical coordinate is $-s+\av W$ plus the harmonic extension of $W-\av W$ with zero value at the bed. Its harmonic conjugate gives the horizontal coordinate. Write $\mathcal F$ for this map and $J=|\det D\mathcal F|$ for its Jacobian. For complex arguments continue the product of the two conformal factors analytically. The relative potential is $-cz$ up to a function of time.

Indeed, the remainder after subtracting $-cz$ is periodic and harmonic with homogeneous Neumann data and finite Dirichlet integral per period, hence constant. Set
\begin{equation}\label{eq:wave}
 a=c/J_0,\ V_{\rm ph}=c-aZ',\ B_{\rm ph}=-aW',\ b=(1+a(aW')')/Z',\ m=a^2/b,\ \rho=\av{a^{-1}}^{-1}.
\end{equation}
Here $V_{\rm ph},B_{\rm ph}$ are the surface velocities pulled back by $(Z,W)$.

\begin{lemma}\label{lem:wave}
For some $\ee_*>0$ the wave branch exists throughout the depth interval for $|\ee|<\ee_*$. The profile and surface coefficients are analytic on a common complex neighborhood in $(q_*,\ee)$ and a fixed strip in $z$. In $Z-z,W$ and the periodic surface coefficients, order $\ee^j$ contains only modes $|n|\le j$ of the parity of $j$. In particular $W=\ee\cos z+O(\ee^2)$ and $c^2=\tanh h+O(\ee^2)$. Surface quantities differ from their infinite-depth limits by $O(e^{-2h})$ in any fixed differentiability norm. In the fluid,
\[
 |J_h-1|\le C|\ee|e^{-s},\ |J_h-J_\infty|\le C|\ee|e^{-2h+s}\ (0\le s\le H),
\]
also after any fixed number of differentiations in either variable.
\end{lemma}

\begin{proof}
For $k\ge6,\ \sigma>0$ use the weight $(1+|n|)^k e^{\sigma|n|}$ in Fourier $\ell^1$. For $|Q_H|\le q'<1$ the multiplier $T_H$ is uniformly bounded with a loss of one derivative. Fix the first harmonic and $c^2$. Solve the mean constraint and the equations on $|n|\ge2$. The linear multiplier of half the Bernoulli equation is $1-|n|\tanh h\coth(|n|h)$. Its modulus on $|n|\ge2$ is at least $c_*|n|$ by strict decrease of $\tanh t/t$, compactness for bounded modes and $\tanh h_*>0$ for large modes.

The first harmonic equation vanishes at $\ee=0$. After division by $\ee$ its derivative in $c^2$ at the flat wave is $-\coth h$. Two applications of the analytic implicit function theorem and compactness give the branch. Half-period translation gives parity, and substitution order by order gives the support bound. Analyticity at $q_*=0$ yields the surface estimate. For $n\ge1$ the extension factors are
\[
 \frac{e^{-ns}\pm Q_H^n e^{ns}}{1-Q_H^n}.
\]
The reflected term is bounded by $C e^{-n(2H-s)}$ and the denominator correction is $O(Q_H^n)$. Differentiation and summation give the interior bounds. In the expansion at fixed $s$, $Q_H^n$ has only even powers. For $0\le s\le H$ the reflected numerator is bounded by $e^{-2n h+ns+Cn \ee_*^2}$, at the cost of shrinking the strip. Thus for fixed small $\delta>0$, whenever $0<|\ee|<\delta$ and $|\Im z|\le\log(\delta/|\ee|)$, deviations from flat values in any fixed derivative norm are $O(\delta)$ uniformly in depth.

For real parameters let $\mathcal F_0(z,s)=(z,-s)$. The difference $\mathcal F-\mathcal F_0$ is bounded and $\|D(\mathcal F-\mathcal F_0)\|_\infty\le C|\ee|<1$. Integrating on segments gives a distance lower bound with factor $1-C|\ee|$. Hence the map is injective and proper. Its boundary values are $(Z,W)$ and, at finite depth, the line of height $-h$. The interior enters the fluid at the surface and cannot cross the boundary.

Its image is both open and relatively closed in the fluid, proving surjectivity.
\end{proof}

\subsection{Linearization and the quadratic pencil}\label{sec:phys}
Use horizontal coordinates $(x,y_\perp)$ and upward coordinate $Y_{\rm ph}$. In the frame moving at speed $c$ let $\eta$ be the surface elevation, $\psi$ the trace of the potential and $\nabla$ the horizontal gradient. The Dirichlet--Neumann operator $G(\eta)$ gives the unnormalized upward derivative $(\partial_{Y_{\rm ph}}-\nabla\eta\cdot\nabla)\Phi|_{Y_{\rm ph}=\eta}$ of the harmonic extension $\Phi$, with a Neumann condition at the bed~\cite{Lannes}.

At infinite depth impose finite Dirichlet energy on localized perturbations. With the Bernoulli constant gauged out of the evolution equations,
\[
 \eta_t=c\eta_x+G(\eta)\psi,\ \psi_t=c\psi_x-\eta-\tfrac12|\nabla\psi|^2+
 \frac{(G(\eta)\psi+\nabla\eta\cdot\nabla\psi)^2}{2(1+|\nabla\eta|^2)}.
\]
On the traveling wave let $G=G(\eta)$ and write the velocity at the surface as $(V,0,B)$, where $B=(G\psi+\eta_x\psi_x)/(1+\eta_x^2)$ and $V=\psi_x-B\eta_x$. Then $\eta,V,B$ are steady. By $B=-(c-V)\eta_x$ and \eqref{eq:wave},
\[
 \psi_t=cV-\tfrac12(V^2+B^2)-\eta
       =\tfrac12(c^2-D_{\rm B}).
\]
The resulting linear term in time has zero spatial derivatives.
Put $f=\delta\eta,\ \varphi=\delta\psi$ and $g=\varphi-Bf$. Varying the potential at a fixed physical point gives trace $g$. Moving the evaluation point contributes $f(\partial_{Y_{\rm ph}}^2-\eta_x\partial_x\partial_{Y_{\rm ph}})$ applied to the basic potential, i.e. $-fV_x$ by harmonicity. Varying the normal adds $-V f_x$. Hence
\[
 \delta(G(\eta)\psi)=G(\eta)g-\partial_x(Vf).
\]
For Schwartz perturbations pull the domain back by a vertical displacement cut off near the surface. Write $\delta$ for its parameter, $A_\delta$ for the transformed coefficients and $\Phi_0$ for the basic potential. Only potential differences need finite energy. Indeed $(A_\delta-A_0)/\delta$ has uniformly compact vertical support and rapid horizontal decay, so its product with the bounded gradient of $\Phi_0$ converges in $L^2$. Subtract a fixed extension of the trace variation. Uniform coercivity and uniform convergence $A_\delta\to A_0$ imply
convergence of the difference quotients in gradient norm. Subtracting the coordinate variation gives the fixed-point variation with trace $g$. Differentiating the last term in the second equation, written on the basic wave as $B^2(1+\eta_x^2)/2$, and subtracting $B f_t$ gives
\[
 f_t=\partial_x((c-V)f)+G(\eta)g,\ g_t=-\big(1-(c-V)B_x\big)f+(c-V)g_x.
\]
Here $B$ is steady, $V\circ Z=V_{\rm ph}$ and $B\circ Z=B_{\rm ph}$. By conformality $Z'(G(\eta)g)\circ Z$ at transverse wave number $\alpha$ is the trace of the $-\partial_s$ derivative. For $u=iZ'f\circ Z,\ v=g\circ Z$ the Fourier and Bloch transforms give the generator $iM_{\mu,\alpha}$ of the introduction, with
\[
 G_{\mu,\alpha}v=-U_s(0),\ (-\partial_s^2+D_\mu^2+\alpha^2 J)U=0,\ U(0)=v,\ U_s(H)=0 .
\]
At infinite depth replace the last condition by finite energy. In $D_\mu a$ multiplication precedes differentiation. The extra factor $e^{i\mu(Z-z)}$ from pulling back a Bloch wave is periodic. The real change of variables is smooth and bi-Lipschitz, hence invertible on $L^2,H^1$ and by interpolation on $H^{1/2}$.

Denote the physical and transformed linearizations on Schwartz pairs by $\mathcal L_{\rm ph}^0$ and $\mathcal L^0$. Set
\[
 \mathcal T(f,\varphi)=(iZ'f\circ Z,(\varphi-Bf)\circ Z).
\]
Then $\mathcal T:\mathscr E_B\to L^2\times H^{1/2}$ is a bounded isomorphism with inverse $f=(-iu/Z')\circ Z^{-1}$, $\varphi=v\circ Z^{-1}+Bf$. Both directions preserve Schwartz pairs. Thus $\mathscr E_B$ contains them densely, and
\[
 (\mathcal T\oplus\mathcal T)\operatorname{graph}\mathcal L_{\rm ph}^0
 =\operatorname{graph}\mathcal L^0 .
\]
Taking closures and using Section~\ref{sec:resolvent} gives the physical domain $\mathcal T^{-1}\operatorname{Dom}\mathcal L$ and preserves the spectral type. This uses the coupled norm. If $B\not\equiv0$, modulating a test function supported where $B$ is nonzero at transverse frequency $N$ leaves its $L^2$ norm unchanged, whereas after multiplication by $B$ the $H^{1/2}$ norm grows like $\sqrt N$.

Eliminating $u$ gives the pencil $P_{\mu,\alpha}(\omega)$ of the introduction. The functions $a,b,m$ are positive and even, and $J$ is even in $z$. Thus for real fiber parameters the Fourier matrix of $P_{\mu,\alpha}(\omega)$ is symmetric under transposition and real for real frequency.

\subsection{The energy form and the fiber domains}\label{sec:depth}
For fixed $\mu$ and $\alpha\ge0$ write the bulk extension as $v\mapsto U$, denoted by $\Pi_{H,J}$, and set $G_{H,J}v=-U_s(0)$. Inner products are conjugate-linear in the first variable.

The extension minimizes
\[
 \int_0^H\left(\|U_s\|_2^2+\|D_\mu U\|_2^2+
        \alpha^2\langle U,JU\rangle\right)\dd s .
\]
At $H=\infty,\ \mu=\alpha=0$ use the space of locally $H^1$ functions of finite energy modulo constants. Choosing representatives of zero mean trace controls the $H^1$ norm on every finite substrip by the gradient norm and proves completeness. A prescribed trace fixes the additive constant and the zero-trace problem has a unique minimizer. When $\alpha=0$ the weight drops out. For $j+\mu=0$ the equation $U_j''=0$
forces a constant solution by the bed condition or finite energy, even though a nonzero constant is not in bulk $L^2$ at infinite depth. For real parameters $\|U(s)\|_2^2$ is convex in depth. Its derivative vanishes at a finite bed. At infinite depth $\alpha>0$ gives bulk $L^2$ integrability and for $\alpha=0$ the nonconstant modes decay exponentially. Thus $\|U(s)\|_2\le\|U(0)\|_2$ in either case.

\begin{lemma}\label{lem:depth-comparison}
If the weights $J$ agree on $0\le s\le H$ and are bounded below by a common positive constant, then in the sense of forms
\[
 0\le G_{\infty,J}-G_{H,J}\le H^{-1}I .
\]
Consequently, for waves of the same conformal amplitude,
\[
 \|G_{H,J_h}-G_{\infty,J_\infty}\|_{2\to2}
 \le H^{-1}+C|\ee|\alpha e^{-h},
\]
uniformly in $\mu$. The norm refers to the bounded extension of the difference.
\end{lemma}

\begin{proof}
Restriction gives the lower bound. For trace $f$ multiply the finite-depth minimizer $U$ by $\chi=1-s/H$ and extend by zero. Testing with $(\chi^2-1)U$ shows that the energy increases over that of $U$ by $\int_0^H |\chi'|^2\|U(s)\|^2\dd s\le H^{-1}\|f\|^2$. At fixed depth changing $J$ gives the form difference $\alpha^2\Pi_{H,J_1}^*(J_1-J_2)\Pi_{H,J_2}$. For $\alpha>0$ one has $\|\Pi_{H,J}\|_{2\to L^2(\mathrm{bulk})}\le C\alpha^{-1/2}$
by comparison with the flat extension and the $O(\alpha^{-2})$ bound on the zero-trace inverse. At $\alpha=0$ the forms agree. Apply Lemma~\ref{lem:wave}.
\end{proof}

We now use the energy comparison to determine the fiber domains and justify the elimination of the first component, including at zero wave number.

Assume that $a,b$ in \eqref{eq:wave} and the bulk Jacobian $J$ are bounded above and below by positive constants on the real axis and extend as bounded holomorphic functions to a common strip in $z$. For $J$ assume measurability in $s$ and bounds independent of $s$. These hypotheses hold in Lemma~\ref{lem:wave}. We assume a positive lower bound on the conformal depth $H$, possibly infinite. Use the $L^2$ norm on $\mathbb T$ unless otherwise indicated.

For $\mu\in\R/\mathbb Z$ and $\alpha\ge0$, use $M_{\mu,\alpha}$ and $P(\omega)$ as in the introduction, with $m=a^2/b$. Set
\[
 \|v\|_{H^\gamma_{\mu,\alpha}}=\|(1+\alpha^2+D_\mu^2)^{\gamma/2}v\|_2 .
\]
We suppress the indices on $M,G,P$. Define $G$ by the extension problem in Section~\ref{sec:phys}, extending the zero mode constantly at zero wave number. We take the normal trace weakly by pairing the minimizer with any finite-energy extension of the test function. At infinite depth the solution is square integrable for $\alpha>0$. For $\alpha=0$ use Fourier modes.

Write $\mathscr X_{\mu,\alpha}=L^2\times H^{1/2}_{\mu,\alpha}$.

\begin{lemma}\label{lem:domain}
On $\mathscr X_{\mu,\alpha}$ the graph closure of $M_{\mu,\alpha}$ on smooth pairs has domain $H^1\times H^{3/2}$ with uniformly equivalent graph norm on compact wave-number sets. Both $M_{\mu,\alpha}-\omega$ and $P(\omega):H^2\to L^2$ are Fredholm of index zero and their root chains correspond bijectively. For complex $\omega$ both families are norm continuous from their fixed domains to the respective target spaces in the real wave numbers and locally analytic for $\alpha>0$.
\end{lemma}

\begin{proof}
The flat operator $G^0$ for $J=1$ has symbol $t_j=T_j\tanh(HT_j)$, $T_j=\sqrt{(j+\mu)^2+\alpha^2}$, with $t_j=T_j$ at infinite depth. Denote the two Poisson extensions by $\Pi,\Pi^0$. For $\alpha>0$, testing the two equations against each other's solutions gives
\[
 G-G^0=\alpha^2(\Pi^0)^*(J-1)\Pi,\ \Pi=\Pi^0-\alpha^2 L(J-1)\Pi^0 .
\]
Here $L$ inverts the bulk operator with zero top trace and Neumann bottom. Coercivity gives $\|L\|_{2\to2}\le(\alpha^2\inf J)^{-1}$. The flat extension multiplier is bounded by $2e^{-sT_j}$, so $\|\Pi^0\|_{2\to L^2(\mathrm{bulk})}+\|\Pi\|_{2\to L^2(\mathrm{bulk})}\le C\alpha^{-1/2}$. Thus
\begin{equation}\label{eq:flat}
 \|G-G^0\|_{2\to2}\le C\alpha,\ \|Gv\|\le C\big((1+\alpha)\|v\|+\|D_\mu v\|\big).
\end{equation}
For $\alpha=0$ the operators agree and the flat symbol is uniformly Lipschitz in the real parameters. Near any $\alpha>0$ the inverse between the dual energy space and the energy space is analytic by a Neumann series in the form norm. The flat extension on $L^2$ data stays locally bounded in the bulk by the quotient of hyperbolic cosines or the root $\Re T_j>0$ at infinite depth. In the adjoint we first conjugate the parameters. This proves local analyticity of $G:H^1\to L^2$ and norm continuity at $\alpha=0$.

Indeed, holomorphy on finite sums extends by density and the local bound to strong holomorphy on $L^2$, then by Cauchy's formula to norm holomorphy. The flat normal symbol divided by $(1+j^2)^{1/2}$ is locally uniformly bounded as well.

For $H$ in a compact subinterval of $(0,\infty)$ set $s=Ht$, $\widehat J(z,t)=J(z,Ht)$. On $0<t<1$ let $\widehat L=(-H^{-2}\partial_t^2+D_\mu^2+\alpha^2\widehat J)^{-1}$ have the same homogeneous conditions and let $\widehat\Pi^0$ denote the rescaled flat extension. Then
\[
 G-G^0=H\alpha^2(\widehat\Pi^0)^*(\widehat J-1)
 [I-\alpha^2\widehat L(\widehat J-1)]\widehat\Pi^0 .
\]
By Lemma~\ref{lem:wave}, $\widehat J$ varies continuously in $L^\infty$. Vertical Poincar\'e gives uniform coercivity and hence norm continuity of the inverse. The flat columns are orthogonal with column $j$ of norm $O((1+|j|)^{-1/2})$, so truncation gives norm continuity. For the flat trace $H^1$ to $L^2$ use the symbol. Thus $G$ is continuous in $(h,\ee,\mu,\alpha)$. For $h\to\infty$ use Lemma~\ref{lem:depth-comparison} at fixed amplitude, then the bilinear comparison of bulk weights at infinite depth.

For $\alpha\to0^+$ use \eqref{eq:flat}.
The second row and the input norm control $v$ in $H^1$. By \eqref{eq:flat} the first row then controls $u$ in $H^1$, and the second controls $v$ in $H^{3/2}$. The reverse estimate and density give the domain. Subtracting $i$ from each diagonal of the upper triangular part gives an isomorphism. Indeed $D_\mu a$ and $aD_\mu$ on $L^2$ are similar by multiplication to $a^{1/2}D_\mu a^{1/2}$, self-adjoint since its adjoint equation gives domain $H^1$.

The second inverse takes $H^{1/2}$ into $H^{3/2}$ by its equation. The perturbation to $M-\omega$ is compact by the compact embeddings $H^1\hookrightarrow H^{1/2}$, $H^1\hookrightarrow L^2$ and $H^{3/2}\hookrightarrow H^{1/2}$. Likewise $P$ differs compactly from $D_\mu mD_\mu+1$, invertible by coercivity and $H^2$ regularity. For real $X$, $P(X)$ is symmetric with $P(X)\pm i$ onto by injectivity and index zero.

Hence $P(X)$ is self-adjoint with compact resolvent and bounded below by absorption using \eqref{eq:flat}.
In a formal increment $t$, a chain of length $l$ is given by $w(t)=\sum_{j=0}^{l-1}t^j w_j$, $w_0\ne0$, with $(M_{\mu,\alpha}-\omega-t)w(t)=0\bmod t^l$, and similarly for $P(\omega+t)$. Writing $w(t)=(u,v)$, the second row gives $u=b^{-1}(\omega+t-aD_\mu)v$ and coefficientwise $D_\mu v\in H^1$, so $v\in H^2$.

The first row becomes $-P(\omega+t)v=0\bmod t^l$, and the same substitution recovers $u\in H^1$. Analytic invertible changes and subsequent Schur complements preserve these chains.
\end{proof}

\begin{samepage}
\subsection{A uniform resolvent estimate}

\begin{theorem}\label{th:resolvent}
Let $\omega=X-iY$, $R=\sqrt{(X/\rho)^2+\alpha^2}$ and fix $Y_*>0$. There exist $R_*,C,c>0$ such that if $R\ge R_*$ and
\[
              C\sqrt R\,e^{-c\sqrt R}\le |Y|\le Y_*
\]
then $M_{\mu,\alpha}-\omega$ is invertible on $\mathscr X_{\mu,\alpha}$ with
\[
       \|(M_{\mu,\alpha}-\omega)^{-1}\|\le C/|Y| .
\]
For the waves of Lemma~\ref{lem:wave} with $0<\ee<\ee_*$ one may reduce $\ee_*$ and use the lower threshold $C\sqrt R(C\ee)^{c\sqrt R}$, $C\ee<1$, with constants and $R_*$ depending only on $h_*,Y_*$. In general the choices depend on the positivity bounds, strip bounds and lower depth bound.
\end{theorem}
\end{samepage}
To absorb $X$, introduce the transport coordinate $\xi$. Put $q=\rho/a$, $\xi'=q,\ \xi(0)=0$. Take $\theta\in[-1/2,1/2]$ representing $\mu-X/\rho\bmod1$, set $K=\theta+X/\rho$, $\delta=Y/\rho$ and write $D=D_\theta$ in $\xi$. Define $(Cu)(z)=e^{i(K\xi(z)-\mu z)}u(\xi(z))$. Coefficients in $\xi$ are evaluated at $z=z(\xi)$. Then
\[
  D_\mu C=CqD_K,\ (aD_\mu-\omega)C=C\rho(D+i\delta),
  \ C^*P(\omega)C
    =(D+i\delta)A(D+i\delta)-\mathcal G=:P_*,
\]
where $A=mq$, $\mathcal G=C^*G C$ and $C^*$ is the real-parameter adjoint, with $C^*C=q^{-1}$. The form of $\mathcal G$ is the minimum at fixed trace of
\[
 \int_0^H\av{q|D_K U|^2+q^{-1}|U_s|^2+(J/q)\alpha^2 |U|^2}_\xi\,\dd s .
\]
Retain the integer part of $K$. Uniform bounds for $C$ and its inverse on $L^2$ and the first derivative identity give a uniform isomorphism $C:H^{1/2}_{K,\alpha}\to H^{1/2}_{\mu,\alpha}$ by interpolation.

The coefficients retain a common strip. By positivity and Cauchy estimates choose $d,\eta>0$ so that on $|\Im z|\le 2d$, $a,b$ do not vanish and $\Re q\ge\eta$. Integration on segments gives $|\xi(z)-\xi(z')|\ge\eta|z-z'|$. Rouch\'e's theorem on circles of radius $d$ about real points gives image disks of radius $\eta d$. Hence $z(\xi)$ is holomorphic on a uniform strip and $z(\xi+2\pi)=z(\xi)+2\pi$.

Only the coefficients are continued here.

\paragraph{Exponential weights}
Put $k_j=j+\theta$, $T_j=\sqrt{(j+K)^2+\alpha^2}$, $t_j=T_j\tanh(HT_j)$, with $t_j=T_j$ at infinite depth. Let $c_{\rm ell},C_{\rm ell}>0$ bound the three coefficients of the transformed energy from below and above. Single indices denote Fourier coefficients and double indices matrix entries.

\begin{lemma}\label{lem:flux}
We have $c_{\rm ell}\diag(t_j)\le\mathcal G\le C_{\rm ell}\diag(t_j)$. There are $\sigma>0$ and a nonnegative sequence $g_l$ such that
\[
 |\mathcal G_{ij}|\le\sqrt{t_i t_j}\,g_{i-j},\ \sum_l e^{\sigma|l|}g_l<\infty.
\]
We can choose $s_0>0$ with
\begin{equation}\label{eq:tilt}
 \sum_l(e^{s_0|l|}-1)g_l\le c_{\rm ell}/2,\ \sum_l(1+|l|)^2e^{s_0|l|}(|A_l|+g_l)\le C_0 .
\end{equation}
For small waves take $s_0=\log(\delta_*/\ee)$ with fixed $\delta_*>0$ and uniform $C_0$.
\end{lemma}

\begin{proof}
The flat minimum $\sum t_j|v_j|^2$ gives both form bounds. In the bulk space of $(D_KU,U_s,\alpha U)$ with the $L^2$ norm let $\Pi$ project orthogonally onto the closed space of gradients with zero top trace, using the energy completion. The infinite-depth zero mode allows any square-integrable vertical derivative. The projection is modewise. The flat minimizing gradient $E$ satisfies $\Pi E=0$ and column $j$ has norm $\sqrt{t_j}$. With $B=\diag(q,q^{-1},J/q)$ the minimizing gradient and boundary form are
\[
  E_B=E-(\Pi B\Pi|_{\mathrm{ran}\Pi})^{-1}\Pi B E,\ \mathcal G=E^* B E_B .
\]
The inverse acts on the range of the projection. This includes $t_j=0$.
Choose $\nu>0$ so that $\sum_l(e^{\nu|l|}-1)\sup_s\|B_l(s)\|<c_{\rm ell}/2$. Conjugating by $e^{\nu\min(|i-j|,N)}$ about column $j$ fixes $\Pi$ and changes $B$ by at most this sum in norm. The inverse norm is at most $2/c_{\rm ell}$. Sending $N\to\infty$ gives $g_l=C e^{-\nu|l|}$ with $C=(C_{\rm ell}+c_{\rm ell}/2)(1+2(C_{\rm ell}+c_{\rm ell}/2)/c_{\rm ell})$.

Reduce $s_0<\nu$ to get \eqref{eq:tilt}.
For small waves expand around $I$, where $q=1,J=1$. Put $u_l=\sup_s\|(B-I)_l\|$. For small $\delta_*$ the sum $\sum_l(1+|l|)^2 e^{s_0|l|}u_l$ is arbitrarily small. Indeed order $n$ has degree at most $n$ and coefficients bounded by $C^{n+1}$. Reciprocation, formation of $\xi-z$ and reversion preserve this by coefficient comparison and the implicit function theorem on a narrower strip. Expand at fixed $s$.

The reflection estimates of Lemma~\ref{lem:wave} give a common amplitude disk throughout the actual depth interval. Since $\ee\le\delta_*$ the sum is bounded by $\sum_{n\ge1}(2n+1)(1+n)^2 C^{n+1}\delta_*^n$. The same holds for $A$ minus its flat value. Using $E_B-E\in\mathrm{ran}\Pi$ and $\Pi B E_B=0$ gives
\[
 \mathcal G=E^*E+E^*(B-I)\sum_{r\ge0}[-\Pi(B-I)]^r E.
\]
Take $g_l={\bf1}_{l=0}+\sum_{j\ge1}(u^{*j})_l$, with $u^{*j}$ denoting the $j$-fold convolution. Indeed $E^*\Pi=0$ and the intervening modewise projections are contractions. Submultiplicativity gives \eqref{eq:tilt}.
\end{proof}

\paragraph{Separation of the two groups of modes}
Write $P_*v=f$, $\|v\|=1$, $F=\|f\|$. First assume $F\le c_1R$ with $0<c_1\le1$ to be chosen. Let $A_*=\inf A>0$. Taking real parts and using $t_j\le R+|k_j|$ gives
\[
       A_*\|Dv\|^2\le C_{\rm ell}(R+\|Dv\|)+\delta^2\|A\|_\infty+F,
            \ \|Dv\|^2\le C_1 R .
\]
With $x_+=\max(x,0)$ and $s_0$ from Lemma~\ref{lem:flux} choose a small $\ell>0$ and set
\[
 L=\ell\sqrt R,\ w_j=\exp[-s_0\min\{(|k_j|-L)_+,L\}],\ Z=\|wv\|.
\]
For $|k_j|\le 2L$ we have $T_j\ge R-|k_j|$, so for large $R$, $t_j\ge R/4$. Weight ratios are bounded by $e^{s_0|i-j|}$. By \eqref{eq:tilt},
\[
 \Re\langle wv,w\mathcal Gv\rangle
 \ge(c_{\rm ell}/2)\sum t_j|w_jv_j|^2
 \ge(c_{\rm ell} R/8)(Z^2-e^{-2s_0 L}).
\]
Divide the conjugation error by $\sqrt{t_it_j}$ and use convolution, omitting zero rows. Conjugating the differential term and using the equation gives
\[
 (c_{\rm ell} R/8)(Z^2-e^{-2s_0 L})
 \le C_0\big(\|Dwv\|^2+\delta^2 Z^2\big)+F Z,\ \|Dwv\|^2\le4 L^2 Z^2+C_1 R e^{-2s_0L}.
\]
Choose $4C_0\ell^2<c_{\rm ell}/32$ and then take $R$ large enough for $C_0\delta^2\le c_{\rm ell} R/32$. Solving the quadratic inequality yields
\[
               Z\le C_2(e^{-s_0 L}+F/R).
\]
Since $w_j$ is one in the middle and at most one everywhere, the residual costs only $F/R$.

Let $S$ equal one on $k_j\ge0$ and minus one elsewhere. In $\Im\langle Sv,P_*v\rangle$ the self-adjoint part $DAD-\delta^2 A-\mathcal G$ contributes only across opposite signs. There $|i-j|=|k_i|+|k_j|$, hence $(w_iw_j)^{-1}\le e^{s_0|i-j|}$, $|k_i k_j|\le |i-j|^2$ and $\sqrt{t_it_j}\le R+|i-j|$. By \eqref{eq:tilt} the total is bounded by $C_3 R Z^2$.

The remaining form satisfies
\[
 \Re\langle Sv,(DA+AD)v\rangle
 \ge 2 A_*\sum |k_j||v_j|^2-\sum_l |l A_l| .
\]
Opposite signs cancel in the real part. For equal signs the factor $|k_i|+|k_j|$ differs from $2\sqrt{|k_i k_j|}$ by at most $|i-j|$. Using the bound on $Z$, choose $c_1$ small and $R$ large so $Z\le1/2$. The lower bound is then at least $A_*L$. Thus
\[
 |\delta| A_* L\le F+C_3 R Z^2
       \le C_4(F+R e^{-2s_0L}).
\]
Enlarging constants covers $F>c_1 R$, and by homogeneity
\[
 \|P_*v\|\ge (c_2 |Y|\sqrt R-C_5 R e^{-2s_0\ell\sqrt R})\|v\| .
\]
The conjugate parameter gives the adjoint estimate. The choices depend only on the indicated bounds and $Y_*/\rho$. For small waves take $s_0\ge1$.

\begin{proof}[Proof of Theorem~\ref{th:resolvent}]
The operator $P_*$ on periodic $H^2$ has index zero. Indeed Lemma~\ref{lem:flux} and $\sqrt{t_i t_j}\le R+|k_j|+|i-j|$ give by convolution
\[
             \|\mathcal G v\|\le C\big((1+R)\|v\|+\|Dv\|\big).
\]
Thus the lower terms relative to $DAD+1$ are compact from $H^2$ to $L^2$. For $|Y|\ge(2C_5/c_2)\sqrt R\,e^{-2s_0\ell\sqrt R}$, the lower bound on $\|P_*v\|$ gives injectivity of $P_*$ and hence surjectivity. Taking $s_0=\log(\delta_*/\ee)$ gives the claimed threshold after increasing $C$ and reducing $\ee_*$. With $B=P_*^{-1}$ we obtain
\[
 \sqrt R\|B\|+\|DB\|+\|BD\|+R^{-1/2}\|DBD\|\le C/|Y|.
\]
The first term follows above. For $v=Bf$ the real part gives $\|Dv\|^2\le C(R\|v\|^2+\|v\|\|f\|)$, proving the second. Fix $X$ and reverse $\delta$, writing $B_-$ for the inverse. Integration by parts in $H^2$ with $B_-h,Bf$ gives $\langle h,Bf\rangle=\langle B_-h,f\rangle$, so $B^*=B_-$. Thus $BD$ on polynomials agrees with $(DB_-)^*$, proving the third bound.

For a finite sum $h$ let $v=BDh$. Then
\[
  A_*\|Dv\|^2\le C\big(R\|v\|^2+\|v\|\|Dv\|\big)+\|h\|\|Dv\| .
\]
Absorb using the $\|BD\|$ bound and extend by density.
For original data $f_0,g_0$ the transformed second row on $u,v$ is $b u+\rho(D+i\delta)v=g=C^{-1}g_0$. Applying $C^*$ to the first gives $\rho(D+i\delta)(u/q)+\mathcal G v=C^* f_0$ since $C^*D_\mu a C=D_K a$ and $a=\rho/q$. Eliminate $u$ to obtain
\[
 P_*v=\rho(D+i\delta)(g/(qb))-C^*f_0 .
\]
Consequently
\[
 \|u\|+\sqrt R\|v\|+\|Dv\|
 \le C |Y|^{-1}(\|f_0\|+\sqrt R\|g\|).
\]
We apply $DBD$ and $BD$ to the entire quotient $g/(qb)$. By $(1+T_j^2)^{1/2}\le 1+R+|k_j|\le C(R+k_j^2)$ and the real change of variable the left controls the output norm. The term $\sqrt R\|g\|$ is more delicate. Even with $q=\rho=1,\ X=N\in\mathbb N,\ \mu=\alpha=0$, the unit input $g_0=1$ becomes mode $-N$, giving $\sqrt R\|g\|=\sqrt N$.

Split $g$ at $|k_j|\le R/2$, denoting the remainder by $g_>$. On the first part $T_j\ge R/2$ gives $\sqrt R\|g-g_>\|\le\sqrt2\,\|g\|_{H^{1/2}_{K,\alpha}}$. On the rest take $u_0=0,\ v_0=\rho^{-1}(D+i\delta)^{-1}g_>$. This solves the second row for $g_>$ and
\[
 R\|v_0\|+\|Dv_0\|+\|\mathcal G v_0\|\le C\|g_>\|.
\]
Use the preceding estimate with data $C^*f_0-\mathcal Gv_0$ and $g-g_>$, then add back $v_0$ and use $|Y|\le Y_*$. For smooth inputs the scalar datum lies in $L^2$, so $v\in H^2,\ u\in H^1$. Density and closedness in Lemma~\ref{lem:domain} extend the result. Elimination gives injectivity.
\end{proof}

\subsection{The direct integral on the plane}\label{sec:resolvent}
Let $\mathcal L$ be the closure of $iM$ on Schwartz pairs in $L^2(\R^2)\times H^{1/2}(\R^2)$ in the good unknowns.
For $w=(u,v)$ use the fiber energy
\[
 \|w\|_{\mathscr E}^2=\langle u,bu\rangle+\langle v,Gv\rangle+\|v\|^2 .
\]
By flat comparison and $1+T\tanh(HT)\asymp(1+T^2)^{1/2}$ for $T\ge0$ this norm is uniformly equivalent to the $\mathscr X_{\mu,\alpha}$ norm. With $\Pi$ the original Poisson extension let $U=\Pi v$. For smooth inputs pair the two rows with $bu,Gv$ and take twice the imaginary part. Cross terms cancel and
\[
2\Im\langle bu,D_\mu(au)\rangle=\av{(ab'-ba')|u|^2},\ 2\Im\langle Gv,aD_\mu v\rangle
 =-\int_0^H\av{a'(|D_\mu U|^2-|U_s|^2)-\alpha^2(aJ)'|U|^2}\dd s .
\]
For the second identity test with $a(\partial_z+i\mu)U$ and integrate horizontally by parts. To justify this for $\alpha>0$ write $\mathfrak e$ for the bulk energy, $\tau_r$ for horizontal translation and $\Delta_r=(\tau_r-I)/r$. The zero-trace difference $W_r=\Delta_r U-\Pi\Delta_r v$ has forcing $-\alpha^2(\Delta_r J)\tau_r U$. Testing against itself gives
\[
 \mathfrak e(W_r)^{1/2}\le C\alpha\|\partial_z J\|_\infty\|U\|_{L^2(\mathrm{bulk})}.
\]
Flat comparison bounds $\mathfrak e(\Pi\Delta_r v)$ uniformly in $r$. Weak convergence gives finite energy for $\partial_z U$ and $a(\partial_z+i\mu)U$, also at infinite depth. For $\alpha=0$ use Fourier modes directly. When $j+\mu=0$, $D_\mu$ annihilates that mode. Both identities extend by graph density. At a root $i\omega=Y+iX$ division by the sum of the first two energies, if positive, gives
\begin{equation}\label{eq:growth}
 2|Y|\le\max\{\|a'-ab'/b\|_\infty,\|a'\|_\infty,
                        \|\partial_z(aJ)/J\|_\infty\}.
\end{equation}
If both vanish only a constant at zero frequency remains.
For smooth $w$ the additional term $2\Im\langle v,bu+aD_\mu v\rangle$ is bounded by $C(\|u\|^2+\|v\|^2)$ by Cauchy--Schwarz and integration by parts. Thus on the entire graph domain for $\lambda=Y+iX$,
\[
 |\Re\langle w,iM w\rangle_{\mathscr E}|\le C_E\|w\|_{\mathscr E}^2,\ \|(iM-\lambda)w\|_{\mathscr E}\ge (|Y|-C_E)\|w\|_{\mathscr E},
\]
uniformly in the wave numbers. By Lemma~\ref{lem:domain}, for $|Y|>C_E$ each $iM_{\mu,\alpha}-\lambda$ is invertible with
\[
 \sup_{\mu,\alpha}\|(iM_{\mu,\alpha}-\lambda)^{-1}\|_{\mathscr E\to\mathscr E}
 \le (|Y|-C_E)^{-1}.
\]
The energy and mixed norms are uniformly equivalent. Fix $Y_*>C_E+1$ and use Theorem~\ref{th:resolvent} for $|Y|\le Y_*$.

\begin{corollary}\label{cor:plane}
For the above coefficients and signed transverse wave number $\chi$ the Bloch--Fourier transform identifies $\mathcal L$ with the maximal direct integral of $iM_{\mu,|\chi|}$, and
\[
 \sigma(\mathcal L)=\bigcup_{\mu\bmod1,\ \alpha\ge0}\sigma(iM_{\mu,\alpha}).
\]
Every point on the right is a fiber eigenvalue. The spectrum on the plane contains the imaginary axis and is purely continuous, with dense nonclosed range at each spectral point. For some $C,c>0$ every spectral point satisfies $|Y|\le C e^{-c\sqrt{|X|}}$. Given $Y_*>0$, for sufficiently large $|X|$ and $C e^{-c\sqrt{|X|}}\le |Y|\le Y_*$,
\[
 |Y|^{-1}\le\|(\mathcal L-Y-iX)^{-1}\|\le C |Y|^{-1}.
\]
\end{corollary}

\begin{proof}
Write $t=(\mu,\chi)\in[-1/2,1/2)\times\R$, $\alpha=|\chi|$, $\mathscr X_t=\mathscr X_{\mu,\alpha}$, $A_t=iM_{\mu,\alpha}$. Sampling the unitary Fourier transform at $(j+\mu,\chi)$ as coefficient $j$ gives an onto isometry to $\int^\oplus\mathscr X_t\,\dd t$. Weighting the second component by $(1+\chi^2+(j+\mu)^2)^{1/4}$ identifies the fibers isometrically with
a fixed pair of $\ell^2$ spaces. Under $\mu\mapsto\mu+n$, multiplication by $e^{-inz}$ reindexes modes compatibly with norms and graphs. Write $\mathscr D=H^1\times H^{3/2}$. By Lemma~\ref{lem:domain}, locally $A_t$ varies continuously from $\mathscr D$ to $L^2\times H^{1/2}$ and the graph norms are uniformly equivalent to the $\mathscr D$ norm. Polynomial pairs over $\mathbb Q+i\mathbb Q$ give countably many measurable graph sections dense in every graph.

Thus the maximal domain consists of measurable sections satisfying
\[
 w_t\in\mathscr D\ \text{a.e.},\ \int \big(\|w_t\|_{\mathscr X_t}^2+\|A_tw_t\|_{\mathscr X_t}^2\big)\,\dd t<\infty.
\]
Closedness follows by passing to a subsequence converging in the graph almost everywhere.

For any extension of Schwartz data, $\|U(s)\|_2\le\|v\|_2+\sqrt{s}\,\|U_s\|_{L^2(\mathrm{bulk})}$ permits the horizontal transform on each finite sublayer. The periodic multiplier $J$ acts fiberwise and horizontal derivatives become $iD_\mu,i\chi$. Parseval and exhaustion bound the energy below by the integral of the fiber minima. For $\alpha>0$ minimizers vary locally continuously and flat comparison controls their gradients.

The same vertical estimate controls the extensions on finite sublayers. Their inverse transform realizes the lower bound with the prescribed trace. Polarization gives the fiber formula for the normal operator, ignoring the null set $\chi=0$. By \eqref{eq:flat} Schwartz inputs belong to the domain. Conversely cut off large $|\chi|$ and small neighborhoods of the cell seams in the graph integral. On the remaining compact box approximate in $\mathscr D$ by finite sums with smooth compactly supported parameter coefficients.

Their inverse transforms are Schwartz since they vanish in Fourier space near the seams. This proves the graph assertion.
For $\mathscr X=L^2(\R^2)\times H^{1/2}(\R^2)$ and the distributional expression $\mathcal A$ of the operator,
\[
 \operatorname{Dom}\mathcal L
   =\{w\in\mathscr X:\mathcal A w\in\mathscr X\},
 \ \mathcal L w=\mathcal A w .
\]
Flat comparison and polarization give the normal bound $H^{1/2}\to H^{-1/2}$. Thus $\mathcal A$ maps $\mathscr X$ continuously into $H^{-1}\times H^{-1/2}$, giving one inclusion and extending the fiber identity by density to $\mathscr X$. If the output lies in $\mathscr X$ then $A_tw_t\in\mathscr X_t$ almost everywhere in circle distributions. The second row gives $D_\mu v\in L^2$, then \eqref{eq:flat} and the first give $D_\mu(au)\in L^2$.

The second now gives $D_\mu v\in H^{1/2}$, hence $w_t\in\mathscr D$. Integrability of the graph norm proves the reverse inclusion.
For the physical good variables $(f,g)$ the map $(f,g)\mapsto(iZ'f\circ Z,g\circ Z)$ is an isomorphism also on the negative spaces by duality. Thus the maximal distributional realization agrees with \cite[following (2.12)]{JRSY}. To compare units set $d=h+(D_{\rm B}-c^2)/2$ with the bottom at zero. Replacing $h$ by $d$ as Bernoulli reference removes the time term in Section~\ref{sec:phys}.

In the moving frame scale lengths by $d$, time by multiplication by $c/d$ and divide the components by $d,cd$. With $\mathcal S$ the spatial transformation the generator becomes $(d/c)\mathcal S\mathcal L_{\rm good}\mathcal S^{-1}$ for the physical generator $\mathcal L_{\rm good}$. The wave number is then $d$ and the inverse squared Froude number $d/c^2$. The reference level may differ from the mean depth.

For real $X$, $P(X)$ is self-adjoint and bounded below with finite negative index. Fix $\mu$ and write $P_\beta=P(X)$, $\beta=\alpha^2>0$. For fixed nonzero trace $v\in H^2$ let $L$ be the inverse in Lemma~\ref{lem:domain}. The derivative $\partial_\beta U=-LJU$ has zero trace and is energy orthogonal to $U$, hence $\partial_\beta\langle v,Gv\rangle=\int_0^H\av{J|U|^2}\dd s>0$.

As $\alpha\to\infty$ every fixed smooth finite-dimensional subspace becomes negative by flat comparison. On compact parameter intervals \eqref{eq:flat} gives $\langle v,P_\beta v\rangle\ge c\|D_\mu v\|^2-C\|v\|^2$. A common contour around the negative spectrum thus gives locally constant index away from kernels. At $\ker P_{\beta_0}\ne0$ let $E$ project onto the kernel and $Q=I-E$. The compression $QP_\beta Q:QH^2\to QL^2$ remains invertible with constant negative index nearby.

Completing the square on $H^2$ adds to this index that of
\[
 EP_\beta E-EP_\beta Q(QP_\beta Q)^{-1}QP_\beta E
  =(\beta-\beta_0)EP'_{\beta_0}E+O((\beta-\beta_0)^2).
\]
The linear coefficient is negative definite. Crossings are isolated and the index increases by the nullity. Hence there are crossings tending to infinity, placing $iX$ in the fiber union.

If $(A_{t_0}-\lambda)w_0=0$ with $w_0\ne0$, multiply the fixed vector $w_0$ in $\mathscr D$ by nonzero cutoffs shrinking to $t_0$ and normalize in the direct integral. The residual is bounded by the local supremum of $\|(A_t-\lambda)w_0\|_{\mathscr X_t}/\|w_0\|_{\mathscr X_t}$, tending to zero by continuity. Translate the cell at seams and use two-sided continuity at $\chi=0$. Thus every fiber root belongs to the spectrum.

Conversely if $\lambda$ lies outside the union then $Y\ne0$. Use the energy resolvent bound for $|Y|>C_E$. For $0<|Y|\le C_E$, since $R\ge|\chi|$, at fixed $\lambda$ and large $|\chi|$ Theorem~\ref{th:resolvent} gives the bound $C/|Y|$. On the remaining compact set use the equivalent fixed $L^2\times H^{1/2}$ norm. The operators $A_t-\lambda$ vary continuously from $\mathscr D$
to this space. Near $t_0$ the inverse into $\mathscr D$ gives $\|(A_t-A_{t_0})(A_{t_0}-\lambda)^{-1}\|<1/2$. A finite cover gives a uniform bound. Local continuity implies measurability. Thus $w_t=(A_t-\lambda)^{-1}f_t$ defines a square-integrable $w$ with square-integrable $A_tw_t=f_t+\lambda w_t$.

The maximal domain therefore yields invertibility of $\mathcal L-\lambda$ without taking a further closure of the union.
For fixed $\lambda$ the singular set is measurable. For each $\mu$ and $\alpha>0$, crossings for real $\omega$ are discrete. For nonreal $\omega$ the analytic Fredholm family $P(\omega):H^2\to L^2$ is invertible at large $\alpha$. Local finite-dimensional reduction gives an analytic determinant whose zeros are isolated unless singularity propagates through overlapping neighborhoods along the whole positive axis.

The latter contradicts invertibility for large $\alpha$. Including $\chi=0$ leaves countable vertical sections, hence a null set by Fubini. Thus the operator minus $\lambda$ is injective. Truncating any target to invertible fibers with inverse norm at most $n$ gives elements in the range converging by dominated convergence as $n\to\infty$. A closed range at a spectral point would now give a bounded inverse.

Finally $R\ge|X|/\rho$ and a decreasing majorant of the threshold in Theorem~\ref{th:resolvent} together with the energy resolvent bound give the upper bounds after absorbing polynomial factors. The lower bound follows from $iX\in\sigma(\mathcal L)$.
\end{proof}
In the integrated energy norm both $\mathcal L-C_E I$ and $-\mathcal L-C_E I$ are dissipative. For real $\lambda>C_E$ the energy resolvent bound and the maximal domain give surjectivity of $\lambda I\mp\mathcal L$. The Lumer--Phillips theorem gives two semigroups. Uniqueness makes them inverses on the common domain and hence, by density, on the full space. They therefore define a strongly continuous group.

\section{Resonances and horizontal sections of the spectrum}\label{sec:resonances}
By Corollary~\ref{cor:plane}, it suffices to work with individual fibers. Fix $X$. To fill the interval between a growing mode and the imaginary axis, we must vary the wave numbers while preserving the real part of $\omega$. At high frequency two Fourier modes suffice. At bounded frequencies the collision at the origin requires a separate analysis of four roots.

\subsection{Reduction to two modes at high frequency}\label{sec:two-mode}
We begin at finite conformal depth $H>0$ with smooth positive $a(z),b(z),J(z,s)$ of period $2\pi$ in $z$. The constants here may depend on positive lower bounds, finitely many smooth norms and a compact range of $H$. Allowing complex $\mu$ locally simplifies the reduction. Section~\ref{sec:high} obtains estimates uniform up to infinite depth by keeping $\mu$ real.

Write $\mathscr B$ for the bulk operator and $\Pi$ for the extension from the surface. With $\beta=\alpha^2$ we have
\[
 \mathscr B=-\partial_s^2+D_\mu^2+\beta J,\ \mathscr B\Pi f=0,\ (\Pi f)(0)=f,\ (\Pi f)_s(H)=0,\ Gf=-(\Pi f)_s(0).
\]
Averages refer to the respective periodic variable. Lemma~\ref{lem:domain} on domains and elimination still applies with pencil domain $H^2$ since its proof uses only flat comparison and local bulk inversion. For real $\mu$, \eqref{eq:growth} bounds $|Y|$. Since $\overline{D_\mu v}=-D_{-\bar\mu}\bar v$, conjugating the bulk equation gives $\overline{P_{\mu,\alpha}(\omega)v}=P_{-\bar\mu,\alpha}(-\bar\omega)\bar v$.

This sends $(X,Y)$ to $(-X,Y)$, so assume $X\ge0$. Here and in Section~\ref{sec:high} $q$ denotes the leading phase derivative $X/a$. Define
\[
 q=X/a,\ F=(q^2+\beta J_0)^{1/2},\ B=q/F,\ l=B/(2m),\ \Phi=\av{\sqrt{F/m}},\ \kappa=\av{(am)^{-1/2}}^2,
\]
for large $X+\alpha$. Set $\theta_p=0$ for even $p$ and $\theta_p=1/2$ for odd $p$, so $\pm p/2-\theta_p$ are integers. Write $r$ and $\upsilon$ for radial and Bloch detuning and $\varpi$ for the scaled frequency increment.

\begin{lemma}\label{lem:localize}
For real $\mu$ and large $X+\alpha$ every nonreal root uniquely determines an integer $p\asymp\sqrt{X+\alpha}$. After lifting $\mu$, the parameters $r,\upsilon,\varpi$ in the following formulas are uniformly bounded.
\begin{equation}\label{eq:detunings}
 r=\Phi^2-p^2/4,\ \mu=\av{q+l}+\theta_p+\upsilon/p,\ \omega=X+\rho\varpi/p .
\end{equation}
\end{lemma}
For a sufficiently large constant $M$ let
\[
 w=\kappa X-p^2/4,\ \mathcal I_p(X)=[\max(w,-M),M].
\]
This interval is empty if $w>M$. Since $r=w$ at $\alpha=0$, varying the transverse wave number at fixed $X$ covers $r\ge w$. Its intersection with $[-M,M]$ is the feasible interval. We call the bounded region in \eqref{eq:detunings} with fixed bounds on $r,\upsilon,\varpi$ the two-mode box. Write $H_p^{\rm box}(X)$ for the supremum at $X$ of zero and all $Y>0$ attained there.

\paragraph{Two moments of the residual}
Allow a small imaginary part of $\mu$. Let $L=\mathscr B^{-1}$ have zero top trace and Neumann bottom. Write $\|\cdot\|$ for the relevant $L^2$ norm, horizontal on slices. With $d=1+\alpha$ and $\nabla_\mu=(D_\mu,\partial_s)$ we have
\begin{equation}\label{eq:body-inverse}
 \begin{aligned}
 &d^2\|L f\|+d\|\nabla_\mu L f\|+\|\nabla_\mu^2 L f\|\le C\|f\|,\\
 &\|(Lf)(s)\|\le C\min(s,d^{-3/2})\|f\|,\ \|(D_\mu Lf)(s)\|\le C\sqrt{s}\|f\|,\ \|(\Pi v)(s)\|\le C\|v\| .
 \end{aligned}
\end{equation}
Real coercivity absorbs $(\Im\mu)^2$ by vertical Poincar\'e. For second derivatives move $\beta(1-J)Lf$ to the right and use horizontal Fourier modes and vertical half-integer sine modes. The bottom condition gives $\|(\partial_s Lf)(s)\|\le C\|f\|$. Integration from the top gives the $s$ bound, interpolation of the function and derivative gives $d^{-3/2}$, and integration of the mixed derivative gives $\sqrt s$. The flat extension $\Pi^0$ has mode $j$ equal to $\cosh((H-s)T_j)/\cosh(HT_j)$, $T_j^2=(j+\mu)^2+\beta$.

The root with nonnegative real part has imaginary part bounded by $|\Im\mu|$. Slices are bounded and the bulk $L^2$ norm costs $C d^{-1/2}$. Substitute $\Pi=\Pi^0-\beta L(J-1)\Pi^0$ and the $d^{-3/2}$ bound for the last estimate, using the quotient one at $T_j=0$. The width in $\Im\mu$ depends on an upper bound for $H$. Indeed for $\alpha=0$ the flat symbol $\mu\tanh(H\mu)$
has a pole at $\mu=i\pi/(2H)$.
Take $R$ comparable to $X+\alpha$. In a new periodic coordinate $y$ let $D=-i\partial_y$ and set
\begin{equation}\label{eq:phase-conjugation}
 \begin{aligned}
 &y=g(z),\ g'=\sqrt{F/m}/\Phi,\ A=(mg')^{-1/2},\ \theta=\mu-\av{q+l}-(\omega-X)/\rho,\\
 &\phi'=\omega/a+l+\theta g'-\mu,\ g(0)=\phi(0)=0,\ Uv=e^{i\phi}A\,v\circ g .
\end{aligned}
\end{equation}
Here $g-z,\phi$ are periodic and $g'$ uniformly positive. For bounded $\omega-X,\theta$ and real $z$ we have bounded $|\Im\phi|$. The adjoint $U^\sharp$ with parameters $\mu,\omega$ conjugated first multiplies by $e^{-i\phi}A/g'$ and changes variables. Then $\mathcal A=U^\sharp P U$ satisfies
\begin{equation}\label{eq:real-pencils}
  \mathcal A=(D+\theta)^2-\Phi^2+E,\ \|Ev\|\le C\|v\|_{\mathcal D_R},\ \|v\|_{\mathcal D_R}=\|v\|+R^{-1}\|D^2v\| .
\end{equation}
First take $v$ supported on $|j|\le R$, set $v_0=Av\circ g$ and choose $\chi(s)$ smooth, one near the top and zero near the bottom. With $D_z=-i\partial_z$ put
\[
  W_{\rm tr}(v)=\chi(s)e^{i\phi-Fs}(v_0-sB D_z v_0).
\]
For $|j|>R$ use $\chi(s)e^{-Rs}Uv$ and add the two parts. Then
\[
   \|(\mathscr B W_{\rm tr})(s)\|
       \le C R e^{-cRs}\|v\|_{\mathcal D_R}.
\]
After extracting the exponential, $D_\mu$ becomes $D_z+q+(\omega-X)/a+l+\theta g'+is F'$. The leading terms cancel by $F^2=q^2+\beta J_0$ and the linear terms $2qD_zv_0$ and $-2FB D_zv_0$ cancel. Since $J-J_0=O(s)$ and fixed derivatives of $F,q$ are $O(R)$, absorbing powers of $(1+Rs)$ gives the low-mode bound $C e^{-cRs}(R\|v\|+\|Dv\|+\|D^2v\|+R^{-1}\|D^3v\|)$.

On high modes use $R^2\|v\|+R\|Dv\|\le 2\|D^2v\|$.
Put $f=\mathscr B W_{\rm tr}$. Green's formula pairs $f$ against the adjoint Poisson extension for the normal error. Test the bulk error $-Lf$ against the adjoint inverse, gaining a depth factor from its zero trace. By \eqref{eq:body-inverse},
\[
 \|G Uv+\partial_s W_{\rm tr}(0)\|
     \le C\int_0^H\|f(s)\|\dd s\le C\|v\|_{\mathcal D_R},\ \|\Pi Uv-W_{\rm tr}\|
     \le C\int_0^H s\|f(s)\|\dd s\le (C/R)\|v\|_{\mathcal D_R}.
\]
Neither bound uses a growing spectral gap at $\beta=0$. With $T=D_\mu-\omega/a$ the trial trace equals $[F+(BT+TB)/2]Uv$ within this error, also on high modes since $R\|v\|+\|Dv\|\lesssim\|v\|_{\mathcal D_R}$ there. Complete the square using $TmT-(BT+TB)/2=(T-l)m(T-l)-ml^2$. After substitution $mA^2g'=1$ cancels the first-order cross terms, differentiated amplitudes give bounded terms and $F/(m(g')^2)=\Phi^2$ proves \eqref{eq:real-pencils}.

\paragraph{Isolation of nonreal roots}
Fix real $\mu,\alpha$ and the target $X$. Lift $\mu$ so $|\mu-\av{q+l}|\le 1/2$. Vary $\omega$ in \eqref{eq:real-pencils} holomorphically with $g$ fixed. The diagonal roots are $\Omega_j^\pm=X+\rho(j+\mu-\av{q+l}\mp\Phi)$. By \eqref{eq:growth} take $Y_*>C_E+1$ and use \eqref{eq:real-pencils} on $|\omega-X|\le Y_*+2$, localizing in $|\omega-X|\le Y_*+1$.

For large $R$ and $|j|\gg\sqrt R$ the weighted diagonal inverse is $O(1/R)$. Otherwise one factor has size at least $\Phi\asymp\sqrt R$. Thus outside distances $C_1/\sqrt R$ from the roots we have invertibility for large $C_1$. Centers of the same sign are spaced by $\rho$. If all opposite centers are farther than $4C_1/\sqrt R$, delete the isolated mode on the disk of radius $2C_1/\sqrt R$. The complement stays invertible,
even replacing $E$ by $tE$ for $0\le t\le1$. The full operator stays invertible on the circle, so the scalar Schur complement has constant winding in $t$, equal to one at $t=0$. For real $\mu,\alpha$ the symmetry $\mathcal A(\bar\omega)=\mathcal A(\omega)^*$ forces this sole root to be real. Consequently nonreal roots satisfy
\[
 |2\Phi-p|+\operatorname{dist}(\mu-\av{q+l}-\theta_p,\mathbb Z)
       +|\Im\omega|\le C/p
\]
with a unique $p\asymp\sqrt R$. This proves Lemma~\ref{lem:localize}.\qed

Take $R=p^2$. The smooth function $\Phi^2/R$ of $(X/R,\beta/R^2)$ has strictly positive second-variable derivative on the compact physical arc near value $1/4$. Since $\Phi^2(X,0)=\kappa X$, for bounded $r$ the condition $r\ge w$ is necessary and sufficient for a unique $\beta\ge0$. For $i,j\in\{X,r\}$,
\[
  \beta_i=O(R),\ \beta_{ij}=O(1),\ \partial_i(l,g',A)=O(R^{-1}),\ \partial_{ij}(l,g',A)=O(R^{-2}).
\]
The last estimates persist under fixed spatial derivatives. For example $\partial_\beta\Phi^2=\tfrac12\Phi\av{J_0/(\sqrt m F^{3/2})}>0$. The scaled implicit equation includes $\beta=0$.

Let $\iota:\C^2\to L^2$ embed the ordered modes $j_\pm+\theta_p=\pm p/2$, negative first, and set $Q=I-\iota\iota^*$. Write $\operatorname{ind}_-$ for the negative index.

\begin{lemma}\label{lem:comphom}
Assume \eqref{eq:real-pencils}, $R=p^2$, $|r|\le M$, $\theta=\theta_p+(\upsilon-\varpi)/p$ and $|\upsilon-\varpi|\le p/4$. For large $p$ and $0\le t\le1$ on the range of $Q$,
\[
 A_t=Q\big((D+\theta)^2-\Phi^2+t E\big)Q,\ \|A_t^{-1}\|_{L^2\to\mathcal D_R}\le C/p .
\]
For real $\upsilon$, $\varpi=0$ and $\mathcal A$ obtained from the real pencil, $A_t$ is self-adjoint of negative index $p-1$. With $S$ the Schur complement of $\mathcal A$ we have
\[
 \operatorname{ind}_- P(X)=p-1+\operatorname{ind}_- S,\ \dim\ker P(X)=\dim\ker S .
\]
\end{lemma}

\begin{proof}
Put $k=j+\theta_p,\ \delta=(\upsilon-\varpi)/p$. Each complementary diagonal entry is $(k+\delta-p/2)(k+\delta+p/2)-r$. The unperturbed distances are at least one and their maximum at least $p/2$. For $|k|\le2p$ the modulus is at least $cp$, for $|k|>2p$ at least $ck^2$, taking $M$ fixed and $p$ large. Multiplying reciprocals by $1+j^2/p^2$ bounds $A_0^{-1}$. Thus $\|tQEQ A_0^{-1}\|_{2\to2}\le C/p<1/2$,
giving the uniform inverse by a Neumann series.
On the real axis $\mathcal A=U^*P(X)U$. Beyond $D^2$ the lower terms map $H^1$ to $L^2$ by \eqref{eq:flat} for each fixed parameter. Thus $QEQ$ is symmetric of relative bound zero with respect to $A_0$. Hence $A_t$ is self-adjoint on $QH^2$ with compact resolvent and a common lower estimate $\langle v,A_tv\rangle\ge\|Dv\|^2/2-C_p\|v\|^2$. The resolvent identity gives norm resolvent continuity. Invertibility keeps the negative rank constant.

At $t=0$ the $p-1$ intervening modes are negative. For $v=\iota x+y,\ Qy=y$ put $y'=y+A_1^{-1}Q\mathcal A\iota x$. Then
\[
 \langle v,\mathcal A v\rangle
   =\langle x,Sx\rangle+\langle y',A_1 y'\rangle .
\]
This triangular change and $U$ are invertible on their domains, proving both assertions.
\end{proof}
Fix real $X,r$ and take $|\upsilon|,|\varpi|\le c_1 p$ with $c_1$ small so $|\Im\mu|$ is admissible in \eqref{eq:body-inverse} and $\theta=\theta_p+(\upsilon-\varpi)/p$. Lemma~\ref{lem:comphom} gives
\[
 W=\iota-Q(Q\mathcal A Q)^{-1}Q\mathcal A\iota,\ S=\iota^*\mathcal A W,\ S=\diag(-r-\upsilon+\varpi,-r+\upsilon-\varpi)+C_p .
\]
Here $\|W-\iota\|_{\mathcal D_R}\le C/p$ and $\|C_p\|\le C$, the latter from $E$, back substitution and $(\upsilon-\varpi)^2/p^2$. Constants can be fixed before the box by raising the starting order. Cauchy estimates give every fixed positive derivative of $C_p$ in $(\upsilon,\varpi)$ of size $O(1/p)$ on bounded boxes.

\subsection{A determinant criterion uniform in depth}\label{sec:high}
The infinite-depth symbol has a cusp at $\alpha=0,\mu\in\mathbb Z$. We use only continuity in $r$ and solve successively for $\upsilon$ and the squared growth rate. Use \eqref{eq:detunings} and \eqref{eq:phase-conjugation} with $X\ge0$, $R=p^2$. For bounded $|r|$ we have $R\asymp X+\alpha$. Put ${\mathfrak D}(\upsilon,\varpi)=\det S(\upsilon,\varpi)$,
where $S$ is the two-mode Schur complement. Continue in $\varpi$ at fixed real $X,\alpha,\mu$ with center $X$. To prescribe exactly $X$ impose $\Re\varpi=0$. Positive values of the real function $F_p$ below represent squared scaled growth.

\begin{theorem}\label{th:high}
For all depths of Lemma~\ref{lem:wave} and small amplitudes there are common $N,M,P_*$ such that every nonreal root with $X+\alpha\ge N$ lies for a unique $p\ge P_*$ in \eqref{eq:detunings}, where $p\asymp\sqrt{X+\alpha}$, $|r|\le M$ and $\upsilon,\varpi$ are uniformly bounded in the scaled coordinates. Conversely for every $p\ge P_*$ there is on $r\in\mathcal I_p(X)$ a continuous real function $F_p(X,r)$
such that positive growth in the box is equivalent to $(pY/\rho)^2=F_p>0$, with unique $\upsilon$ and simple root. At feasible $r=\pm M$ we have $F_p<0$. Thus at fixed $X$ one can reach zero continuously by increasing $r$. Solve uniquely in the box for $\upsilon_c$ and define $D_p$ by
\[
             \partial_\varpi {\mathfrak D}(\upsilon_c,0)=0,\ D_p(X,r)=-{\mathfrak D}(\upsilon_c,0).
\]
Then
\begin{equation}\label{eq:sign}
  \operatorname{sgn}F_p=\operatorname{sgn}D_p,\ |F_p-D_p|\le (C/p)|D_p|,
\end{equation}
even for arbitrarily small or zero $D_p$. If the entire interval is feasible, both diagonal entries vanish for some real $(r,\upsilon)$ in $S(\upsilon,0)$. At every such point, with $b_*=S_{21}(\upsilon,0)$,
\begin{equation}\label{eq:real-height}
 H_p^{\rm box}(X)\ge\frac{\rho}{p}|b_*|(1-C/p).
\end{equation}
\end{theorem}

\paragraph{A commutator estimate}
Fix $\alpha$ and write $G_\mu=G_{\mu,\alpha}$. For smooth periodic $f$,
\[
 \|G_{\mu+\delta}-G_\mu\|_{2\to2}\le C|\delta|,\ \|[G_\mu,f]\|_{2\to2}\le C\sum_j |j f_j|.
\]
Here the parameters are real, $G=G_{H,J}$ and the constants are independent of $\mu,\alpha,H$. The flat symbol $T\tanh(HT)$ is uniformly Lipschitz in horizontal frequency, with $T$ the frequency length. This suffices for $\alpha=0$. For $\alpha>0$ write $L_0$ for the flat bulk inverse, $E$ for flat extension and $B=J-1$. Green's identity gives
\[
 G-G^0=\alpha^2 E^* B(1+\alpha^2 L_0 B)^{-1}E .
\]
We have $\|B\|_\infty<1/2$, $\|\alpha^2 L_0\|\le1$ and $\|\partial_\mu L_0\|\le C\alpha^{-3}$ by evaluating $\partial_\mu L_0=-2L_0D_\mu L_0$ modewise. Also $\|E\|\le C\alpha^{-1/2}$ and $\|\partial_\mu E\|\le C\alpha^{-3/2}$ since mode $j$ and its derivative are bounded by $2e^{-T_js}$ and $C T_j^{-1}e^{-T_js/2}$,
with $T_j^2=(j+\mu)^2+\alpha^2$, including reflected exponentials. Differentiate the product and sum using $G_\mu e^{ijz}=e^{ijz}G_{\mu+j}$.

\paragraph{Two real equations}
Take real $\upsilon,r$ and complex $\varpi$. Extend $(pY/\rho)^2$ to a signed variable $s$. Write $\operatorname{Lip}_\upsilon$ for the Lipschitz seminorm in $\upsilon$ alone.

\begin{lemma}\label{lem:tworeal}
Suppose $S$ is continuous in the real parameters, holomorphic in $\varpi$, with $S(\upsilon,\bar\varpi)=S(\upsilon,\varpi)^*$ and
\begin{equation}\label{eq:box}
 S(\upsilon,\varpi)=\diag(-r-\upsilon+\varpi,-r+\upsilon-\varpi)+C_p(\upsilon,\varpi),\ \|C_p\|\le B_0,\ {\rm Lip}_\upsilon C_p+\|\partial_\varpi C_p\|\le C/p .
\end{equation}
Let $r$ range over a closed subinterval of $[-M,M]$, possibly with other parameters. Assume these estimates on each prescribed bounded $r,\upsilon$ window and complex $\varpi$ disk for large $p$, with $B_0$ independent of the windows and $C$ allowed to depend on them. Put ${\mathfrak D}=\det S$ and define
\[
 I_1(\upsilon,s)=\frac{{\mathfrak D}(\upsilon,i\sqrt{s})-{\mathfrak D}(\upsilon,-i\sqrt{s})}{2i\sqrt{s}},
 \ I_2(\upsilon,s)=\frac{{\mathfrak D}(\upsilon,i\sqrt{s})+{\mathfrak D}(\upsilon,-i\sqrt{s})}2.
\]
Both expressions are independent of the square root and extend by series through $s=0$. Choose $M$ large, then symmetric closed intervals for $s,\upsilon$ and a slightly larger complex $\varpi$ disk. The following hold.
\begin{enumerate}
\item Solve $I_1=0$ uniquely for real $\upsilon=\upsilon(s)$, then $I_2(\upsilon(s),s)=0$ uniquely for real $s=F_p$, continuously in the other parameters. At $\upsilon=\upsilon(F_p)$, if $F_p>0$ then $\varpi=\pm i\sqrt{F_p}$ are simple zeros of ${\mathfrak D}$. If $F_p=0$ then $\varpi=0$ is exactly double.
\item For $\upsilon_c=\upsilon(0)$ and $D_p=-{\mathfrak D}(\upsilon_c,0)$ we have \eqref{eq:sign}, and at feasible $r=\pm M$ we have $F_p<0$.
\item If all $[-M,M]$ is feasible, some $(r_0,\upsilon_0)$ makes both diagonals of $S(\upsilon_0,0)$ vanish. At any such point, with $b_*=S_{21}(\upsilon_0,0)$,
\[
        F_p(r_0)=|b_*|^2(1+O(1/p)).
\]
\end{enumerate}
\end{lemma}

\begin{proof}
Write $S(\upsilon,0)=\bigl(\begin{smallmatrix}d-t&\bar b\\b&d+t\end{smallmatrix}\bigr)$ with real $d,t$. Compare with $S(\upsilon,0)+\varpi\diag(1,-1)$, whose determinant is $d^2-(t-\varpi)^2-|b|^2$. On a larger disk the determinant error and its $\upsilon$ Lipschitz constant are $O(1/p)$ by \eqref{eq:box} applied to $C_p(\upsilon,\varpi)-C_p(\upsilon,0)$
and its real $\upsilon$ difference quotients. Taking odd and even parts and applying Cauchy's formula gives
\[
 I_1=2t+E_1,\ I_2={\mathfrak D}(\upsilon,0)+s+E_2,\ \|E_j\|_\infty+{\rm Lip}_{\upsilon,s}E_j\le C/p ,
\]
also for negative $s$, with $E_2(\upsilon,0)=0$. Since $|d+r|,|t-\upsilon|,|b|\le B_0$ choose $M>2B_0+3$ covering the localization window, then $|s|\le S_0=10(M+B_0+1)^2$ and $|\upsilon|\le U_0$, $U_0>M+2B_0+2$. Enlarge both if necessary, take disk radius greater than $\sqrt{S_0}+1$ and finally take $p$ large.

For real $s$, $I_1$ changes sign across the $\upsilon$ interval and
\[
 I_1(\upsilon,s)-I_1(\upsilon',s)=(2+O(1/p))(\upsilon-\upsilon').
\]
Thus $I_1=0$ determines a unique $\upsilon(s)$ with $t(\upsilon(s))=O(1/p)$ and $\operatorname{Lip}_s \upsilon\le C/p$. Substitution gives
\[
 I_2(\upsilon(s),s)-I_2(\upsilon(s'),s')=(s-s')(1+O(1/p)),\ I_2(\upsilon(0),0)=-D_p .
\]
Since $|D_p|\le (M+B_0)^2+B_0^2+1$ the endpoint signs differ, giving a unique $F_p$. Taking $s=F_p,\ s'=0$ yields \eqref{eq:sign} even for $D_p=0$. Compactness and uniqueness imply continuity. At feasible $r=\pm M$ one has $|d|>|b|+2$, so at $\upsilon_c$ we have ${\mathfrak D}(\upsilon_c,0)>0$ and $F_p<0$. For $s>0$, ${\mathfrak D}(\upsilon,-i\sqrt{s})=I_2-i\sqrt{s}\,I_1$,
so the two equations characterize nonzero imaginary roots. At fixed $\upsilon$ we have $\Im\partial_\varpi {\mathfrak D}(\upsilon,-i\sqrt{s})=2\sqrt{s}\,\partial_s I_2\ne0$ since $\partial_s I_2=1+O(1/p)$. At $F_p=0$ we obtain ${\mathfrak D}(\upsilon_c,0)=\partial_\varpi {\mathfrak D}(\upsilon_c,0)=0$,
$\partial_\varpi^2{\mathfrak D}(\upsilon_c,0)=-2\partial_s I_2(\upsilon_c,0)=-2+O(1/p)$.

For a full interval solve $t=0$ uniquely for continuous $\upsilon_0(r)$. Since $d=-r+O(1)$ changes sign, $d(\upsilon_0(r))$ has a zero. At any such $r_0$ write $\upsilon_0=\upsilon_0(r_0)$. Only off-diagonal products contribute to the determinant derivative, giving $|\partial_\varpi {\mathfrak D}(\upsilon_0,0)|\le C|b_*|/p$. By the slope of $I_1$ and \eqref{eq:box},
\[
 |\upsilon_c-\upsilon_0|+|d(\upsilon_c)|+|t(\upsilon_c)| \le C|b_*|/p,\ |S_{21}(\upsilon_c,0)-b_*|\le C|b_*|/p^2 .
\]
Thus $D_p=|b_*|^2(1+O(p^{-2}))$ and \eqref{eq:sign} gives the claim without dividing by $b_*$, differentiating in $r$ or assuming uniqueness of $r_0$.
\end{proof}

\begin{proof}[Proof of Theorem~\ref{th:high}]
Take real $\mu$ and bounded complex $\omega-X$. Support $\chi$ in $s<h_*/4$ with value one near zero. The trial extension residual estimate in Section~\ref{sec:two-mode} uses only uniform bounds there. By slice contraction in Section~\ref{sec:depth} and Green's identity,
\[
 \|G Uv+\partial_s W_{\rm tr}(0)\|
 \le \int_0^H\|(\mathscr B W_{\rm tr})(s)\|\,\dd s
 \le C\|v\|_{\mathcal D_R}.
\]
At infinite depth use the weak identity on the compactly supported trial extension. Completing the square gives \eqref{eq:real-pencils} without \eqref{eq:body-inverse}. Localization in Section~\ref{sec:two-mode} varies only $\omega$ and is therefore uniform in depth. Frequency derivatives of the error $E$ in \eqref{eq:real-pencils} follow by Cauchy estimates on a larger disk.

Fix $X,r$ and increase real $\mu$ by $\delta$. Then $g,A$ stay fixed and $\phi$ increases by $\delta(g-z)$. Write $T=D_\mu-\omega/a$. After subtracting the leading diagonal, the change in $U^\sharp TmTU$ comes from $U^\sharp(Tm l+ l mT-ml^2)U$ and is a bounded multiplier times $\delta$. Use the commutator bound with $\sum|j(e^{i\delta(g-z)})_j|\le C|\delta|$ for $|\delta|\le1$.

Indeed for $B_\delta=e^{i\delta(g-z)}$ the normal difference between $U^\sharp,U$ is
\[
 B_\delta^{-1}(G_{\mu+\delta}-G_\mu)B_\delta
   +B_\delta^{-1}[G_\mu,B_\delta].
\]
This avoids differentiating $e^{i\phi}$ in a commutator. Thus $E$ from $\mathcal D_R$ to $L^2$ is uniformly Lipschitz in real $\mu$, also on a larger frequency disk since $e^{\pm i\phi}$ stay bounded. With $Q$ the complementary projection, Lemma~\ref{lem:comphom} gives $(Q\mathcal A Q)^{-1}:L^2\to\mathcal D_R$ of size $O(1/p)$. In $(\upsilon,\varpi)$ varying $\upsilon$,
the derivative $2(D+\theta)/p:\mathcal D_R\to L^2$ stays bounded, so the inverse identity gives Lipschitz constant in $\upsilon$ of order $O(p^{-2})$. This proves \eqref{eq:box}. The correction $C_p$ consists of the retained entries of $E$, $(\upsilon-\varpi)^2/p^2$ and back substitution. The retained modes have bounded $\mathcal D_R$ norm and the bound on $E$ for $|\omega-X|\le1,\ |\theta|\le2$ precedes the box choice.

For each box the last two terms are at most one for large $p$, allowing $B_0$ as stated. For the direct columns use $\partial_\varpi\omega=\rho/p$. For back substitution use its $O(1/p)$ bound on a larger disk and Cauchy's formula. With real $\mu$ fixed, $U^\sharp(\varpi)=U(\bar\varpi)^*$ and $P(\bar\omega)=P(\omega)^*$ imply $\mathcal A(\bar\varpi)=\mathcal A(\varpi)^*$
and $S(\upsilon,\bar\varpi)=S(\upsilon,\varpi)^*$.
For other parameters use continuity of the bulk formula for $\alpha>0$ and at $\alpha=0$ use $\|G-G^0\|\le C\alpha$. Composition is strongly continuous on fixed vectors. Apply it first to retained columns and then use the inverse identity and local complementary bounds. For $h$ tending to infinity use Lemma~\ref{lem:depth-comparison}.

Apply Lemma~\ref{lem:tworeal}. When $F_p>0$, $\upsilon(F_p)$ gives in \eqref{eq:detunings} a real $\mu$. Take $\varpi=-i\sqrt{F_p}$. By ${\mathfrak D}=0$ choose a nonzero kernel vector $x$. By Section~\ref{sec:two-mode}, $Wx$ has retained coordinates $x$ and $\mathcal A W x=0$. Lemma~\ref{lem:domain} gives
the eigenvector with second component $v=UWx$ and first $b^{-1}(\omega-aD_\mu)v$. Conversely every nonreal root in the box satisfies the two equations by invertibility on the complement. Holomorphic invertible transformations preserve simplicity. Continuity of $F_p$ and $F_p(X,M)<0$ give the path to zero. At simultaneous diagonal zeros use $\rho\sqrt{F_p(r_0)}/p$ as a lower bound to get \eqref{eq:real-height}.
\end{proof}

\begin{corollary}\label{cor:realinv}
For $(\upsilon,s)$ in the real box of Theorem~\ref{th:high} with fixed margins,
\[
 |s-F_p(X,r)|+|\upsilon-\upsilon(F_p(X,r))|\le C\big(|I_1(\upsilon,s)|+|I_2(\upsilon,s)|\big).
\]
If $s=\eta^2>0$ and ${\mathfrak D}(\upsilon,\tau\pm i\eta)=0$ for small real $\tau$, the right side is at most $C|\tau|$ uniformly as $\eta\to0^+$.
\end{corollary}

\begin{proof}
The first slope gives $|\upsilon-\upsilon(s)|\le C|I_1(\upsilon,s)|$, so substitution in $I_2$ costs at most $C|I_1(\upsilon,s)|$. Apply the second slope and $\operatorname{Lip}_s \upsilon\le C/p$. For shifted conjugate zeros use bounds on ${\mathfrak D}',{\mathfrak D}''$ on a larger disk. The even part uses ${\mathfrak D}'$. For the odd part compare the following expression at $\tau$ and zero.
\[
 \frac{{\mathfrak D}(\upsilon,\tau+i\eta)-{\mathfrak D}(\upsilon,\tau-i\eta)}{2i\eta}
 =\frac12\int_{-1}^1\partial_\varpi {\mathfrak D}(\upsilon,\tau+it\eta)\,\dd t .
\]
\end{proof}

\begin{corollary}\label{cor:index}
At each nonreal root of Theorem~\ref{th:high} the pencil $P(X)$ has trivial kernel and $\operatorname{ind}_-P(X)=p$. For fixed $X,\mu$ the higher of two distinct orders has strictly larger $\alpha$.
\end{corollary}

\begin{proof}
At real $\upsilon$ and $s=(pY/\rho)^2>0$ the even part at fixed $\upsilon$ gives $\det S(\upsilon,0)=I_2(\upsilon,0)=-s(1+O(1/p))<0$. Apply Lemma~\ref{lem:comphom} at $\varpi=0$ for the same physical parameters. The complement gives $p-1$ negative directions and the two-mode matrix one more, with trivial kernels. At fixed $X,\mu$ the form of $P(X)$ is nonincreasing in $\alpha$
by minimization, including at zero. The index is nondecreasing, proving the ordering.
\end{proof}

\subsection{Collisions at bounded frequencies}\label{sec:compact}
Fix $h_-=h_*>0$ and $h\in[h_-,\infty]$. For $q>0$ use $\tanh(\infty\,q)=1$. Set $f(q)=f_h(q)=\sqrt{q\tanh(hq)}$, $f(0)=0$, $c_0=f(1)$, $u=f'(1)$ and $d=c_0-u$. We continue to use $\beta=\alpha^2$ and $\omega=X-iY$. For two roots of $P$ counted with multiplicity in a disk centered on the real axis put $A=(\omega_1+\omega_2)/2$, $B=-(\omega_1-\omega_2)^2/4$. By symmetry $A,B$ are real and $B>0$ exactly for a nonreal pair, when $X=A$ and $Y=\pm\sqrt B$. At the origin $(\mu,\alpha,\omega)=(0,0,0)$ the flat zero mode contributes two roots and modes $\pm1$ one each. We call the two roots separating on the zero-mode scale fast and the other two slow.

Other double collisions are called ordinary, of order $p$ equal to the absolute mode difference.

\begin{theorem}\label{th:compact}
For any $M<\infty$ there are $\ee_0,C,c>0$ depending only on $M,h_-$ such that for $0<\ee<\ee_0$ all nonreal roots in $|X|+\alpha\le M$ are simple with $|Y|\le C\ee^2$. At fixed $X$ each such root lies on a continuous path of roots over real parameters ending at $Y=0$, possibly in a larger bounded set independent of $h,\ee$. Locally a free real parameter and $X$ give a signed function $B$ uniformly Lipschitz in $X$. Holding the free parameter fixed, vary $X$ within a uniform positive radius.

While $B>0$ the pair realizes $Y^2=B$, and at the first $B=0$ it coalesces at $X$. Ordinary orders are bounded and at order $p$ we have $|Y|\le C\ee^p$. In the cluster at the origin we also have
\[
          \alpha\le C|\mu|\le C^2 |X|,\ |Y|\le C|\ee|\,|X|.
\]
\end{theorem}
To prove Theorem~\ref{th:compact}, we construct local coordinates at each multiple root. A finite cover by smaller neighborhoods leaves room for continuation to $B<0$.

\paragraph{Estimates at small wave numbers}
By Lemma~\ref{lem:wave} the coefficients $a,b,m$ are uniformly analytic near $c_0,1,c_0^2$, with $H=h+O(\ee^2)$ and $\|J(\cdot,s)-1\|_\infty\le C|\ee|e^{-s}$. The order $n$ coefficient shifts modes by at most $n$.

Let $q_j=\sqrt{(j+\mu)^2+\alpha^2}$. The flat Dirichlet--Neumann multiplier $\mathsf N_H=\diag(q_j\tanh(Hq_j))$ vanishes at $q_j=0$ and has symbol $q_j$ at infinite depth. Mode $j$ of the Poisson extension and zero-trace inverse has kernels
\[
 P_q(s)=\frac{\cosh(q(H-s))}{\cosh(qH)},\ K_q(s,t)=P_q(\max(s,t))\int_0^{\min(s,t)}\cosh(qv)\,\dd v ,
 \ q=q_j.
\]
At infinite depth $P_q(s)=e^{-qs}$. Use continuous limits at $q=0$, only under decaying weights at infinite depth for the inverse. Denote these operators by $\Pi,K$. We have $0\le P_q\le1$ and $0\le K_q\le\min(s,t)$ with $q$ derivatives bounded by $Cs$ and $C(s+t)\min(s,t)$ since $x\tanh x$ has bounded derivative and $P_q(\max(s,t))\cosh(qv)$ is at most one. Let $\mathcal U$ consist of fields with finite $\sup_s(1+s)^{-1}\|U(\cdot,s)\|_2$,
and put $L=J-1$. Kernel bounds and decay of $L$ give
\begin{equation}\label{eq:compact-operator}
 U=(I+\beta K L)^{-1}\Pi v,\ G=\mathsf N_H+\beta\Pi^* L(I+\beta K L)^{-1}\Pi .
\end{equation}
On bounded boxes the series converges in $\mathcal U$ by the modal supremum bound on $L^2_z$ and $\int_0^\infty(1+t)^2e^{-t}\,\dd t<\infty$. For $\mu$ difference quotients use for $K$ the bound $(s+t)\min(s,t)\le 2st$ and for $\Pi$ the bound $Cs$. The extra depth factor in the integral $\Pi^*$ is absorbed by exponential decay. For smooth data and $\alpha>0$, $LU$ is square integrable,
so $KLU$ has finite energy by coercivity. Then $U=\Pi v-\beta KLU$ gives the required extension by uniqueness. For $\alpha=0$ use the flat solution. Taking the normal trace by $\partial_s K_q(0,t)=P_q(t)$ gives the second identity, with $\Pi^*$ denoting integration against $P_q$. Density gives bounds for $G-\mathsf N_H:L^2\to L^2$ and its $\mu$ derivative of order $O(|\ee|\beta)$. For the $\alpha$ derivative the bound is $O(|\ee|\alpha)$.

Difference quotients suffice at the cusp $q_j=0$. The flat operator $\mathsf N_H:H^1\to L^2$ is uniformly Lipschitz. The pencil $P(\omega)$ is holomorphic in $\omega$ and real symmetric for real parameters and frequency.

\paragraph{The mean of the two frequencies}
Flat frequencies are $c_0 k\pm f(\sqrt{k^2+\beta})$, $k\in\mu+\mathbb Z$. The function $f$ is strictly increasing and strictly concave by concavity of the geometric mean and strict concavity of $\tanh$ at finite depth. For $k,k+p$, $p\ge1$, put $r_1=\sqrt{k^2+\beta}$, $r_2=\sqrt{(k+p)^2+\beta}$. Equal signs force $c_0 p=|f(r_1)-f(r_2)|\le f(p)\le c_0p$, possible only for $p=1$ with a zero wave number. Opposite signs require
$f(r_1)+f(r_2)=c_0p$. For $p=1$ we have $f(r_1)+f(r_2)\ge f(r_1+r_2)\ge f(1)$, with equality only if $\beta=0$ and $k=-1$ or $0$. For $p=2$ the point $(k,\beta)=(-1,0)$ with carriers $-1,1$ belongs to the same quadruple cluster. Same-carrier roots agree only at zero wave number. Of any three distinct carriers two must have the same sign, forcing a zero wave number. Since $f(q)/q$ decreases strictly, the others can only be $\pm1$.

For any holomorphic determinant $F$ with precisely two zeros inside a positively oriented circle $\Gamma$ and none on it, set
\[
  m_j=\frac1{2\pi i}\oint_\Gamma \omega^j F'(\omega)/F(\omega)\,\dd\omega,
  \ A=m_1/2,\ B=A^2-m_2/2.
\]
With multiplicities, $F(\omega)=g(\omega)((\omega-A)^2+B)$ with $g$ nonvanishing on the closed disk. Comparing determinants on a slightly larger neighborhood controls derivatives and power sums, then $g$ and $1/g$ on the boundary and throughout the disk, even at coalescence. At an ordinary collision take the Schur complement $S$ on the retained projection $I_0$ with $Q=1-I_0$,
\[
 S=I_0 P I_0-I_0 P Q(QP Q)^{-1}QP I_0 .
\]
Lemma~\ref{lem:domain} reduces chains to those of $S$. The determinant order counts their total length. Indeed the entry of least vanishing order divides the others locally, so holomorphic row and column operations diagonalize inductively. The flat complementary inverse is bounded from $L^2$ to $H^2$ by quadratic growth and separation of finitely many modes. A Neumann series and Rouch\'e's theorem for $\det S$ preserve the pair.

For $\beta>0$ the functions $A,B$ converge in $C^1$ to
\[
 A^0=c_0(k+p/2)+(f(r_1)-f(r_2))/2,\ B^0=-D^2/4,\ D=f(r_1)+f(r_2)-c_0p .
\]
Near $\beta=0$ the Lipschitz norm of the difference in $(k,\alpha)$ tends to zero. Neither carrier vanishes, and the possible cusp lies in the complement between two factors of order $O(\ee)$.

For fixed $p$ we have $S_{12}=O(\ee^p)$ since a shift $j\ne0$ requires order $|j|$ and flat inverses preserve modes. To justify the expansion freeze $H=H(\ee)$ in the flat kernels. On $0\le s\le H(\ee)$ expand in an independent complex amplitude $\epsilon$ the weight $J(\epsilon,s)-1$ with its own reflection parameter $Q_{H(\epsilon)}$. By Lemma~\ref{lem:wave} the bound $e^{-2nh+ns+Cn|\epsilon|^2}$ gives
$O(|\epsilon|e^{-s})$ on a smaller disk. Expand surface factors likewise. The frozen flat pencil differs by $O(\ee^2)$, preserving complementary invertibility. Multiply series, use Cauchy bounds and set $\epsilon=\ee$. There is a unique real $\omega_*$ nearby with $S_{11}=S_{22}$ since the flat diagonal slopes are $2f(r_1),-2f(r_2)$. As $(\omega-A)^2+B=(\omega-\omega_1)(\omega-\omega_2)$, the quotient $\det S/((\omega-A)^2+B)$ is nonvanishing,
uniformly bounded away from zero by the boundary comparison and negative on the real diameter by the flat sign. For $B>0$ evaluate at $\omega_*$ to obtain $cB\le-\det S(\omega_*)\le S_{12}(\omega_*)^2$, proving the growth bound and simplicity.

At the flat collision write $w_i=f'(r_i)/r_i$. Then
\[
 \det\frac{\partial(A^0,D)}{\partial(k,\beta)}
 =\frac{w_1w_2}2\big[c_0(w_1^{-1}+w_2^{-1})-p\big]>0 .
\]
Indeed $\sum w_i^{-1}>\sum r_i^2/f(r_i)\ge(r_1+r_2)^2/(c_0p)\ge p/c_0$. At interior points use $(A,D)$ as coordinates, with $D$ the flat detuning. Freeze the invertible derivative $J_*$ there. On a smaller ball and depth interval and for small amplitude the coordinate map $\Phi$ satisfies $\|J_*^{-1}\Phi'-I\|\le1/2$. For target $w$ the map $z\mapsto z+J_*^{-1}(w-\Phi(z))$ contracts the closed ball into itself if the center moves at most half its radius.

This gives uniform inverse bounds and a common image rectangle. At its positive $D$ endpoint $B^0<0$, hence $B$ remains negative. From positive growth in an inner rectangle fix $A=X$ and increase $D$ to the first $B=0$.

At $\beta=0$ we must have $k>0$ or $k<-p$ since on $[-p,0]$ the sum is at most $2f(p/2)\le c_0p$ with equality only at the origin $p=2,k=-1$. On the right $A^0_k=c_0+(f'(k)-f'(k+p))/2>0$ and similarly on the left. For each small $\alpha\ge0$ solve $A(k,\alpha)=X$ by uniform monotonicity in $k$, giving a uniformly Lipschitz inverse in $X$ even at the infinite-depth cusp for integral $\mu$.

For fixed flat $X$ the $\beta$ derivative of $D$ is the positive determinant above divided by $A^0_k$. Fix small $\alpha_1>0$, then reduce the $X$ interval and amplitude to get $B|_{\alpha=\alpha_1}<0$. Increasing $\alpha$ reaches zero growth without differentiating $B$ in $\beta$ at the cusp.

\subsection{The quadruple root at the origin}\label{sec:origin}
Reduce to modes $0,\pm1$, writing $S$ for the complement matrix. Lift $\mu$ near zero and let $r=\sqrt{\mu^2+\alpha^2}$. Use the basis $1,E=(e^{iz}+e^{-iz})/\sqrt2,O=(e^{iz}-e^{-iz})/\sqrt2$ with indices $0,E,O$. The remaining flat entries at zero satisfy $c_0^2j^2-f(|j|)^2>0$ for $|j|\ge2$, so the complementary inverse persists. At $\mu=\alpha=\omega=0$ the first two columns of $S$ vanish exactly.

Constants lie in the kernel. In \eqref{eq:wave} put $V=c-aZ'$ and $B_{\rm v}=-aW'$. Differentiating Bernoulli gives $2W'+ca'=0$ and $2W'=a^2 J_0'$, hence
\[
 Z'(bW'-aV')=W'+aa'J_0+a^2 J_0'/2=0,\ m V'=-B_{\rm v}.
\]
The pullback $V-iB_{\rm v}=c-c/(Z'+iW')$ of complex velocity is holomorphic because the conformal derivative is nonzero for small waves. The bottom condition gives a Neumann condition for horizontal velocity, with bounded extension at infinite depth. Cauchy--Riemann gives $G_{0,0}V=B_{\rm v}'=D_0mD_0V$. The first cosine coefficient of $V$ is $\ee/c_0+O(\ee^2)$. Hence for small nonzero amplitude the projections of this kernel vector and the constant span $\operatorname{span}\{1,E\}$.

At zero amplitude check directly. Reflection $z\mapsto-z$ sends $D_\mu$ to $-D_{-\mu}$ and $J$ is even. Thus $S(-\mu,\alpha,-\omega)=R_0 S(\mu,\alpha,\omega)R_0$ with $R_0=\diag(1,1,-1)$. Equal parities give even entries and opposite parities odd entries under reversal of $(\mu,\omega)$. At $r=0$ the determinant $\det S$ vanishes to order at least four in $\omega$ since its upper $2\times2$ block is $O(\omega^2)$ and its connections are
$O(\omega)$. The flat determinant is $\omega^4(\omega^2-4c_0^2)$. Since $c_0$ is bounded below and $c_0|j|-f(|j|)$ is uniformly positive for $|j|\ge2$ by concavity, compactness and linear growth, choose a radius $\delta$ smaller than half the gap and half $\inf_h c_0$. Keep the complement invertible in the closed disk. The flat boundary modulus is at least
$\delta^4(4\inf_h c_0^2-\delta^2)$. By \eqref{eq:compact-operator} reduce $|\ee|,|\mu|,\alpha$ until the perturbation is less than half this value. Rouch\'e's theorem gives four roots. Thus at $r=0$ zero has multiplicity exactly four.

For $r>0$ set
\[
 v=\mu/r,\ t=r\tanh(Hr),\ \sigma=\sqrt t,\ \ell=r/\sigma .
\]
Write $x=Hr$ with $H=\infty$ for $x=\infty$. Uniformly,
\[
\begin{array}{c|ccc}
 &x\le1&1\le x\le 2&x\ge 2\\\hline
 t&\asymp Hr^2&\asymp r&\asymp r\\
 \ell^2=r^2/t&\asymp 1/H&\asymp r&\asymp r
\end{array}
\]
Indeed $\ell^2-r=2r/(e^{2x}-1)\in[0,1/H]$. At fixed $\alpha$,
\[
 r\partial_\mu\log t=v(1+2x/\sinh(2x)),\ r\partial_\mu\log\ell=\tfrac12 v(1-2x/\sinh(2x)).
\]
The expressions have limiting values at both ends and absolute bounds $2,1/2$. Thus $r\partial_\mu$ preserves orders below. Keeping $Hr$ is essential when $r$ and $1/h$ are comparable.

In particular $\ell^2\le r+1/H$ and
\[
 1-u\ell\ge c_*>0 .
\]
Indeed $0<u<c_0$ and at finite depth $c_0<\sqrt h$. By compactness $\inf_h u,\inf_h d>0$ and $\sup_h u/\sqrt h<1$, with ratio zero at $h=\infty$. Use $H-h=O(\ee^2)$ and reduce $r,|\ee|$. Let $R=r+|\omega|$ and let $S^{\rm f}$ denote the exact flat three-mode matrix at depth $h$ with $r\tanh(hr)$ replaced by $t$. Then
\begin{equation}\label{eq:ordinary}
 S-S^{\rm f}=
 \begin{pmatrix}
 O(\ee^2 R^2)& O(\ee R^2)& O(\ee R)\\
 *& O(\ee^2 R^2)& O(\ee^2 R)\\
 *& *& O(\ee^2)
 \end{pmatrix}.
\end{equation}
Stars follow by transpose symmetry. The bounds allow one $r\partial_\mu$ at fixed $\alpha,\omega$. Separate the flat multiplier to avoid continuing $q_0$ through zero.
Denote the reduction with $\mathsf N_H$ in place of $G$ by $S^{\rm a}$. The constant entry $-t$ cancels in $S^{\rm a}-S^{\rm f}$. For $j\ne0$ choose a common complex neighborhood in $(\mu,\beta,\ee)$ with $\Re q_j\ge |j|/2$. Since $H=h+O(\ee^2)$ we have $\Re(Hq_j)\ge c h |j|$ and $q_j\tanh(Hq_j)-q_j=O(|j|e^{-ch|j|})$, with zero difference at infinite depth.

Thus $S^{\rm a}-S^{\rm f}$ is bounded and holomorphic in $(\mu,\beta,\omega,\ee)$ by the surface estimates and the complementary Neumann series.
A shift from $0$ to $\{\pm1\}$ costs one order, diagonal corrections and the shift from $-1$ to $1$ cost two. Thus $0E,0O$ carry $\ee$ and $00,EE,EO,OO$ carry $\ee^2$. For $\beta=0$ we have $S^{\rm a}=S$, so the exact kernel kills the constants of $00,0E,EE$ at $\mu=\omega=0$, and reflection removes linear terms. The entries $0O,EO$ are odd. For $OO$ no extra vanishing is used. Counting $\beta$ as order two gives \eqref{eq:ordinary}.

Put $N=G-\mathsf N_H$. By \eqref{eq:compact-operator} we have $\|N\|_{2\to2}\le C|\ee|\beta$. In the retained entries $00,EE,EO,OO$ this gains $|\ee|$ since first-order shifts are adjacent. Write back substitution as $-U_1 V_1^{-1} W_1$ with complementary block $V_1$ and connections $U_1,W_1$. With or without $N$, $U_1,W_1$ are $O(|\ee|)$ and $V_1^{-1}$ is $O(1)$.

Use block norms $H^2\to L^2$ and the reverse inverse norm on $|j|\ge2$. Remove $N$ by telescoping, using the inverse identity. Each difference retains at least one $N$ and one connection, so costs $O(\ee^2\beta)$. Thus $S-S^{\rm a}$ obeys \eqref{eq:ordinary}.

Applying $r\partial_\mu$ preserves analytic orders and the bounds for $N$ by kernel differentiation and the inverse identity. In $\omega=r\zeta$ coordinates with fixed bounded $\zeta$ the extra $r v\zeta\,\partial_\omega$ is controlled by Cauchy on a larger $\zeta$ disk.

By parity and the second-order weight of $\beta$, subtracting the value of $S^{\rm a}_{OO}-S^{\rm f}_{OO}$ at $(\mu,\beta,\omega)=0$ leaves $O(\ee^2R^2)$. For $r>0$ on the bounded $\omega=r\zeta$ disk we have $R\asymp r$. Before eliminating $S_{00}$ we will verify $|S_{00}|\ge ct$.

Denote a frequency scale temporarily by $b$. For $b=\sigma,r$ define
\[
 D_b=\diag(\sigma,b,1),\ F_b(\zeta)=\det\big(D_b^{-1}S(b\zeta)D_b^{-1}\big).
\]
In the $E,O$ basis the flat diagonal entries agree and are $O(R^2)$. The mixed entry is $2c_0(d\mu-\omega)+O(R^3)$. By \eqref{eq:ordinary} on bounded $\zeta$ disks,
\[
 \begin{aligned}
 &F_\sigma(\zeta)=-4c_0^2[(\zeta-c_0\ell v)^2-1]
                  (\zeta-d\ell v)^2+O(\sigma^2+\ee^2),\\
 &F_r(\zeta)=-4c_0^2[\ell^2(\zeta-c_0 v)^2-1]
                  (\zeta-dv)^2+O(r^2+\ee^2).
\end{aligned}
\]
Indeed $r/b,b/\sigma$ are bounded and the normalized upper triangle is
\[
\begin{pmatrix}
 (b\zeta-c_0\mu)^2/t-1+O(\ee^2)&O(\ee b/\sigma)&O(\ee b/\sigma)\\
 *&O(1)&2c_0(d\mu/b-\zeta)+O(b^2+\ee^2)\\
 *&*&O(b^2+\ee^2)
\end{pmatrix}.
\]
Each product involving $0E,0O$ has at least two such factors. In all other products $EE$ occurs only with $OO$. The slow error allows one $r\partial_\mu$ since $r\partial_\mu\log t$ is bounded.

Compare also at depth $h$ with the exact flat determinant $F_r^0$ at $\ee=0$ and $H=h$. First keep $t$ fixed and replace $S$ by $S^{\rm f}$ in the normalized matrix. Except for $0E,0O$ all changes are $O(\ee^2)$, hence so is the determinant change. Replacing $t$ by $r\tanh(hr)$ changes only entry $00$. Put $\varphi(x)=2x/\sinh(2x)$. Then $\varphi(x),x\varphi'(x)$ are bounded. Integrating the derivatives of
$\log\tanh(Hr)$ and $r\partial_r\log\tanh(Hr)=\varphi(Hr)$ in $\log H$ and using $|\log(H/h)|\le C\ee^2$ bounds both changes by $O(\ee^2)$. At infinite depth this step is void. Thus $F_r-F_r^0=O(\ee^2)$ also after one $r\partial_\mu$.

Let $\ell\le K$ and choose $\gamma>0$ with $4\gamma(1+K)<c_*$. Use fast centers $c_0\ell v\pm1$ and slow center $dv$ with radii $\gamma$ and $\gamma/2$. The other fast-scale center $d\ell v$ stays at least $c_*$ away. In the slow disk $|\ell(\zeta-c_0v)|\le 1-c_*+K\gamma$. Thus the two leading determinants are bounded away from zero on their circles.

The three disks in original units are disjoint. Since $\sigma^2\le r$ they lie in the initial counting disk for small $r,|\ee|$. Rouch\'e's theorem gives one simple real root in each fast disk by conjugation and two roots in the slow disk, all within $\gamma/2$ of their respective scaled centers.

Write $B^{\rm flat}$ for the flat slow value of $B$ at the same $(h,\mu,\alpha)$. Power sums on the slow circle give
\[
 A=d\mu+O(r(r^2+\ee^2)),\ \partial_\mu A=d+O(r^2+\ee^2),\ |B-B^{\rm flat}|\le C\ee^2 r^2,\ |\partial_\mu B|\le Cr .
\]
Indeed set $w=\zeta-dv$. On $|w|=\gamma$ integrate logarithmic derivatives of $F_r(w+dv)$ and the leading term of the slow determinant with weights $w,w^2$. The latter sums vanish, so both sums are $O(r^2+\ee^2)$ even after one $w$ at fixed $r\partial_\mu$ since $r\partial_\mu v=1-v^2$ and frequency derivatives follow by Cauchy. Thus $(A-d\mu)/r,B/r^2$ and their weighted derivatives are $O(r^2+\ee^2)$.

Comparing instead with $F_r^0$ gives $|(B-B^{\rm flat})/r^2|\le C\ee^2$. Since $B^{\rm flat}\le0$ we obtain $Y^2\le C\ee^2 r^2$ on the positive set.
At $\mu=0,\alpha>0$ reflection gives $A=0$. Extend continuously by $A(0,0)=B(0,0)=0$. Since $\inf_h d>0$, at fixed $\alpha$ and $r>0$ we have $0<c\le\partial_\mu A\le C$. Integrate separately across $r=0$ to get $c|\mu|\le |A|\le C|\mu|$ and a common Lipschitz inverse.

It remains to exclude growth in a cone about the transverse axis. The sign is determined by a coefficient at zero frequency. With $s_*=\tanh h$ we have at the origin
\[
 S_{OO}=-A_{\rm st}\ee^2+O(\ee^3),\ A_{\rm st}=\frac{9-12s_*^2+13s_*^4-2s_*^6}{4s_*^3}>0 .
\]
Denote coefficient extraction by $[\ee^n\cos(jz)]$. For $W_2=[\ee^2\cos 2z]W$,
\[
 Z'=1+\ee s_*^{-1}\cos z+\ee^2(s_*+s_*^{-1})W_2\cos 2z+O(\ee^3).
\]
The second harmonic in Bernoulli gives
\[
 2W_2+s_*\big(3/(2s_*^2)+1/2-2(s_*+s_*^{-1})W_2\big)=0,
 \ W_2=(3+s_*^2)/(4s_*^3).
\]
In $m/s_*=(a^2Z'/s_*)/(1+a(aW')')$ the numerator and denominator have coefficients of $\ee\cos z$ equal to $-3/s_*,-s_*$ and of $\ee^2\cos 2z$ equal to $3/s_*^2+1-3(s_*+s_*^{-1})W_2,\,3-4s_* W_2$. Division gives
\[
 {}[\ee^2\cos 2z]m
  =(s_*^2-3)W_2+3/s_*-7s_*/2+s_*^3/2=-A_{\rm st},\ 4s_*^3 A_{\rm st}=(3-2s_*^2)^2+7s_*^4+2s_*^4(1-s_*^2)>0 .
\]
For $D_0mD_0$ the entry $1,-1$ has factor $-1$, giving $A_{\rm st}\ee^2/2+O(\ee^3)$ in the pencil. Two first-order shifts can only pass through the retained zero mode. As $S_{EE}=0$, symmetry gives $S_{OO}$ equal to $-2$ times this off-diagonal entry. At $\beta=0$ the $OO$ entry is analytic and even by half-period translation, so the remainder is $O(\ee^4)$. At infinite depth $A_{\rm st}=2$.

On the complex slow disk $|S_{00}|\ge c t$, with $S_{00}\le-c t$ on its real diameter, since $S_{00}/t=\ell^2(\zeta-c_0v)^2-1+O(\ee^2)$ and $|\ell(\zeta-c_0v)|\le1-c_*+K\gamma$. Eliminate the constant mode to obtain on $E,O$ the matrix $L$ with $L_{ij}=S_{ij}-S_{i0}S_{0j}/S_{00}$. By \eqref{eq:ordinary},
\[
 L_{EO}=2c_0(d\mu-\omega)+O(r(r^2+\ee^2)),\ L_{EE}-L_{OO}=O(\ee^2).
\]
On a smaller disk the $\omega$ derivative of the first error is $O(r^2+\ee^2)$. Thus a real $\omega_*=d\mu+O(r(r^2+\ee^2))$ solves $L_{EO}=0$. By $\det L/r^2=F_r/(S_{00}/t)$ this normalized determinant on the circle is $-4c_0^2(\zeta-dv)^2+O(r^2+\ee^2)$. Both roots are inside the half-radius, hence $|(\omega-A)^2+B|\asymp r^2$ there. The quotient $\det L/((\omega-A)^2+B)$ and its reciprocal are holomorphic and uniformly bounded by the maximum principle.

It is negative on the diameter by the endpoint signs. Hence for $B>0$,
\[
 cB\le-\det L(\omega_*)\le (L_{EE}-L_{OO})^2/4\le C\ee^4 .
\]
Choose small $\delta>0$ and consider $|\mu|\le\delta\alpha$. At $\omega_*$ the flat $EE$ and $OO$ entries both equal
\[
   -c_0u\,\alpha^2+O(\mu^2+\omega_*^2+r^4).
\]
The corrections to $S_{EE}$ and $S_{OO}$ are respectively $O(\ee^2 r^2)$ and $-A_{\rm st}\ee^2+O(\ee^3+\ee^2 r^2)$ by parity and \eqref{eq:compact-operator}. Eliminating the constant changes $EE$ by at most $C\ee^2 r^4/t$ and $OO$ by at most $C\ee^2 (|\mu|+|\omega_*|+\beta)^2/t$, using odd vanishing in $\mu,\omega$ and the bulk factor $\beta$.

By $r^2/t\le C$ and $|\omega_*|\le C(\delta+r^2+\ee^2)r$ these are bounded by $C\ee^2 r^2$ and $C\ee^2(\delta+r+\ee^2)^2$ respectively. Choose $\delta$ small and then $r,|\ee|$ small. We obtain $L_{EE}\le-c\alpha^2$ and $L_{OO}\le-c(\alpha^2+\ee^2)$. Thus $\det L(\omega_*)>0$ excludes $B\ge0$. Together with the slow-root estimates this proves the cone and growth estimates.

Fix a small rectangle $|\mu|\le m_1,0\le\alpha\le a_1$ for the slow estimates. With lower slope $c$ take $0<X_1<c\min(m_1,\delta a_1)$ where $\delta$ is the cone constant. For $|X|\le X_1$ and $0\le\alpha\le a_1$ the equation $A=X$ determines $\mu$ uniquely, with $|\mu|\le |X|/c$, continuously in $X,\alpha$. At $\alpha=a_1$ we have $B<0$. If $|X|<X_1/2,\ \alpha<a_1/2$ and $B>0$, the cone bound gives $X\ne0$. Increase $\alpha$ to the first zero of $B$. The path avoids $r=0$. The inverse and squared growth are uniformly Lipschitz in $X$ by the slow-root estimates. In all three cases follow $Y=\pm\sqrt B$ to frequency $X$. If $B<0$ after varying $X$, use $\max(B,0)$ with the same Lipschitz bound. Zero is realized on the axis by Corollary~\ref{cor:plane}.

We finish the proof by checking that these neighborhoods exhaust all possibilities. Equation~\eqref{eq:growth} and Lemma~\ref{lem:wave} bound $|Y|$. Bounds on $|X|,\alpha$ bound the flat wave numbers since $c_0$ is bounded below and $f(q)\le\sqrt q$. Compactify by $1/h$ and lift $\mu$ locally. The flat multiple set is compact. Choose outer neighborhoods and contours so that ordinary complementary form perturbations are below half the flat gap as in Corollary~\ref{cor:compact-index}. Choose smaller open sets in $(1/h,\mu,\alpha,\omega)$
with closure inside and room to vary the mean and free parameter. At the origin impose $|X|<X_1/2,\alpha<a_1/2$ and small $|\mu|,|\omega|$, selecting the slow pair only for nonreal points. Take a finite cover and common positive amplitude and $X$ radii.

If a sequence of nonreal roots escaped this cover as $\ee\to0^+$, a subsequence of parameters and frequencies would converge. The flat Dirichlet--Neumann operator is continuous from $H^1$ to $L^2$ even as $h\to\infty$, by $|q\tanh(hq)-q|\le C/h$. The pencils converge locally uniformly as operators from $H^2$ to $L^2$. A Neumann series rules out an invertible limit. At a simple root, scalar reduction and Rouch\'e's theorem give just one real root. Thus the limit is a multiple root, contradicting the choice of the cover.\qed

\begin{corollary}\label{cor:compact-index}
At each nonreal root in Theorem~\ref{th:compact}, $P(X)$ is invertible with $\operatorname{ind}_-P(X)=p$, counting the origin cluster as $p=2$.
\end{corollary}

\begin{proof}
At a flat ordinary collision with mean $X_0$ the branches $q\mapsto c_0q\pm f(\sqrt{q^2+\beta})$ are nondecreasing on the integer lattice, with equality only at the origin exception. At $X_0$ the left carrier takes the plus sign and the right the minus sign. Exactly the $p-1$ intervening modes satisfy $(c_0q-X_0)^2-f(\sqrt{q^2+\beta})^2<0$ and the exterior ones are positive. On the complement the absolute diagonal dominates $c(1+q^2)$. Denote the collision parameter by $\mu_0$.

At the actual mean $X$ the form change is less than $(c/2)(\|v\|_2^2+\|D_{\mu_0}v\|_2^2)$ by continuity and \eqref{eq:compact-operator}. The index stays $p-1$ with invertible complement. For $B>0$ the negative quotient gives $\det S(X)<0$, adding one negative direction. At the origin higher modes are positive, $S_{00}(X)<0$ and $\det L(X)<0$, giving two negatives. Indeed for a real block pencil $\bigl(\begin{smallmatrix}A_0&C^*\\ C&D_0\end{smallmatrix}\bigr)$,
replacing $w$ by $w+D_0^{-1}C v$ splits the form into $A_0-C^*D_0^{-1}C$ and $D_0$. This is invertible on the form domain since $v$ is finite-dimensional and the inverse maps into $H^2$. Thus inertia adds and nonsingularity follows.
\end{proof}

\begin{samepage}
\subsection{Coupling at a fixed resonance}\label{sec:ordinary-bands}
The preceding estimates bound the growth rate from above. To obtain a matching lower bound for its maximum we relate growth to one off-diagonal entry and show that the leading coefficient of this entry cannot vanish on an open resonance arc.\par
\end{samepage}

Use Theorem~\ref{th:compact}. Fix $p\ge2$ and consider $f(r_1)+f(r_2)=c_0p$, where $r_1=\sqrt{k^2+\beta}$ and $r_2=\sqrt{(k+p)^2+\beta}$. Let $k_e>0$ be the right endpoint at $\beta=0$ and set $X_e=c_0 k_e+f(k_e)$. At $\beta=0$ the sum is at most $c_0p$ on $-p\le k\le0$, increasing strictly outwards and strictly in $\beta$. Thus the arc determines $\beta$ uniquely for $k\in[-p-k_e,k_e]$.

By the positive Jacobian, $X=A^0$ increases strictly with $k$ from $-X_e$ to $X_e$. For $p=2$ the midpoint belongs to the quadruple cluster. Choose a nondegenerate closed interval $I\Subset(-1,1)$, excluding zero for $p=2$. Put $x=X/X_e$. Enlarge $I$ slightly within these constraints. For $x\in I$ take a small closed ball in the real wave numbers about the flat collision at $X$, retaining only the two roots within the contour. By compactness slightly larger balls remain in the ordinary coordinates $(k,\beta)$.

Use local lifts. Let $H_p^I(X)$ denote the maximum of zero and the positive growth rates in this neighborhood. By Corollary~\ref{cor:compact-index} the order is $p$, hence $H_p^I(X)\le H_p(h,\ee,X)$.

\begin{theorem}\label{th:fixed-order}
There exist $C,c,\ee_0>0$ depending only on $h_-,p,I$ such that for $h_-\le h\le\infty$ and $0<|\ee|<\ee_0$,
\[
 c|\ee|^p\le\max_{x\in I}H_p^I(X_e x)\le C|\ee|^p .
\]
\end{theorem}

\paragraph{The off-diagonal entry}
Write $S(\omega)$ for the Schur complement, $s_i=S_{ii}(X)$, $b(\omega)=S_{12}(\omega)$ and $b=b(X)$. Here $b$ denotes the coupling. Primes on $S$ and its determinant denote differentiation in $\omega$ at fixed wave numbers. For fixed $X$ call the point $s_1=s_2=0$ the center and denote $b$ there by $b_c$. At the flat collision let $C_p(h,x)$ be the coefficient for displacement $+p$ at order $\ee^p$.

By transpose symmetry in Section~\ref{sec:phys}, $S_{21}=S_{12}$. Here $C_p$ is scalar.

\begin{lemma}
For fixed $p,I$ the local center exists uniquely. The estimates \eqref{eq:local-center} and \eqref{eq:local-height} below are uniform in compactified depth, allowing zeros of $C_p$.
\end{lemma}

\begin{proof}
On these arcs $\beta$ is uniformly positive. In \eqref{eq:compact-operator} keep $H$ real and complexify $k,\beta,\omega$. The real parts of $q_j$ stay bounded below by a positive constant, giving uniform bounds on a common neighborhood and convergence as $h\to\infty$. For fixed $X$ the flat differentials of $s_i$ are $-2f(r_1)\dd(A^0+D/2)$ and $2f(r_2)\dd(A^0-D/2)$. The positive Jacobian makes $(s_1,s_2)$ uniform local coordinates, yielding a unique nearby center.

Set $s=(s_1,s_2)$. Fourier support gives $b,\partial_\omega b,\nabla_s b=O(\ee^p)$ while $s_i$ differ from their flat values by $O(\ee^2)$ on smaller complex neighborhoods. For $b_c$,
\begin{equation}\label{eq:local-center}
 \ee^{-p} b_c = C_p(h,x)+o(1)
\end{equation}
uniformly in $h$ and on a common complex neighborhood in $x$. Freeze $H$ at its actual value and expand the bulk and surface factors. The bulk correction decays like $e^{-s}$. Complementary inversion preserves the shift constraint. To reach order $p$ and shift $p$ each factor must have maximal positive shift. In flat inverses replacing $H$ by $h$ costs $o(1)$ since $H-h=O(\ee^2)$ and all modes have a common gap. These finite coefficients converge as $h\to\infty$, giving continuity of $C_p$ in compactified depth.

More precisely,
\begin{equation}\label{eq:local-height}
 H_p^I(X)=\frac{|b_c|}{2\sqrt{f(r_1)f(r_2)}}(1+O(\ee^2)),
\end{equation}
with $r_i$ evaluated at the flat collision. For a nonreal root $X-iY$ we have $\det S(X)\le-cY^2,\ (\det S)'(X)=O(Y^2)$ by the sign and uniform bounds on the quadratic quotient and its derivative. Hence
\[
 s_1s_2+cY^2\le b^2,\ s_2=\gamma_0 s_1+O(Y^2+|\ee|^p|b|),\ \gamma_0=-S_{22}'/S_{11}'>c .
\]
Absorb $|s_1|Y^2$ on a smaller neighborhood and complete the square to obtain $|s_1|+|s_2|+|Y|\le C|b|$. Since $|b-b_c|\le C|\ee|^p(|s_1|+|s_2|)$ we can replace the bound by $C|b_c|$. The uniformly Lipschitz inverse of $(s_1,s_2)$ puts all such parameters within $O(\ee^2)$ of the flat collision and inside the chosen ball. At $X$ the quotient is $-4f(r_1)f(r_2)+O(\ee^2)$
by contour comparison since diagonal corrections and back substitution start at second order. Also $s_1s_2\ge-C\ee^2 b_c^2$, proving the upper bound. Conversely set $s_1=0$ and write $F=\det S$, $z=Y^2$. Set both expressions
\[
 \frac{F(X-iY)-F(X+iY)}{-2iY},\ \frac{F(X-iY)+F(X+iY)}2
\]
equal to zero. They are regular at $z=0$. At the flat base point the first has $s_2$ derivative $2f(r_1)$, the second has derivatives in $s_2,z$ equal to zero and $4f(r_1)f(r_2)$. At $s_2=z=0$ the residuals are $O(|\ee|^p|b_c|),-b_c^2$. The implicit function theorem gives a real solution with $|s_2|+|z|=O(|\ee|^p|b_c|)$. As $s_1=0$ the even part is exactly $-b(0,s_2)^2+z(4f(r_1)f(r_2)+O(\ee^2+|s_2|+|z|))$,
where $|b(0,s_2)-b_c|\le C|\ee|^{2p}|b_c|$. Thus $Y^2=b_c^2(1+O(\ee^2))/(4f(r_1)f(r_2))$ without dividing by $b_c$.
\end{proof}

\paragraph{Nonvanishing on open arcs}

Fix $h,p$. Only finite coefficients are continued to $\beta<0$.

\begin{lemma}\label{lem:mero}
For integer $p\ge2$ and colliding wave numbers $k,k+p$ parametrize by $\theta=f(r_1)$. Write $R_j=\sqrt{(k+j)^2+\beta}$ for $0\le j\le p$ and $D_j=(c_0j-\theta)^2-R_j\tanh(hR_j)$ for the flat intermediate entries, $0<j<p$. Then $C_p$ continues meromorphically from ordinary arcs with $X>0$ along $-\infty<\theta<c_0p/2$, and $C_p\prod_{j=1}^{p-1}D_j$ is real analytic there and not identically zero.
\end{lemma}

\begin{proof}
Since $R_0=r_1,R_p=r_2$,
\[
 k=(R_p^2-R_0^2-p^2)/(2p),\ \beta=R_0^2-k^2,\ R_j^2=(1-j/p)R_0^2+(j/p)R_p^2-j(p-j),\ \omega=c_0 k+\theta.
\]
Reflection $(k,X)\mapsto(-p-k,-X)$ interchanges modes and preserves $S_{12}=S_{21}$. It suffices to test open arcs with $X>0$, where $k>-p/2$ and $\theta<c_0p/2$. Along the arc $\dd\theta/\dd k=-p w_1w_2/(w_1+w_2)<0$ with $w_i=f'(r_i)/r_i$. Thus open arcs give open $\theta$ intervals. For $p\ge3$ analyticity covers intervals meeting zero. At finite depth extend $f$ as an odd real analytic function and put
$R_0=f^{-1}(\theta),R_p=f^{-1}(c_0p-\theta)$. At infinite depth take $R_0=\theta^2,R_p=(p-\theta)^2$. Throughout $-\infty<\theta<c_0p/2$ we have $|R_0|+R_p>p$. For $0<\theta<c_0p/2$ a sum at most $p$ would give $c_0p=f(R_0)+f(R_p)<2f(p/2)\le c_0p$ by strict concavity. On the negative side use $f(q+p)<f(q)+c_0p$, and at $\theta=0$ use $f(p)<c_0p$.

Weighted Cauchy--Schwarz for $0<j<p$ gives $R_j^2\ge j(p-j)((|R_0|+R_p)^2/p^2-1)>0$, avoiding the exceptional midpoint for $p=2$.
For $i>j$ let $L_{ij}$ be the coefficient in $P(\omega)$ from $k+j$ to $k+i$ at order $\ee^{i-j}$. Only strictly increasing paths can achieve total shift $p$ at this order. Hence
\[
 C_p=\sum_{0=j_0<\cdots<j_m=p}(-1)^{m-1}
       \frac{\prod_{a=1}^m L_{j_a j_{a-1}}}
            {\prod_{a=1}^{m-1}D_{j_a}} .
\]
Let $J_a(s)$ be the bulk coefficient of order $a$ and mode $+a$. Starting at mode $j$ with $U_0=P_{R_j}$, the highest shift at order $n$ has zero top trace and Neumann bottom and solves
\[
 (-\partial_s^2+R_{j+n}^2)U_n=-\beta\sum_{a=1}^n J_a U_{n-a}.
\]
For signed $R_0$ at finite depth $P_{R_0}$ remains regular. At infinite depth near $\theta=0$ use $P_{R_0}=e^{-\theta^2s}$. Subsequent modes stay away from zero and $J_a$ decays exponentially. In a complex neighborhood of $\theta=0$ choose $\tau>0$ such that all subsequent $\Re R_j>3\tau$, $|J_a(s)|\le C_a e^{-3\tau s}$ and $|\theta|^2<\tau$. The initial extension grows at most as $e^{\tau s}$. The zero-trace kernel is
$(e^{-R_j|s-t|}-e^{-R_j(s+t)})/(2R_j)$. A first source decaying as $e^{-2\tau s}$ gives $O(e^{-\tau s})$, preserved at subsequent steps. The top derivative integrals likewise have integrable majorants. Thus all are holomorphic. Each path visits each intermediate mode at most once, so multiplication by $\prod_{j=1}^{p-1}D_j$ leaves only products of unvisited diagonals and $L_{ij}$, regular even at simultaneous zeros of $D_j$.

Let $\theta=-f(R)$ with $R\to\infty$ at fixed $p,h$. At both finite and infinite depth,
\[
 \begin{aligned}
 &R_p=(\sqrt R+c_0p)^2+o(R^{-1}),\ k=2c_0R^{3/2}+3c_0^2pR+O(\sqrt R),\\
 &R_j=R+2c_0j\sqrt R+c_0^2(3pj-2j^2)+O(R^{-1/2})\ (0<j<p),\\
 &D_j=-3c_0^2j(p-j)+O(R^{-1/2}),\ \beta=-4c_0^2R^3+O(R^{5/2}).
\end{aligned}
\]
The nonnegative flat kernel applied to one is at most $R_{j+n}^{-2}$, so its supremum norm as an operator is $O(R^{-2})$. Induction gives $\|U_n\|_\infty=O(R^n)$. Pairing the source using $\int_0^h P_{R_{j+n}}\,\dd s=O(R^{-1})$ yields $-U_n'(0)=O(R^{n+1})$. For $n=1$ use $J_1(0)=\coth h$ to get
\[
 -U_1'(0)=\beta\int_0^h P_{R_{j+1}}J_1 P_{R_j}\,\dd s
         =-2c_0^2\coth(h)R^2+O(R^{3/2}).
\]
The factor $D_\mu-(\omega/c)J_0$ has flat value $j-\theta/c_0$ and first upward coefficient $-(\omega/c_0)\coth h$. The first differential contribution is $-4c_0^2\coth(h)R^2+O(R^{3/2})$ and for $n\ge2$ at most $O(R^3)$. Subtraction gives $L_{j+1,j}=-2c_0^2\coth(h)R^2+O(R^{3/2})$ and $L_{j+n,j}=O(R^{n+1})$. A path with $m$ steps costs $O(R^{p+m})$.

Thus the term of order $R^{2p}$ comes only from unit steps and has coefficient
\[
 \frac{(-1)^{p-1}(-2c_0^2\coth h)^p}
 {\prod_{j=1}^{p-1}[-3c_0^2 j(p-j)]}.
\]
The asymptotics also exclude identically zero denominators. Vanishing of $C_p$ on an open arc would continue after clearing denominators to this large-$R$ region, a contradiction.
\end{proof}

\begin{proof}[Proof of Theorem~\ref{th:fixed-order}]
By Lemma~\ref{lem:mero} and reflection, $\max_{x\in I}|C_p(h,x)|$ is positive and continuous in compactified depth. Its minimum is positive. Equations \eqref{eq:local-center} and \eqref{eq:local-height} prove the assertion. Taking $p=2$ on $I_2=[1/3,2/3]$ gives a uniform quadratic lower bound for the maximum.
\end{proof}

For the purely analytic proof of Theorem~\ref{th:deep-spectrum} it suffices to evaluate the second-order coefficient at one interior point of the infinite-depth resonance curve.

\begin{proposition}\label{prop:deep-quadratic}
There exist $q_2>0,\ \ee_2>0,\ c_2>0$ such that for $0\le e^{-2h}\le q_2$ and $0<\ee<\ee_2$,
\[
 H_2(h,\ee,3X_e(h)/8)\ge c_2\ee^2 .
\]
\end{proposition}

\begin{proof}
Work in the physical fluid at infinite depth. Set $t=(\ee/2)e^{iz}$ and $\delta=t\partial_t$, keeping only maximal positive shifts through $t^2$. Lower shifts cannot contribute in products or elimination. The shifted horizontal coordinate has increment $-iW$. Write $P$ for the surface horizontal derivative and $J$ for the Jacobian,
\[
 W=t+A t^2,\ T=\delta W,\ P=1+T,\ J=P^2-T^2 .
\]
In $2W+1/J=1$ the quadratic coefficient $4-2A=0$ gives $A=2$. Taking $a=J^{-1},\ b=(1-a\delta(aT))/P$ gives $J=1+2t+8t^2,\ m=a^2/b=1-2t-4t^2$. Speed corrections have zero shift.

Let $\kappa_j=k+j,\ R_j=(\kappa_j^2+\beta)^{1/2}$. In physical coordinates $x_{\rm ph},Y_{\rm ph}$ the harmonic function $e^{i\kappa_j x_{\rm ph}+R_j Y_{\rm ph}}$ times $e^{i\alpha y_\perp}$ decays downwards. Its trace and unnormalized normal derivative pulled back with the surface measure factor, after removing the carrier, are
\[
 f_j=\exp((\kappa_j+R_j)W),\ (R_jP+\kappa_j T)f_j .
\]
With $\mathcal D_j=\kappa_j+\delta-XJ$ the column of the pencil on this trace is
\[
 C_j(t)=\mathcal D_j(m\mathcal D_j f_j)-(R_jP+\kappa_jT)f_j,\ c_{jn}=[t^n]C_j(t).
\]
Distinguish the column $C_j(t)$ from the coefficient $C_2(h,x)$ at $p=2$. At collision $c_{00}=c_{20}=0,\ c_{10}\ne0$. Subtract $t c_{01}/c_{10}$ times the second column from the first to eliminate the middle row, with multiplier $(\ee/2)c_{01}/c_{10}$ before removing carriers. The trace matrix is unit lower triangular and the added last trace multiplies a zero diagonal. Thus the coefficient of $\ee^2$ is
\[
 C_2(\infty,x)=\tfrac14(c_{02}-c_{11}c_{01}/c_{10}).
\]
Take $k=-15/32,\ X=9/32,\ \beta=99/1024$, giving $R_0=9/16,\ R_1=\sqrt{97}/16,\ R_2=25/16$, $X_e=3/4$ and $x=3/8$. Substitution yields
\[
 (c_{01},c_{02},c_{10},c_{11})
 =\left(\frac{33}{64},\frac{6501}{2048},\frac{1-\sqrt{97}}{16},
 \frac{\sqrt{97}-793}{512}\right),\ C_2(\infty,3/8)=\frac{25047-1089\sqrt{97}}{32768}>0 .
\]
Here $\beta$ and the intermediate denominator are bounded away from zero. At $x=3/8$ transversality and continuity give, after reducing $q_2$, the estimate $|C_2(h,3/8)|\ge C_2(\infty,3/8)/2$. Reduce $\ee_2$ and apply \eqref{eq:local-center} and the lower estimate for $Y^2$.
\end{proof}

\section{Analytic continuation of the inverse phase}\label{sec:phase}
The reduction in Section~\ref{sec:two-mode} uses a phase $y=g(z)$ to make the principal part of the pencil constant. To estimate the coupling of distant modes we must locate the nearest singularity of the coefficients in $y$. The conformal projection may cease to be locally invertible before we reach that singularity. We therefore pass through the transport coordinate $\xi$ and follow the branch of $\xi(y)$ selected by the real wave.

We first state the continuation theorem and derive the reflection equations. We construct the limiting contour in two depth ranges. Section~\ref{sec:continued} then shows how to deform it at positive amplitude. For sufficiently deep water, Section~\ref{sec:deepcircle} gives a direct proof of the same theorem without the interval computations.

\subsection{The physical inverse and its first singularity}\label{sec:physical-branch}
Fix $h_*>0$ and put $q=e^{-2h}\in[0,e^{-2h_*}]$, $S=(1-q)/(1+q)$, with $q=0$ at infinite depth. Use the wave of Section~\ref{sec:wave} with speed $c>0$ and Bernoulli constant $D_{\rm B}$. Set $H=h+\av W$ and $Q_H=q e^{-2\av W}$. For the first cosine coefficient $\ee$ of $W$ let $r_{\ee}=\ee/2$ and take the direction parameter $\theta=X^2/\beta$ with $\beta>0$.

Here $\xi$ again denotes the transport coordinate. Distinguish the still-water reflection factor $q$ from the actual factor $Q_H$. We work near $X/\alpha=0$. Write $M$ for the reciprocal of $Z'^2+W'^2$, $B$ for the complex tangent factor and $\ell=y_\xi$. The exponential coordinates for $z,\xi,y$ are $x,u,\zeta$.

Denote the physical horizontal coordinate by $x_{\rm ph}$ to distinguish it from $x$. Set
\[
\begin{aligned}
 &a_0=(Z'-iW')^{-1},\ a_1=(Z'+iW')^{-1},\ M=a_0a_1,\ 2W+c^2 M=D_{\rm B},\\
 &a=cM,\ b=\frac{1+a(aW')'}{Z'},\ \rho=\av{a^{-1}}^{-1},
 \ \xi'=\rho/a,\ V=b/(\rho a),\ v=\rho c V,\ B=c a_1/\rho,\\
 &2U=D_{\rm B}+\theta,\ Y_{\rm s}=W\circ z(\xi),\ \ell=\frac{\sqrt V(1-Y_{\rm s}/U)^{1/4}}
 {\av{\sqrt V(1-Y_{\rm s}/U)^{1/4}}_\xi},\ y_\xi=\ell,\\
 &x=r_{\ee} e^{iz},\ u=r_{\ee} e^{i\xi},\ \zeta=r_{\ee} e^{iy},\ F_{\rm tr}^2/\beta=(c^2 M+\theta)/\rho^2 .
\end{aligned}
\]
Real maps fix the origin and real roots are positive. Write $F_z,m_z$ for coefficients in the $z$ coordinate, with subscripts indicating coordinates. From $F_z^2=(X/a)^2+\beta/M$ and $m_z=a^2/b$ we have $F_z=(\rho/a)F_{\rm tr}$ and $\sqrt{F_z/m_z}\,\dd z=\sqrt{F_{\rm tr}V}\,\dd\xi$. Hence $y$ is the normalized phase of the real pencil. Since $z_\xi=a/\rho$,
\[
 \partial_\xi Z(z(\xi))-i\partial_\xi W(z(\xi))
     =\frac{a}{\rho a_0}=\frac{c a_1}{\rho}=B .
\]
Thus $B$ agrees with the expression in Section~\ref{sec:normal}. A unit is a locally nonvanishing analytic function. A common disk has radius bounded below uniformly. The endpoint coordinate $m$ below is denoted in Section~\ref{sec:normal} by $m_{\rm e}$ to restore the notation $m=a^2/b$.

\begin{theorem}\label{th:physical-branch}
On $0\le q\le e^{-2h_*}$ there are common $\ee_*,\theta_*>0$ such that for $0<\ee<\ee_*$ and $0\le\theta\le\theta_*$ the inverse fixed by $\xi(0)=0$ has a single-valued analytic continuation $\xi(y)$ to $-\Sigma<\Im y\le0$ satisfying $\xi(y+2\pi)=\xi(y)+2\pi$. On $\Im y=-\Sigma$ the only singularity modulo $2\pi$ is $y=-i\Sigma$, where
\[
 \Sigma=\log(1/\ee)+\mathfrak S(q,\ee^2,\theta).
\]
The function $\mathfrak S$ is real analytic near the closed parameter box. Set $m=M+\theta/c^2$, $\zeta_c=r_{\ee} e^\Sigma$ and $s=\log(\zeta_c/\zeta)$. At the critical preimage $m$ is a regular coordinate, $B,V$ are units, $\ell=m^{1/4}L(m)$ and $s=m^{5/4}E(m)$ with $L(0),E(0)>0$. The local inverse contains a common sector $|\arg s|<\pi/2+\eta_0$ with $\eta_0>0$. Outside a fixed small neighborhood of the critical value in $-\Sigma\le\Im y\le0$,
$B,V,\ell,F_{\rm tr}/\sqrt\beta$ and their reciprocals have common analytic disks and bounds in $y$, equivalently in relative $\zeta$ distance. At the endpoint $B,V,L,E$ and their reciprocals are bounded and analytic on a common disk in $m$, equivalently in $s^{4/5}$. For small $0<|s|$ with $\Re s\ge0$ one can take a disk of radius $c_*|s|$ in $y$ with uniform $c_*>0$. Constants may depend on the lower depth bound.
\end{theorem}
Since $|\zeta|=r_{\ee} e^{-\Im y}$, downward continuation corresponds to moving out from $|\zeta|=r_{\ee}$. The line $\Im y=-\Sigma$ becomes $|\zeta|=\zeta_c$. With logarithm zero at $\zeta_c$ we have $s=-i(y+i\Sigma)$. This $s$ is unrelated to fluid depth. Lemma~\ref{lem:count} counts preimages with multiplicity by winding, even if the boundary image intersects itself.

In the limit $q=\ee^2=0$ with $u$ fixed we have $c=\rho=a_1=v=D_{\rm B}=1$. The reflection equations and initial data $\partial_{\log u} M=M-1$, $M=1-2u+O(u^2)$, $x/u\to1$ give
\begin{equation*}
 M=1-2u,\ x=u e^{-2u},\ Y_{\rm s}=u,\ u_c=(1+\theta)/2,\ \ell=(1-u/u_c)^{1/4}.
\end{equation*}
The conformal derivative vanishes at $u=1/2$ and the phase derivative at $u=u_c$, distinct for $\theta>0$. With $m=2(u_c-u)$ the derivative $\dd\log u/\dd m$ is nonzero at $m=0$, so integration changes exponent $1/4$ into $5/4$. At positive amplitude retain the terms $(r_{\ee}^2/x)^n$ of \eqref{eq:reflection} even at $q=0$. Oddness of $y-z$ and $\xi-z$ fixes the integration constants through $\ee^2=0$.

For $\theta>0$ the positive ray passes $M=0$ before $m=0$. By Lemma~\ref{lem:turn} at the former $b$ vanishes to the same order as $a$ and $V$ remains a unit. Both $B,\ell$ are nonzero, but $g'=\rho\ell/a$ diverges and $|\ell|\asymp\theta^{1/4}$. Thus Theorem~\ref{th:physical-branch} alone does not yield uniform ellipticity of the bulk problem up to the critical line. Section~\ref{sec:normal} compares the actual operator for fixed small $\delta>0$ on $|\Im y|\le\sigma=\log(\delta/\ee)$, then continues only the
finite differential expansion toward $\Sigma$. Proposition~\ref{prop:jump} controls fractional powers there. Elsewhere use Cauchy bounds on common inverse disks.

By Lemma~\ref{lem:wave} and parity, $\widehat W_n/r_{\ee}^n$ for $n\ge1$ is analytic in $(q,\ee^2)$ and bounded by $C^n$. Shift $n$ first occurs at order $\ee^n$. Since $W$ is even, negative modes in $x$ carry $(r_{\ee}^2/x)^n$.

For $r_{\ee}/K\le |x|\le d$ with fixed $K>1$ and small $d$ and amplitude, the modes and fixed logarithmic derivatives are bounded by $(C|x|)^n$ and $(Cr_{\ee}^2/|x|)^n$. The odd primitive of $\xi'-1$ has no logarithmic term by zero mean. Thus $\log(u/x)=O(|x|+r_{\ee}^2/|x|)$, also after one logarithmic derivative. Invert on a common small disk in $\log x$ by contraction. The near-identity inverses agree on overlaps. On the real axis $\xi$ is odd and $Y_{\rm s},V$ are even, with the half-period symmetry.

Similarly the odd primitive of $\ell-1$ gives $\log(\zeta/u),\ell-1=O(|u|+r_{\ee}^2/|u|)$ with the same derivative bound. On fixed compact subannuli all primitives, maps and inverses depend analytically on $(q,\ee^2,\theta)$. Indeed in $z$, $\partial_z y=\ell(\xi(z))\rho/a$ is even of mean one, formed by analytic operations and averaging from $W,M,V$ in $z$. Thus $y-z$ and $\xi-z$ retain the shift and parity restrictions with zero constant.

In particular at fixed small positive $x$ the ratios $u/x$ and $\zeta/x$ are analytic in $\ee^2$ with no integration constant depending on $\log r_{\ee}$. The disks cover the long inner annulus including $|u|\asymp r_{\ee}$. Indeed, $\ee^n e^{ijz}=2^j\ee^{n-j}x^j$. At fixed nonzero $x$, only the maximal shifts $j=n$ survive as $\ee\to0^+$. In this limit $x/u$ and $\zeta/u$ are normalized to one at zero.

\paragraph{Reflection equations}
Write $D=\rho c\,\partial_{\log u}=-ic^2M\partial_z$. From $2W'=-c^2M'$ we get
\[
 D\log x=c^2 M,\ DM=2iMW'=a_0-a_1,\ v=(1-Da_1)/a_1 .
\]
For the last identity put $P=Z',T=W'$. The right side is $P+iT+c^2 M^2(P-iT)(T'-iP')$. The imaginary coefficient is $T+c^2 M'/2=0$. Its real part multiplied by $P$ is
\[
 P^2+c^2M^2P(PT'-TP')
 =P^2+c^2MT'+c^2 M'T/2=1/M+c^2(MT)'=bP/M .
\]
Continue these identities from the real axis without dividing by $Z'$ elsewhere. Adding and subtracting the Fourier multipliers gives
\begin{equation}\label{eq:reflection}
 a_0^{-1}(x)=1+\sum_{n\ge1}\frac{2n(\widehat W_n/r_{\ee}^n)}{1-Q_H^n}
 \left(x^n+(Q_H r_{\ee}^2/x)^n\right),\ a_1^{-1}(x)=1+\sum_{n\ge1}\frac{2n(\widehat W_n/r_{\ee}^n)}{1-Q_H^n}
 \left((Q_Hx)^n+(r_{\ee}^2/x)^n\right).
\end{equation}
For $q>0$ the second series is the corresponding germ of $a_0(Q_Hx)^{-1}$. For each negative mode the factor $Q_H^{-n}$ from rescaling cancels $Q_H^n$. Thus the terms $(r_{\ee}^2/x)^n$ persist at $Q_H=0$.

\begin{lemma}\label{lem:turn}
At a point $M=0$ reached along the real branch suppose in local transport coordinates $A_1=a_1$ is a unit, $B_1$ analytic and $DA_1=c^2M B_1$. Lemma~\ref{lem:surface} and the independent construction in Section~\ref{sec:deepcircle} verify these hypotheses. Let $A_\dagger,B_\dagger$ be the values of $A_1,B_1$ at $M=0$. Then
\[
 A_1=A_\dagger+O(M^2),\
 v=A_\dagger^{-1}(1-c^2B_\dagger M)+O(M^2),\ b=M v=A_\dagger^{-1}M+O(M^2),\
 V=v/(\rho c).
\]
In particular $b/M$ extends as a unit across the turning point.
\end{lemma}

\begin{proof}
We have $DM=M/A_1-A_1$, hence $DM|_{M=0}=-A_\dagger\ne0$. In coordinate $M$ substitute $A_1'=c^2M B_1/(M/A_1-A_1)$ into $v=(1-DA_1)/A_1$. Also $\rho cV=cb/a=b/M$ on the initial annulus, giving the stated $b$ by continuation. In this coordinate
\[
 \frac{\dd\log x}{\dd M}=-\frac{c^2}{A_\dagger}M+O(M^2),\ \frac{\dd\log u}{\dd M}=-\frac{\rho c}{A_\dagger}+O(M).
\]
Since $1-Y_{\rm s}/U=c^2m/(2U)$, for fixed $\theta>0$ the point $M=0$ is regular for the phase. This calculation avoids inverting the conformal projection at the turn.
\end{proof}

\paragraph{The first disk of convergence}
Take $0<h\le\infty$ and $\ee^2=\theta=0$. Put $\delta=x\partial_x$, $\mathcal A=2W/S$, $P=1/a_0$ and $G=1-a_0$. Subscripts $q$ indicate evaluation at $qx$, integer subscripts $n$ the coefficient of $x^n$.

\begin{lemma}\label{lem:first-disk}
For some $0<R_0\le S/2$ the functions $\mathcal A,G$ are analytic in $|x|<R_0$, have strictly positive coefficients of positive degree and equal one at $R_0$. The only singularity on the circle is a square-root point at $R_0$. We have $\inf |B|>0$ and $\inf |v|>0$ on $|x|\le R_0$. The normalized maps $u(x),\zeta(x)$ are starlike and univalent in the open disk. For $t\notin2\pi\mathbb Z$,
\[
 |u(R_0e^{it})|<u(R_0),\ |\zeta(R_0e^{it})|<\zeta(R_0).
\]
\end{lemma}

\begin{proof}
By \eqref{eq:reflection} and Bernoulli,
\[
 P=1+S\sum_{n\ge1}\frac{n\mathcal A_n}{1-q^n}x^n,\ M=1-\mathcal A,\ MPP_q=1,\ P-P_q=S\delta\mathcal A .
\]
From $a_0-a_1=-S\delta(\mathcal A-\mathcal A^2/2)$ we obtain $G_n=Sn[x^n](\mathcal A-\mathcal A^2/2)/(1-q^n)$. Use $a_0+a_1=M(P+P_q)$, put $K_n=nS(1+q^n)/(1-q^n)$ and compare coefficients,
\[
 \mathcal A_1=2/S,\ \mathcal A_n=\sum_{j=1}^{n-1}
 \frac{K_n+K_j+K_{n-j}}{4(K_n-1)}\mathcal A_j\mathcal A_{n-j}
 \ (n\ge2).
\]
Here $K_1=1$ and $K_n$ is strictly increasing by $\sinh(2t)>2t$ for $t>0$. Also $K_n/n$ is nonincreasing, hence $K_j+K_{n-j}\ge K_n$. Each coefficient factor exceeds $1/2$, giving $\mathcal A_n,G_n>0$ by induction.

Let $R_0$ be the convergence radius of $\mathcal A$. The initial annulus gives $R_0>0$. In the disk $P,G$ are analytic. On the positive radius $P,P_q>0$, hence $\mathcal A<1$ and $R_0\le S/2$. If $\lim_{x\to R_0^-}\mathcal A(x)<1$, the equation
\[
 S\delta M=P_q-\frac1{MP_q},\ qR_0<R_0
\]
would continue the solution past $R_0$, contradicting Pringsheim's theorem since all coefficients of $\mathcal A$ are nonnegative. Thus $\mathcal A(R_0)=1$ and $1-G=MP_q$ gives $G(R_0)=1$. Both series converge absolutely on the closed disk. Away from $R_0$ on its circle $|\mathcal A|<1$, so the same equation continues the solution. At the endpoint use $M$ as coordinate,
\[
 \frac{\dd\log x}{\dd M}=\frac{SMP_q}{MP_q^2-1},\ \frac{\dd\log u}{\dd M}=\frac{SP_q}{MP_q^2-1},
\]
giving $\log(x/R_0)=-SP(qR_0)M^2/2+O(M^3)$ with nonzero square-root terms in both functions.

By $nq^n/(1-q^n)\le q/(1-q)$ we have $P(qR_0)-1\le q/(1+q)$, hence $G(qR_0)\le q/(1+2q)<1/3$. Further,
\[
 |SM\delta G_q|\le 2S\sup_{n\ge1}nq^n\le S/(eh)\le1/e ,
\]
with zero left side at infinite depth. Thus $B=1-G_q$ and $v=(1+SM\delta G_q)/(1-G_q)$ obey the lower bounds. In the disk $\Re M>0$ and $\delta\log u=1/M$. For $L=\delta\log\zeta$ we have
\[
 L=\sqrt v\,M^{-3/4},\ L^2=\frac{M^{-3/2}+S(\delta G_q)M^{-1/2}}{1-G_q}.
\]
Since $\arcsin(1/3)$ and $\arcsin(1/e)$ are below $\pi/8$, continuation from the positive branch gives $|\arg L|<3\pi/8+\pi/8=\pi/2$. Both logarithmic derivatives have positive real part, so the argument increases strictly by one turn on every circle. The argument principle gives starlikeness and univalence. Both $1/M$ and $L^2$ have nonnegative coefficients and positive constant and linear terms. For $0<r'<R_0$, $t\notin2\pi\mathbb Z$ their moduli at $r'e^{it}$ are strictly smaller than at $r'$. Integrate real parts radially using $u/x,\zeta/x\to1$ and integrability at the endpoint
to get both strict inequalities, already strict on any interior subinterval.
\end{proof}
Consequently the first disk cannot cover $|\zeta|<\zeta(R_0)$. At any other boundary point than $R_0$ the image lies inside that target disk. Coverage and continuity of the inverse would force a radial approach to converge to an interior point. We must therefore continue past the regular boundary points.

On the positive radius the first disk suffices for the reflections. Fix $q_0\in(0,1)$ and $R_0$. Choose $R'>R_0$, $r_1<R_0$ and $q_1>q_0$ so $q_1R'<r_1$. Choose $d>0$ small so the initial annulus covers $q_0d/4\le|x|\le2d$. Set $d_0=d$ and increase the outer radius from $d$ to $r_1$ in finitely many steps with $q_1d_{j+1}<d_j$. Restrict $q_0/2<|Q_H|<q_1$. On $d\le|x|\le d_{j+1}$ the value $a_1(x)=a_0(Q_Hx)$ comes from the preceding step. Use
\[
 c^2\delta M=1/a_1-a_1/M,\ a_0=M/a_1
\]
to continue to the next compact annulus. Since $M,a_1$ stay away from zero in the limiting map, each step works on a common parameter neighborhood. Local uniqueness identifies overlapping radial sectors. This supplies the reflected input near $R_0$. For $q_0=0$ take the reciprocal of the second series in \eqref{eq:reflection}, retaining the negative modes.

Along the positive axis use $u$ with $D M=M/a_1-a_1$ and $D\log x=c^2M$ across $M=0$. At the limiting endpoint $DM=-a_1(R_0)<0$ and along the path $B,V>0$. By continuous dependence and the implicit function theorem, for small positive amplitude and small $\theta\ge0$ the first positive zero of $m=M+\theta/c^2$ remains simple, preceded by $\ell>0$. In coordinate $m$ the derivative $\dd\log u/\dd m$ is a negative unit and $\ell=m^{1/4}L_1(m)$, hence $s=-\int_0^m \ell\,\dd\log u=m^{5/4}E(m)$,
with $L_1(0),E(0)>0$. Compactness makes the thresholds uniform for fixed $h_*>0$. We next exclude other directions.

\subsection{The limiting contour in transport coordinates}\label{sec:outer}
Here $\alpha$ denotes a sector half-angle. At $\ee^2=\theta=0$ write $a_0=1-G(x)$, $a_1=1-G(qx)$. Then
\[
 M=(1-G(x))(1-G(qx)),\ S\partial_{\log x}M=1/a_1-a_1/M,\ v=(1+SM\partial_{\log x}G(qx))/a_1,\ \ell=M^{1/4}\sqrt v .
\]
Here $c=\rho=\sqrt S$, $D_{\rm B}=S$, $\partial_{\log x}\log u=1/M$ and $G'(0)=2/(1-q)$. We seek a contour in $u$ or $x$ winding once around zero. On and inside it $M,a_1,v$ must be nonzero except at the positive endpoint, where $a_1,v$ remain units. On the positive radius $M$ decreases to zero, a simple zero in transport coordinates. Along the two outgoing boundary arcs $\arg M\to\pm\alpha$
with $2\pi/5<\alpha<3\pi/5$ and one-sided regularity in $M$. We require
\begin{equation}\label{eq:phase-gap} |\zeta|>\zeta_c\ \text{elsewhere on the outer boundary}. \end{equation}
Here $\partial_{\log u}\log\zeta=\ell$ with endpoint value taken from the positive ray.

By Lemma~\ref{lem:first-disk} the circle of convergence in $x$ gives the opposite inequality. For $0\le q\le4/5$ we use a circle in $u$ instead. The following coefficient criterion will give a strict minimum at its positive endpoint.

\begin{lemma}\label{lem:positivecoeff}
Write $Z=(1-w)^{1/4}=\sum Z_k w^k$ and let $P=\sum_{i=0}^n P_i w^i$ be a real polynomial with $P_0=1$. Put $t_+=\max(t,0)$ and fix $\ell_*$. If $[w^k]ZP<\ell_* Z_k$ for $1\le k\le n$ and
\[
 1-\sum_{i=1}^n(-P_i)_+\frac{Z_{n+1-i}}{Z_{n+1}}>\ell_*,
\]
the same strict coefficient inequality holds for all $k\ge1$.
\end{lemma}

\begin{proof}
For $j\ge1$ we have $Z_j<0$ with positive decreasing successive ratios $Z_j/Z_{j+1}=(j+1)/(j-1/4)$. For $k>n$ the quotient $Z_{k-i}/Z_k$ is a product of $i$ such ratios, decreasing in $k$. Thus
\[
 \frac{[w^k]ZP}{Z_k}
 \ge 1-\sum_{i=1}^n(-P_i)_+\frac{Z_{n+1-i}}{Z_{n+1}}>\ell_* .
\]
Multiply by the negative number $Z_k$.
\end{proof}

\begin{proposition}\label{prop:physical-branch}
For $0\le q\le4/5$ there exists $b_*>0$ such that in $w=u/b_*$ the closed disk $|w|\le1$ satisfies the above nonvanishing conditions, the endpoint conditions and \eqref{eq:phase-gap} with boundary $|w|=1$ and $\alpha=\pi/2$. There are $L\in\{3,\ldots,8\}$ and $Y>0$ such that $|q^Lx|\le Y$ throughout the disk and $G((1+2^{-18})Y)<1$ with convergence of this positive series. The intermediate factors $1-G(q^jx)$, $1\le j<L$, continued in $u$ are units.
\end{proposition}

\begin{proof}
Use $241$ consecutive closed rational cells with $\sum(L-1)=750$, as specified at the end of the proof. Uniform remainders cover each whole cell. Write $\partial=u\partial_u$ and $\mathcal I(\sum_{n\ge1}a_n u^n)=\sum_{n\ge1}(a_n/n)u^n$ on series without constant term. Here $b_j$ is the reciprocal reflection factor at level $j$. Set
\[
 C=1-M,\ x=u\exp(-\mathcal I C),\ g_j=G(q^jx),\ h_j=(x\partial_xG)(q^jx),\ b_j=1/(1-g_j).
\]
Initially $g_j$ and $h_j$ are composite germs. Put $G_n=[x^n]G$, $c_n=[x^n](1-M)$, with $G_1=2/(1-q)$ and $c_1=2/S$. From $S\partial_{\log x}M^2=2(G(qx)-G(x))$ and the product formula,
\[
 d_n=\tfrac12\sum_{i=1}^{n-1}c_i c_{n-i},\ G_n=\frac{d_n+\sum_{i=1}^{n-1}q^iG_iG_{n-i}}
 {1+q^n-(1+q)\sum_{i=0}^{n-1}q^i/n},\ c_n=d_n+\frac{1-q^n}{nS}G_n\ (n\ge2).
\]
The denominator is positive by $\tanh(nh)<nS$ and has derivative $(n-1)q^{n-1}-(2/n)\sum_{i=1}^{n-1}i q^{i-1}\le0$, also at $q=0$ by the polynomial expression. Using $q^{i-1}\ge q^{n-1}$ and $(1-q^n)/(nS)=(1+q)\sum_{i=0}^{n-1}q^i/n$ proves inductively that $G_n,c_n$ are nonnegative and nondecreasing, so upper bounds come from the right endpoint. In transport coordinates,
\[
S\partial C=1-g_1-(1-C)b_1,\ \partial g_j=(1-C)h_j,\ S(1-g_{j+1})h_j=b_j-b_{j+1}-S(1-g_j)h_{j+1}.
\]
The last equation differentiates the product at level $j$ in the conformal variable.

\paragraph{Finite expansions with parameter bounds}
Take truncation order $N$, direct composition order $m_0$ and parameter degree $d_0$ from the table. First scale by $v_0$ with $u=S^3(0.52+0.85q)v_0$ and work through degree $N$. Compute $E_k=\exp(-k\mathcal I C)$ from $\partial E_k=-kCE_k$. Use direct composition at level $L$ and for other levels and $C$ through $n\le m_0$. For $n>m_0$ solve the linear equations at that order from inside out with divisors $n-1/S$ and $nS-1$. Verify $(m_0+1)S>1$ at the right endpoint. For instance at $q=4/5$ we have $9S=1$,
but $m_0=12$ so order nine is computed directly. For $k>44\ge m_0$ bound the nonconstant part of $E_k$ by replacing $-k,C$ with $k,|C|$ in the recurrence, counting the contribution as error.

In each cell write $q=q_c+\delta t,\ |t|\le1$ with midpoint and half-width $q_c,\delta$. Retain a degree $d_0$ polynomial $P$ with uniform error $e_P$ and size $\|P\|+e_P$ in the absolute coefficient norm. For products add the two sizes times the opposite errors and the truncation tail. If an approximate reciprocal $A$ satisfies $e=\|1-PA\|+e_P\|A\|<1$, its error is at most $\|A\|e/(1-e)$. Use formal Newton iteration at the midpoint to propose a new scale $u=bv_0$,
where $b$ incorporates the first scaling. Verify $b>0$ and the bracketing inequalities below directly. Keep parameter errors separately for each $v_0$ coefficient and sum their absolute bounds for polynomial estimates.

\paragraph{Convergence on the circle}
Choose $R>1$ from the table. Let $C_N$ be the truncation of $C$ in $v_0$ through $N$. Take $M_*=1/250$ and $E_*=M_*R^{-N-1}$. Sum the parameter polynomial enclosing $C_N(1)$ before interval evaluation. Choose $\delta_0>0$ and verify
\[
 \delta_0<0.025,\ C_N(1-\delta_0)+E_*<1<C_N(1+\delta_0)-E_* .
\]
Put $s_0=(1+\delta_0)R$ and weight degree $i$ by $s_0^i$. Represent a nonnegative majorant by its own degree $N$ truncation and an upper bound on its total sum. Write $\operatorname{tail}$ for the latter minus the truncation at one. Apply addition, multiplication, geometric summation and exponentiation to both components, truncating the first at $N$. For majorants $C_*,G_j^*$ of $C,g_j$ keep the first $N$ coefficients fixed and provisionally bound the unknown tails by
$M_*,U_j$ for $1\le j<L$. Subtract only the head of the same majorant. For $A$ with $A(1)\le T$ and $\sum_{k=0}^N A_k$ enclosed by $[a_-,a_+]$ use $T-a_-$. Upper bounds on the dominated function alone cannot be subtracted.

With right endpoint $q_+$ and $S_-=(1-q_+)/(1+q_+)$ set
\[
 \begin{aligned}
 &d_*=(\sup b)s_0q_+^L,\ Y=d_*\exp\!\big((\mathcal I C_*)_{\le N}(1)+M_* /(N+1)\big),\ Y_+=(1+2^{-18})Y,\\
 &z_i=\widehat G_i Y_+^i,\ A=\sum_{i=1}^N z_i,\ H_0=\sum_{i=1}^N i z_i,\ K=\frac{(1+q_+)^2/2+q_+}{1-1/((N+1)S_-)} .
\end{aligned}
\]
Take $\widehat G_i$ as upward bounds for $G_i(q_+)$. Write $D_0,D_1$ for sums over $i,j\le N,\ i+j>N$ of $z_i z_j,i z_i z_j$. Since $c_n\le(1+q^n)G_n$, for $n>N$ the coefficients $G_n$ are majorized by $K$ times their self-convolution. Start with $N$ terms $\widehat G_i$ then recursively take $K$ times the self-convolution for $\widehat G_n$. Verify for $J=10^{-11}$ that
\[
 K(D_0+2AJ+J^2)<J,\ A+J<1,\ 2K(A+J)<1 .
\]
At $Y_+$ induction on partial sums gives $\sum_{i>N}z_i\le J$ since both constant terms vanish. Weighting by $i+j$ and symmetrizing gives for every derivative tail $T=\sum_{N<i\le m}i z_i$ the bound $T\le2K(D_1+H_0J+(A+J)T)$. With $X_*=d_*v_0\exp(\mathcal I C_*)$ we have $X_*(1)\le Y<Y_+$. For $g_L,h_L$ use
$\sum\widehat G_i X_*^i,\sum i\widehat G_i X_*^i$ with total bounds $A+J$ and $H_0+2K(D_1+H_0J)/(1-2K(A+J))$. Their degree $N$ truncations do not involve the unknown tail of $C_*$. This leaves an analytic margin for $|q^Lx|\le Y$. At $q=0$ use the same cell upper bound.

For $j=L-1$ down to one form
\[
 b_j^*=(1-G_j^*)^{-1},\ \widehat h_j=b_{j+1}^*\left(
 (b_j^*+b_{j+1}^*-2)/S_-+(1+G_j^*)h_{j+1}^*\right),
\]
starting with the innermost pair. Keep $\operatorname{tail}\widehat h_j$ but replace the head by bounds for the actual coefficients of $h_j$ to get $h_j^*$. Choose $U_j>0$, verifying total bounds below one for each $G_j^*$ and
\[
 \operatorname{tail}((1+C_*)h_j^*)<(N+1)U_j,\ W_*=\operatorname{tail}\big(G_1^*+(1+C_*)b_1^*-1\big)/S_-
       <(N+1)M_* .
\]
Fix $m>N$ and work modulo $v_0^{m+1}$. Weight degree $i$ by $t^i$ as $t$ increases from zero to $s_0$. The order $N$ heads obey the fixed bounds. At first contact of a tail of $C$ or $g_j$ with $M_*$ or $U_j$ the corresponding $\partial$ tail is at least $N+1$ times as large. This contradicts the equations and the strict bounds. No separate assumption on $h_j$ is needed since it is bounded successively from $g_j$ and the inner levels $g_{j+1},h_{j+1}$.

In detail write $[P]_N$ for truncation through $N$, $p_N=[C_*]_N$ and $H_{j,N}$ for the polynomial of bounds on the first coefficients of $h_j$ through $N$. The two head sums used are
\[
 [\widehat h_j]_N(1),\ [(1+p_N)H_{j,N}]_N(1).
\]
Subtract the first from the total for $\widehat h_j$ to obtain $E_j$. Only after adding $H_{j,N}(1)$ do we get the total bound for $h_j^*$. Thus the tail of $(1+C_*)h_j^*$ is bounded by
\[
 (1+p_N(1)+M_*)\big(H_{j,N}(1)+E_j\big)-[(1+p_N)H_{j,N}]_N(1).
\]
Subtract lower bounds in both steps. The second removes only degrees through $N$, retaining all higher convolutions. Pass to $m\to\infty$ to get absolute convergence and tail bound $W_*$ for $(\partial C)_{>N}$. The formal identities now hold analytically. At $1\pm\delta_0$ the omitted part of $C$ is bounded by $M_*R^{-N-1}=E_*$, so bracketing gives a real root $t_*\in(1-\delta_0,1+\delta_0)$. Set $b_*=bt_*$ and $v_0=t_*w$,
enclosing $t_*^i$ by one with error $(1+\delta_0)^i-1$.

\paragraph{Uniqueness of the endpoint and the phase estimate}
Fix the same real $q$ and bracketed root $t_*$ throughout. Use the Wiener norm $\|f\|=\sum_{j\ge0}|[w^j]f|$ for each $q$ separately. Parameter polynomials only bound these norms uniformly. Write $C_0,G_0,H_1$ for the heads of $C,g_1,h_1$ through degree $N$ in the new variable,
\[
 P_0=\frac{1-C}{1-w},\ F_0=1+\sum_{k=1}^{N-1}w^k\sum_{i=k+1}^N [w^i]C_0,\ D_v=1+S(1-C)h_1 .
\]
Since $C(1)=1$ the errors of $C_0,G_0,H_1,F_0$ are bounded respectively by
\[
 (e_c,e_g,e_h,e_f)=R^{-N-1}(M_*,U_1,\operatorname{tail}\widehat h_1,W_*).
\]
The last counts an omitted term of degree $i$ at most $i$ times. Let $n_c,n_g,n_h,n_f$ denote the head norms plus the errors. Verify $n_g<1$ and $n_v=1+S(1+n_c)n_h<2$. Thus $D_v$ is a unit and $D_{v0}=1+S(1-C_0)H_1$ has error at most $e_v=S((1+n_c)e_h+n_he_c)$.

Let $P$ be the expansion of $F_0^{1/4}D_{v0}^{1/2}(1-G_0)^{-1/2}$ through degree $n_0$ with constant one. Use $f(f^b)'=b f'f^b$, separating a fixed midpoint fourth root in $F_0^{1/4}$ to reduce interval width. For an approximate inverse $A_0$ with $\|1-PA_0\|<1$ set $J_P=\|A_0\|/(1-\|1-PA_0\|)$. Verify
\[
 d_1=\frac{J_P^4}{(1-n_g)^2}
 \left(\big\|((1-G_0)^2P^4-D_{v0}^2F_0)_{>n_0}\big\|
       +2(1+n_g)e_g\|P\|^4+2n_ve_v n_f+n_v^2e_f\right)<1 .
\]
For the same $q$ and $t_*$ the first $n_0+1$ coefficients of the polynomial residual vanish identically. Enclose all higher coefficients independently. Then $\|(1-g_1)^{-2}D_v^2P_0P^{-4}-1\|\le d_1$, showing $P_0$ is a unit. Continuation along the real segment gives $P_0(1)>0$. Therefore $M=(1-w)P_0$ has only the simple zero $w=1$
with $\arg M\to\mp\pi/2$ along $w=e^{it}$ as $t\to0^\pm$. For $0<w<1$ we have $\partial_{\log u}\log x=M>0$ so $x$ increases. If it reached the positive convergence endpoint of $G$ earlier, then $\dd x/\dd w\ne0$ and $1-g_1\ne0$ would allow $1-M/(1-g_1)$ to continue $G$ across that endpoint, contradicting positivity. Thus $M=(1-G(x))(1-G(qx))$ decreases strictly on this segment. Set $Q=(1-g_1)^{-2}D_v^2P_0P^{-4}-1$. Since $\|Q\|\le d_1<1$,
take $L_0=P(1+Q)^{1/4}$ with constant one. The binomial series $\sum_{j\ge1}|\binom{1/4}{j}|d_1^j=1-(1-d_1)^{1/4}$ gives
\[
 \ell=(1-w)^{1/4}L_0,\ \|L_0-P\|\le e_L=\|P\|\big(1-(1-d_1)^{1/4}\big).
\]
Write $Z=(1-w)^{1/4}=\sum Z_k w^k$, where $Z_k<0$ for $k>0$. In each cell choose $\ell_*$ as an upper enclosure of $6e_L+2^{-13}$. Verify
\[
 [w^k]ZP<\ell_* Z_k\ (1\le k\le n_0),\ 1-\sum_{i=1}^{n_0}(-P_i)_+\frac{Z_{n_0+1-i}}{Z_{n_0+1}}>\ell_* .
\]
By Lemma~\ref{lem:positivecoeff} this extends to every $k\ge1$. Along $w=e^{it}$ with $0<t\le\pi$ the logarithmic modulus increment is $\Re\int_0^t i\ell(e^{i\tau})\,\dd\tau$. Each positive-degree coefficient is multiplied by $-(1-\cos kt)/k$. Thus the main term is at least $\ell_*\int_0^t|Z|\sin((\pi-\tau)/8)\,\dd\tau$. Using the chord bound, monotonicity of $|Z|/\tau^{1/4}$ and $\int_0^t\tau^{5/4}\dd\tau/\int_0^t\tau^{1/4}\dd\tau=5t/9$,
the weighted sine average is at least $(4/9)\sin(\pi/8)>1/6$. Indeed for the probability measure $\dd\mu=\tau^{1/4}\dd\tau/\int_0^t s^{1/4}\dd s$ the covariance of $f(\tau)=|Z(e^{i\tau})|/\tau^{1/4}$ with $\tau$ is nonpositive since $(f(x)-f(y))(x-y)\le0$. Hence under weight $|Z|$ the mean of $\tau$ is at most $5t/9$, and the sine is bounded below by $(1-\tau/\pi)\sin(\pi/8)$.

The error is at most $e_L\int_0^t|Z|\,\dd\tau$. Taking $\ell_*$ at the upper endpoint for $6e_L+1/8192$ gives $6e_L\le\ell_*-1/8192$. Now $2\sin(\tau/2)\ge2\tau/\pi$ yields
\[
 \log|\zeta(e^{it})/\zeta(1)|\ge
 \frac{4}{5\cdot6\cdot8192}\left(\frac2\pi\right)^{1/4}|t|^{5/4}
 \ (0<|t|\le\pi),
\]
by conjugation for negative angles. This proves \eqref{eq:phase-gap}.
For $j_0\le j<j_1$ use cells $[j/D,(j+1)/D]$ and 176-bit Arb enclosures with rational grid endpoints.
\[
\begin{array}{rrrrrrrrr}
 j_0&j_1&D&N&L&m_0&d_0&100R&n_0\\\hline
 0&80&240&84&3&4&10&117&58\\
 80&120&240&96&3&4&10&116&65\\
 120&132&240&106&3&4&11&116&80\\
 198&216&360&124&4&6&11&114&86\\
 216&228&360&135&4&6&12&112&100\\
 228&240&360&149&5&7&12&111&104\\
 340&357&510&158&5&7&13&110&117\\
 350&367&500&185&6&8&13&109&138\\
 367&375&500&208&6&9&14&108&146\\
 375&395&500&247&7&11&15&107&198\\
 395&400&500&279&8&12&15&106&198
\end{array}
\]
In particular, outward rounding gives positive lower bounds for all eight quantities
\[
\begin{aligned}
 &(N+1)M_*-W_*,\ 1-n_g,\ 2-n_v,\ 1-\|1-PA_0\|,\ 1-d_1,\ \ell_*-6e_L,\\
 &\min_{1\le k\le n_0}\big(\ell_* Z_k-[w^k]ZP\big),\ 1-\ell_*-\sum_{i=1}^{n_0}(-P_i)_+\frac{Z_{n_0+1-i}}{Z_{n_0+1}} .
\end{aligned}
\]
The smallest recorded lower bound for the sixth, rounded down again, satisfies
\[
 \frac1{8200}<12207031177343097\cdot10^{-20}<\frac1{8192}.
\]
The stronger margin used above follows directly from the choice of $\ell_*$.
\end{proof}

\subsection{The limiting contour in shallow water}\label{sec:shallow}
We now construct a contour satisfying \eqref{eq:phase-gap} for $4/5\le q<1$, equivalently $0<S=\tanh h\le1/9$. In this range the reflection $x\mapsto qx$ may change the radius very little. In the logarithmic coordinate $w$ below it translates by $2h/S\ge2$.

Keep $\ee^2=\theta=0$ in the limiting equations of Section~\ref{sec:outer}. We work in the $x$ plane with $G=1-a_0$. In the shallow-water calculation $b$ denotes the reflected factor $1-G(qx)$ and $D$ a scalar function. The logarithmic derivative of $\zeta$ in Lemma~\ref{lem:shallow} and the condition $\zeta/x\to1$ fix the phase.

The only polynomial data needed below are the $66$ rational coefficients $p_{jk}$, $1\le k\le j\le11$, in Appendix~\ref{sec:rational-inputs}.

\begin{lemma}\label{lem:shallow}
Let $G$ be the germ with $G(0)=0,\ G'(0)=2/(1-q)$. Put $b=1-G(qx)$, $M=(1-G(x))b$ and impose $SxM_x=1/b-b/M$. Denote the positive endpoint of convergence by $x_c$ and set $w=-S^{-1}\log(x/x_c),\ t=\Im w$. For some $\Lambda\in(1.9126,1.9214)$ the function $G$ extends single-valuedly to the interior in the $x=x_c e^{-Sw}$ plane bounded by
\[
       \Re w=\max(-4|t|,0.15-\Lambda),\ |t|\le\pi/S .
\]
Identify the ends modulo $2\pi i/S$, with increasing $\Re w$ directed inwards. Except at the positive endpoint $M,b,D:=1+M\partial_w b$ are analytic and nonzero up to the boundary. Set $v=D/b$. At the endpoint use $\sqrt w$, with $M^2\sim 2b_c w$ and $b_c=1-G(qx_c)>0.902$. Choose branches positive on the positive radius and define the phase by $\partial_w\log\zeta=-SP$, $P=M^{-3/4}\sqrt v$ and, as $x\to0$, $\zeta/x\to1$.

Write $\zeta_c$ for the positive value at $w=0$. On the outer boundary,
\[
 \log\frac{|\zeta(w)|}{\zeta_c}
 \ge 0.018\,S\min\left\{1,\left(\frac{|t|}{0.035}\right)^{5/8}\right\}.
\]
Thus the sole minimum occurs at $w=0$. Every reflection satisfies $|qx|<x_c$.
\end{lemma}
We first identify the endpoint, then control the complex boundary by Proposition~\ref{sh:certificate} and prove single-valuedness on the lift. We need no global univalence of $\zeta$ on the source.

\begin{lemma}
The germ in Lemma~\ref{lem:shallow} is unique. Its positive endpoint $x_c$ satisfies $G(x_c)=1$. All positive-degree coefficients of $G$ and $1-M$ are strictly positive.
\end{lemma}

\begin{proof}
Write $[x^n]$ for coefficient extraction at degree $x^n$, $c_n=[x^n](1-M)$, $G_n=[x^n]G$ and $d_n=\sum_{j=1}^{n-1}c_j c_{n-j}/2$. Multiply by $M$, integrate and compare the product to get
\[
  c_n=d_n+(1-q^n)G_n/(nS),\ \big(1+q^n-(1-q^n)/(nS)\big)G_n
    =d_n+\sum_{j=1}^{n-1}q^jG_jG_{n-j}.
\]
For $n\ge2$ use monotonicity of $\tanh y/y$ and the double-angle identity to obtain
\[
 (1+q^n)\left(1-\frac{\tanh(nh)}{nS}\right)\ge \frac{S^2}{1+S^2}.
\]
Induction from degree one gives $0<c_i\le(1+q^i)G_i$ and $G_n\le K\sum_{j=1}^{n-1}G_jG_{n-j}$ with $K=3(1+S^2)/S^2$. The small solution of $Z=G_1 x+K Z^2$, namely $(1-\sqrt{1-4KG_1x})/(2K)$, majorizes $G$ coefficientwise with $G_1=2/(1-q)$. This gives $|x|<1/(4KG_1)$ uniformly for fixed $h_*>0$.

Let $R$ be the radius. At a first point in $(0,R)$ with $G=1$ we would have $b=1-G(qx)>0$ and $\partial_w(M^2)=2b-2M/b=2b>0$, impossible for an analytic square. Thus $G<1$ and $G(x)\ge G_1x$ gives $R\le1/G_1$. If $\lim_{x\to R^-}G(x)<1$, then $qR<R$, so $b$ is analytic near $R$ with $b(R)>0$ and $\lim_{x\to R^-}M(x)>0$. At $x=R$ the equation $-SxM_x=b/M-1/b$ is analytic in $(x,M)$ and continues $M$
and $G=1-M/b$, contradicting Pringsheim's theorem. Indeed for sufficiently small $\delta>0$ nonnegativity and left limits of derivatives would give
\[
 \sum_n G_n(R+\delta)^n
 =\sum_{j\ge0}G^{(j)}(R)\delta^j/j!<\infty ,
\]
by exchange of nonnegative sums. Thus $x_c=R$ and $G(x_c)=1$. Integration gives $M^2\sim2b_c w$. Monotone convergence gives $\sum_n G_n x_c^n=\sum_n c_n x_c^n=1$, so $G(x_c e^{-Sw})$ and $1-M$ are positive sums of exponentials.
\end{proof}

\paragraph{The polynomial residual}
Set $a=2(\cosh h-1),\ L=2h/S,\ d=S^2$. Temporarily let $\xi$ denote a shifted logarithmic variable, $z=e^{-S\xi}$ the series variable and $\omega(z)=z/(1-z)^2$ a rational function. Define
\[
 c_{\rm tr}=\sum_{j=1}^{11}p_{j1}a^j,\ x_s=c_{\rm tr}/G'(0),\ F(\xi)=G(x_s z),\ \xi=w+\Lambda,\ \Lambda=S^{-1}\log(x_s/x_c),\ U=\sum_{j,k}p_{jk}a^j\omega(z)^k .
\]
Then $c_{\rm tr}>0$ and $F,U$ have the same linear coefficient. Take $X_*=1/80$ and $B_*=51/50$ so $a\le X_*$ and $a/S^2\le B_*$. Write
\[
 P_{\rm tr}=\sum_{j,k}\frac{|p_{jk}|B_*^k X_*^{j-k}}{(2k-1)!}.
\]
The terms with $k=1$ give $G_1x_s=c_{\rm tr}\le P_{\rm tr}S^2<2S^2$, hence a common disk $|z|<1/25$ in $z=x/x_s$. Let $\mathcal J$ denote integration to infinity along the rightward horizontal ray. We write $U(z)$ or $U(\xi)$ for $U(e^{-S\xi})$. In $z$ the subscripts $\pm$ denote evaluation at $ze^{\pm h}$, or translation in $\xi$ by $\mp L/2$. Set $D_z=z\partial_z$ and let $V_0=D_z^{-1}U$ have zero constant.

Multiplication by $M$ and integration give zero residual for $F$. For $U$ write
\[
 R=1-(1-U_+)^2(1-U_-)^2-2(V_{0,+}-V_{0,-})/S
   =\sum r_{jk}a^j W^k,\ W=\frac{z}{1-(a+2)z+z^2}.
\]
Positivity $c_{\rm tr}>0$ follows from $\sum_{j=2}^{11}|p_{j1}|(1/80)^{j-1}<1$ and $p_{11}=4/3$.

\begin{lemma}
The polynomial $R$ determined by Appendix~\ref{sec:rational-inputs} has exactly $1670$ nonzero terms with $13\le j\le84$ and $2\le k\le\min(44,j)$.
\end{lemma}

\begin{proof}
To compute in $\mathbb Q[a,W]$ set $T=(2+a)W+(4+a)aW^2$ and $p_k(a)=\sum_{j=k}^{11}p_{jk}a^j$. The definition of $\omega_\pm$ gives
\[
 \omega_++\omega_-=T,\ \omega_+\omega_-=W^2,\ (\omega_+-\omega_-)/S=(2+a)D_z W.
\]
The power sums $A_k=\omega_+^k+\omega_-^k$ and divided differences $B_k=(\omega_+^k-\omega_-^k)/(\omega_+-\omega_-)$ obey $Z_{k+2}=TZ_{k+1}-W^2 Z_k$ with initial pairs $(2,T)$ and $(0,1)$, valid also at a repeated root. Pair terms of different degrees to obtain
\[
\begin{aligned}
 &U_++U_-=\sum_k p_k A_k,\ U_+U_-=\sum_k p_k^2 W^{2k}
           +\sum_{k>l}p_kp_l W^{2l}A_{k-l},\\
 &(V_{0,+}-V_{0,-})/S=(2+a)\int_0^W\sum_k p_k(a) B_k(a,y)\,\dd y .
\end{aligned}
\]
Indices range from $1$ to $11$. The last identity follows by applying $D_z$ and evaluating at $z=0$. The degrees of $A_k$ in each of $a,W$ are at most $2k$ and those of $B_k$ at most $2k-2$. Since $k-l\le10$ in cross terms, $(1-U_+)(1-U_-)$ has degrees in $a,W$ at most $22+20=42$ and $22$ respectively. Squaring and adding the primitive give $84,44$. Exact rational expansion by the recurrence gives the stated count and extrema.
\end{proof}

\paragraph{Bounds in a right half-plane}
We estimate $F-U$ by absolute convergence. Set $t_n=nS$ and $u_n=[z^n]U/S,\ g_n=[z^n]F/S$. For $t_n\le1$ we will use $|u_n|\le P_{\rm tr} t_n,\ |[z^n]R|/S\le R_0 t_n^{11}$, where
\[
 R_0=3\sum\frac{|r_{jk}|B_*^l X_*^{j-l}}{k^{2(l-k)}(2k-1)!},\ l=\max(k,6).
\]
Separate $k<6$ from $k\ge6$, taking in $R_0$ the value $l=6$ for the former. Finite rational sums give
\[
 P_{\rm tr}<1.708664,\ R_0<4.758\cdot10^{-15}.
\]

\begin{lemma}
Let $\Delta=R_0/(1-L_0)$,
\[
 L_0=\tfrac85\sum_{(m,b)=(2,6),(3,4),(4,1)}
                  bm2^{m-1}/81^{m-1}<0.485876 .
\]
Then for $t_n\le1$ we have $|g_n-u_n|\le\Delta t_n^9$ and $\Delta<9.255\cdot10^{-15}$.
\end{lemma}

\begin{proof}
Expand $\omega^k$ by the binomial theorem using $[z^n]W^k\le e^{nh}\binom{n+k-1}{2k-1} \le3n^{2k-1}/(2k-1)!$ with $n\ge k$ for nonzero terms. For $n\ge2$ the symmetric linear denominator $4(\cosh(nh)-\sinh(nh)/(nS))\ge t_n^2$ multiplied by $\sinh h$ equals $2[(1-1/n)\sinh((n+1)h)-(1+1/n)\sinh((n-1)h)]$. Its linear term vanishes, the cubic term is $4(n^2-1)h^3/3$ and all higher odd coefficients are positive.

Since $h/S\ge1+S^2/3$ we have $h^3/(S^2\sinh h)=(h/S)^3\sqrt{1-S^2}\ge1$. Substitution in $R$ of $U$ by $F$ gives zero. At order $n$ divide by $S$. The linear term is the denominator above times $g_n-u_n$. For $k<6$ bound $a^j n^{2k-1}/S$ by extracting $6-k$ powers of $a\le B_*S^2$ and bounding the remaining $n^{-2(6-k)}$ by $k^{-2(6-k)}$. For $k\ge6$ use $t_n^{2k-1}\le t_n^{11}$.

Lattice convolution with factor $S$ satisfies $t*t^b\le t^{b+2}/81$ for $b\ge9$ since $n^{-2}\sum_{i=1}^{n-1}i(1-i/n)^b\le[2n\sinh(b/(2n))]^{-2}$. Use $(a*b)_n=S\sum_{i=1}^{n-1}a_i b_{n-i}$. In the nonlinear part of $R$ write $U_+,U_-$ as $A,B$. The terms by degree are
\[
 -(A^2+4AB+B^2),\ 2(A^2 B+AB^2),\ -A^2B^2 .
\]
Pair $+$ and $-$, averaging equal monomials. The mean exponential weight is $\cosh((n_+-n_-)h)\le\cosh(nh)<8/5$ where $n_\pm$ are the corresponding total indices. Telescope the products of $F$ and $U$ in $m$ terms. Each has one difference and only earlier indices elsewhere, bounded by $2t$ using $P_{\rm tr}+\Delta<2$. Starting at $\Delta t^9$ successive convolutions give $\Delta(2/81)^{m-1}t^{9+2(m-1)}$ and the total is at most $L_0\Delta t^{11}$.

The linear coefficient agrees. At each subsequent step division gives $|g_n-u_n|\le(R_0+L_0\Delta)t_n^9=\Delta t_n^9$.
\end{proof}
Set $C_j(P,r)=\sum |P_{lk}| k^j X_*^{l-k}(B_*/r^2)^k$ and define $J(P,r)$ by multiplying each summand of $C_0$ by $r/(2k-1)$. As first arguments $p,r$ of $C_j$ stand for the arrays $p_{lk},r_{lk}$.

\begin{lemma}
In $\Re\xi\ge6$ the original series of $F$ converges absolutely and $|F-U|$ and $|\mathcal J(F-U)|$ are less than $4\cdot10^{-12}$.
\end{lemma}

\begin{proof}
For $t_n\ge1$ removing $e^{nh}$ leaves the linear denominator $2(1+e^{-Lt_n})-2(1-e^{-Lt_n})/t_n\ge4e^{-L}>0.53$ by $2\le L\le2.01$ and $e^{Lt}>1+Lt+Lt^2$. Put $E_N=S\sum_{n\le N}e^{-6t_n}|g_n-u_n|$ and $n_*=\lfloor 1/S\rfloor$. Since $Sn_*\le1$, the sum through $n\le n_*$ even with the extra factor $1/t_n$ is at most $\Delta S\sum_{n\le n_*}t_n^8\le\Delta$.

Sum over $n_*<n\le N$, assigning $t_n=1$ to the first range. Assuming $E_{N-1}\le0.001$ put $v_0=0.001+C_0(p,6)$, so $L_1=12v_0+12v_0^2+4v_0^3<0.53$. Truncation at $N$ avoids assuming convergence at $\Re\xi=6$. The reduced denominator increases for $t\ge1$ since its derivative has the sign of $e^{Lt}-1-Lt-Lt^2$. At $z=e^{-6S-h}$ we have $1/W=2\cosh(6S+h)-2\cosh h\ge48 S^2$.

Nonlinear terms involve only earlier indices with weights at most one, so
\[
 0.53(E_N-\Delta)\le C_0(r,\sqrt{48})+L_1 E_{N-1}.
\]
At degree $m$ the telescoping factors cost $E_{N-1}$ and $v_0^{m-1}$. No constant terms occur, so even order $N$ uses only earlier coefficients. Put $E_*=(0.53\Delta+C_0(r,\sqrt{48}))/(0.53-L_1)$. Clearing denominators gives
\[
 L_0<0.485876,\ L_1<0.504921,\ P_{\rm tr}+\Delta<2,\ E_*+\Delta<3.451\cdot10^{-12}.
\]
Using $\Delta\le E_*<0.001$ and starting with $E_{n_*}\le\Delta$ gives $E_N\le E_*$ inductively. The factor $1/t_n$ costs an extra $\Delta$ only on the small indices. Let $N\to\infty$.
\end{proof}
In particular $F(6)<0.04$ and $\Lambda<6$ since $F$ converges at $6$ and equals one at the endpoint. We also use
\[
 \left|(F-U)'(\xi)\right|
 \le \frac{4\cdot10^{-12}}{\exp(1)(\Re\xi-6)},\ \Re\xi>6 ,
\]
from the bound for $E_N$ since differentiation adds only $t_n\exp(-t_n(\Re\xi-6))\le1/(\exp(1)(\Re\xi-6))$.

\subsection{Reflection estimates and the shallow-water boundary}\label{sec:reflection-bounds}
Choose branches along horizontal lines from the real-coefficient series while $M,b,D$ remain nonzero. Put $\mathcal Y=\xi-\mathcal J(P-1)$, so $\log(\zeta/x_s)=-S\mathcal Y$. For $\Re\xi=x'\ge0.15,\ 7\le |t|\le\pi/S$ take $v_*^2=(x')^2+(2\sin(St/2)/S)^2$. Primes now denote $\xi$ derivatives. Replacing $z$ in $R$ by $ze^{-h}$ gives $S^2|\omega_\pm|,S^2|W|\le v_*^{-2}$,
with logarithmic derivatives bounded by $(S^2+4/v_*^2)^{1/2}$. The denominators are $2(\cosh(S\xi)-1)$, $2(\cosh(S(\xi+L))-1)$ and $2(\cosh(S\xi+h)-\cosh h)$. The last equals $4\sinh(S\xi/2)\sinh(S(\xi+L)/2)$. Control logarithmic derivatives by $|\coth z|^2\le1+|\sinh z|^{-2}$. Since $2\sin(S|t|/2)/S\ge18\sin(7/18)>6.8$,
the bounds $C_0(p,6.8)$ and $(1/81+4/6.8^2)^{1/2}C_1(r,6.8)$ give $|U|<0.031,|R'|<6\cdot10^{-13}$. Set $\widetilde M=(1-U(\xi))(1-U(\xi+L))$, $R'=-2(\widetilde M\widetilde M'-(1-U(\xi+L))+(1-U(\xi)))$. Continue from $6$ successively to $4,2,0.15$. Each reflection is already known. If both previous errors in $F,M$ are at most $e$, then for $|M-\widetilde M|\le0.001$,
\[
 |(M-\widetilde M)'|
 \le1.2|M-\widetilde M|+2.2e+4\cdot10^{-13}.
\]
Indeed $M'=b/M-1/b$, $|\widetilde M|>0.938$ and $|b|>0.968$. The reflected inputs differ by at most $e$ and the residual costs $|R'|/(2|\widetilde M|)$. The coefficients of the error and reflected error are bounded by $1.032/0.937^2$ and $1/0.938+1/0.968^2$. Starting at $9\cdot10^{-12}$, Gronwall over length at most two gives $e^{2.4}e+(e^{2.4}-1)(2.2e+4\cdot10^{-13})/1.2$.

Recovering $F=1-M/b$ bounds both errors by $40e+10^{-11}$ and after three steps by $10^{-6}$, precluding first contact with $0.001$. For $|t|\ge8$ we have $2\sin(S|t|/2)/S\ge18\sin(8/18)>7.7$, so $|F|,|1-b|<0.024$. The unit disk about $\xi+L$ remains in the region modulo periodicity. Apply Cauchy to $F-U$ and differentiate $U$ directly to get
\[
 |b'|\le 10^{-6}+(S^2+4/7.7^2)^{1/2}C_1(p,7.7)<0.007 .
\]
Put $H_1=(1-F)^{-3/4}b^{-5/4}$, $L_2=3F/4+5(1-b)/4$. At large angles $|H_1-1-L_2|\le3.2\max(|F|,|1-b|)^2$ and $|P-H_1-b'/2|\le0.008|b'|$ by $P-H_1=b'H_1M/(1+\sqrt D)$ and $|D-1|<0.008$. Indeed $H_1M=((1-F)/b)^{1/4}$ lies within $0.013$ of one by $-\log(1-0.024)$ for both logarithms, and $|1+\sqrt D|>1.995$.

The first bound uses $(1-t)^{-2}-1-2t\le3.2t^2$ for $0\le t\le0.024$. In $U$ the primitive for $k=1$ has real part at $x'$ at least $-1.365/(18+x')$ since it is $(c_{\rm tr}/S)z/(1-z)$, $\Re(z/(1-z))\ge-1/(1+e^{Sx'})$ and $c_{\rm tr}/S^2<1.365$. In $U$ the terms with $k\ge2$ sum absolutely to at most $2/v_*^4$ and the full sum to at most $1.4/v_*^2$.

Use $K_*=\pi/(4\cdot7.7^3)$ to bound $\int_{0.15}^\infty v_*^{-4}\dd x'$. Over the first $5.85$ use the preceding errors, then the primitive error and the positive-coefficient bound on $\mathcal J F(6)<0.231,\mathcal J F(8)<0.172,\ F(8)<0.022$. With $t_*=\max(|F|,|1-b|)$ we have $\int(t_*+1.4/v_*^2)<5.85\cdot0.024+0.231+0.172+1.4\pi/(2\cdot7.7)<1$.

Use $t_*\le1.4/v_*^2+10^{-6}$ for the quadratic error. For $b'$ on $[6,\infty)$ the absolute integral of the differentiated reflected series is at most $F(8)$. Accordingly
\[
\begin{aligned}
 &-\Re\mathcal J L_2\le1.365(0.75/18.15+1.25/20.15)+
  2(2K_*+5.85\cdot10^{-6}+4\cdot10^{-12})<0.149,\\
 &|\mathcal J(H_1-1-L_2)|\le3.2(1.4^2K_*+10^{-6})<0.011,\\
 &|\mathcal J(P-H_1)|\le0.012+0.008(5.85\cdot0.007+0.022)<0.013 .
\end{aligned}
\]
In the last line integrate $b'/2$ exactly to $(1-b)/2$ before estimating the error. In the second use $t_*^2\le (1.4/v_*^2)^2+10^{-6}(t_*+1.4/v_*^2)$. Hence on the distant vertical side $\Re\mathcal Y<0.323$. On the real axis for $x'\ge6$ we have $0\le H_1-1-L_2\le3.2 F^2$ and $P-H_1\le b'/2$. The bound $\int_6^\infty F^2<0.00312$ follows from $|U|\le1.42/(x')^2$, $\int_6^\infty(F+|U|)<1$ and the initial error.

Substitution of $J(p,6),J(p,8),C_0(p,8)$ gives $\mathcal Y(6)>5.591$.
For $\Re\xi\ge6$ index the reflections by $j$ and set $b_j(\xi)=1-F(\xi+jL)$, $M_j=b_j b_{j+1}$, so $b=b_1$, $M=M_0$. Since $q=e^{-SL}$ continue to the left in the order $j=2,1,0$ by
\[
 M_j'=b_{j+1}/M_j-1/b_{j+1},\ b_j=M_j/b_{j+1}.
\]
On $\Re\xi\ge0.1$ we have $\Re(\xi+3L)\ge6.1$ so $b_3$ always comes from the original series. These equations continue the same solution as long as the denominators do not vanish. Proceed from $\Re\xi=6$ in steps of length at most $L$, with $\xi+jL$ already known for $j\ge1$. Compare $M_2$ and $M_0(\xi+2L)$. They agree at the right end and have the same input $b_3$, hence agree by uniqueness. This gives $b_2=b_0(\xi+2L)$. Repeat for $M_1,b_1$. Thus $M_0$ always uses the original reflected value $b_1$.

\paragraph{Analyticity and truncation of the reflected input}
Set $\tau=162S^2-1$, $d=(1+\tau)/162$ and $V_*=\xi_0+3L+z'$, with $z'$ the displacement from $\xi_0$. Near $(\tau,z')=(0,0)$ use $E=\exp(-SV_*)$ for Taylor coefficients. To bound the tails take the two complex polydisks
\[
 \mathcal P_1=\{|\tau|\le11,\ |z'|\le0.7\},\ \mathcal P_2=\{|\tau|\le1,\ |z'|\le3.5\}.
\]
The first contains $\tau=-1$ and the second touches it. Since $E$ has a branch there, rewrite
\[
 \begin{aligned}
 &L=2\sum_{j\ge0}\frac{d^j}{2j+1},\ a=2\big((1-d)^{-1/2}-1\big),\\
 &\mathcal W=\frac{dE}{(1-E)^2}
  =\frac{1}{V_*^2}\left(\frac{SV_*/2}{\sinh(SV_*/2)}\right)^2,\ U(V_*)=\sum_{j,k}p_{jk}a^{j-k}(a/d)^k\mathcal W^k .
\end{aligned}
\]
Here $U(V_*)$ is evaluated at $z=e^{-SV_*}$. The quotient $a/d$ equals one at zero and $z/\sinh z$ is even and holomorphic for $|z|<\pi$, so $\mathcal W$ removes the branch. For $0.149\le\Re\xi_0\le6.1,\ |\Im\xi_0|\le8$ the two disks give respectively $|L-2|\le4/75,1/120$, $\Re V_*\ge5.289,2.624$ and $|SV_*/2|\le2.092,1.003$. For $|z|\le t<\pi$,
$|\sinh z|^2=\sinh^2(\Re z)+\sin^2(\Im z)\ge(\sin t/t)^2|z|^2$. Using $0.413,0.84$ as respective lower bounds on $\sin t/t$ gives $|\mathcal W|<0.21$. Also $|a|<0.079,\ |a/d|<1.061$. Substitution in the finite sum proves $U(V_*)$ holomorphic on both disks with modulus less than $0.5$.

On $|\tau|\le1,\ |z'|\le r\le0.46$ use $\mathcal P_2$ for displacement orders above $18$, then $\mathcal P_1$ for parameter orders above $13$ in retained coefficients. The sum of the two Cauchy bounds is at most
\[
 \frac{0.5(r/3.5)^{19}}{1-r/3.5}
 +\frac{0.5(11/10)11^{-14}}{1-r/0.7}.
\]
On $\Re(\xi_0+z')\ge0.1$ include the error of replacing $F$ by $U$. The resulting error for $b_3$ is bounded by
\[
 4\cdot10^{-12}+\frac{2\cdot11^{-14}}{1-r/0.7}+2(r/3.5)^{19}.
\]
On the initial line $V_*=6+it+jL$ for $0\le j\le3,\ |t|\le8$ the first disk bounds still hold. Products of adjacent $1-U$ have modulus at most $2.25$ there, so the parameter tail is at most $2.25(11/10)11^{-14}$. Including both substitution errors and rounding gives initial error for $M_j$ of at most $2\cdot10^{-11}$.

\paragraph{Integration errors}
Let $m,B,C$ approximate $M_j,b_{j+1},b_j$ respectively. For $f=\sum f_{kl}\tau^k(z')^l$ put $\|f\|_r=\sum|f_{kl}|r^l$ and $f_-=2|f_{00}|-\|f\|_r$. Suppose $|B-b_{j+1}|\le u_*$ and $B_->u_*$. Form the full residuals $R_1=m'mB+m-B^2,\ R_2=CB-m$, retaining all terms in the products for $R_1,R_2$. Integrating the displacement residual radially first, for center error $e_j$ take
\[
\begin{aligned}
 &D_j=\left(e_j+
 \frac{\int_0^r\|R_1\|_s\,\dd s}{m_- B_-}
 +ru_*\left(\frac1{m_-}+\frac1{B_-(B_--u_*)}\right)\right)
 \exp\left(\frac{r(\|B\|_r+u_*)}{0.99m_-^2}\right),\\
 &E_j=\frac{\|R_2\|_r+D_j+\|C\|_r u_*}{B_--u_*}.
\end{aligned}
\]
Under $|M_j-m|\le m_-/100$ split $b_{j+1}/M_j-B/m$ as $b_{j+1}(1/M_j-1/m)+(b_{j+1}-B)/m$. The first term uses $|1/M_j-1/m|\le |M_j-m|/(0.99m_-^2)$, so Gronwall gives $|M_j-m|\le D_j$. Verify $m_->0,\ D_j<m_-/100$ at each level to exclude first contact. The second inequality gives the error in $b_j$, unnecessary for $b_0$. Integrate on radial segments in $\{|z'|\le r\}\cap\{\Re(\xi_0+z')\ge0.1\}$.

The intersection is convex and all segments lie in the region of the top estimate. Local uniqueness identifies the continuations along nearby directions. When updating a center retain midpoints and include a verified rounding allowance of $10^{-27}$.

Complex parameter disks serve only to estimate Taylor tails. Each step uses a fixed real $-1<\tau\le1$. For $U(V_*)=\sum A_{k\ell}\tau^k(z')^\ell$ the bounds on $\mathcal P_1$ and $\mathcal P_2$ give respectively $|A_{k\ell}|\le 0.5\,11^{-k}(0.7)^{-\ell}$ and $\big|\sum_k A_{k\ell}\tau^k\big|\le 0.5(3.5)^{-\ell}$. Sum first over $\ell>18$ then over $\ell\le18,\ k>13$.

For $F$ use only $\Re(\xi_0+z')\ge0.1$ and $\Re V_*\ge6.1$ with real parameters. Truncating the initial product at degree $13$ is unchanged by first truncating each factor at degree $13$. With substitution error $\delta_{\rm init}=4\cdot10^{-12}$ the bound is
\[
 (3+\delta_{\rm init})\delta_{\rm init}+2.25(11/10)11^{-14}+10^{-27}<2\cdot10^{-11},
\]
using $|1-U|\le1.5$.
Starting from $|M_j(\xi_0)-m(\tau,0)|\le e_j$ for the polynomial $m$, write $[f]_\ell=[(z')^\ell]f$. In $\mathbb C[\tau]/(\tau^{14})$ solve $[CB]_\ell=[m]_\ell$ for $[C]_\ell$ and use $(\ell+1)[m]_{\ell+1}=[1/C-1/B]_\ell$ through degree $18$. Verify the levels successively with initial $u_*$ equal to the total error for $b_3$.

After levels $2,1$ replace it by $E_2,E_1$ respectively. Compute residuals in the ordinary polynomial ring indexing $\tau^k(z')^\ell$ by $k+42\ell$. In $R_1,R_2$ the parameter degree is at most $39<42$. For $R_1=\sum r_{k\ell}\tau^k(z')^\ell$ the integral bound is $\sum |r_{k\ell}|r^{\ell+1}/(\ell+1)$ including all uncancelled terms.

Put $\beta=b_{j+1}$ and $\delta=M_j-m$. On an existing segment,
\[
 \delta'=-\frac{\beta\delta}{M_jm}
       +(\beta-B)\left(\frac1m+\frac1{\beta B}\right)-\frac{R_1}{mB},
 \ \beta(b_j-C)=\delta-R_2-C(\beta-B).
\]
Along $z'=\rho e^{i\theta}$ the direction factor has modulus one. Since $e_j\le D_j<m_-/100$ the center lies in the admissible region. Before first contact $|M_j|\ge0.99m_-$ and $|\beta|\ge B_--u_*>0$ bound the derivative, giving a nonzero limit and local continuation. At a supposed first contact the integral still gives $|\delta|\le D_j<m_-/100$. The second identity gives $E_j$.

A finite chain of local solution disks covering any radial segment also covers nearby segments. Uniqueness gives one analytic germ near each interior point.
Enclose coefficients by complex rectangles throughout. Bound $2|m_{00}|-\|m\|_r$ using a lower bound on the constant modulus and an upper bound on the norm. At step length $s$ replace the coefficient enclosures of $m(\tau,-s)$ by midpoints only at the update. With radii $\rho_k$ and $|\tau|\le1$ the extra error is $\sum_k\rho_k<10^{-27}$.

Thus take the new error from $D_j(s)+10^{-27}$. Larger radii use the original starting errors for rectangle coverage and derivatives. Where circles of radius $\eta$ fit in the clipped disk apply Cauchy to $b_1-C$. With displacement rectangle $\mathcal B$, $\mathcal Q=[-1,1]+i[-1,1]$ and polynomials $m_0,C_1$ from levels zero and one for $m$ and $C$, use
\[
M \in m_0([-1,1],\mathcal B)+D_0\mathcal Q,\ b \in C_1([-1,1],\mathcal B)+E_1\mathcal Q,\ b'\in (\partial_{z'} C_1)([-1,1],\mathcal B)+(E_1/\eta)\mathcal Q .
\]
Evaluate by interval Horner first in the parameter and then displacement. Enclose error disks by squares and substitute in $D=1+Mb'$. The tests are the strict level inequalities and the signs on closed boxes.

\begin{proposition}\label{sh:certificate}
Fix $0<S\le1/9$ and $\tau=162S^2-1\in(-1,1]$. The following bounds hold uniformly.
\begin{enumerate}
\item Along the real interval from $\xi=6$ to $1.94$ the three $M_j$ stay strictly positive. At the endpoint
\[
 0.1707<M(1.94)<0.2023,\ 0.9055<b(1.94)<0.9065,\ b_2(1.94)<0.963 .
\]
The weighted sum for $M^{-3/4}b^{-1/2}$ at the left endpoints of $3960$ real subintervals is less than $5.033$.
\item In the region given for $\xi=x'+it$ by
\[
 0.035\le t\le 8,\ \max(0.15,1.9126-4t)\le x'\le6 ,
\]
the three equations continue horizontally from the right without vanishing denominators. Throughout it,
\[
 \max(\Re M,\Im M)>0.145,\ \Re b>0.679,\ \Re D>0.868,\ \Re(\sqrt M/b)>0.448 .
\]
Here $1.9126\le x'+4t\le1.9214$ implies $4\Re P+\Im P>0.0203$, and $x'=0.15$ implies $-\Im P>0.000187$, with principal roots.
\end{enumerate}
\end{proposition}

\begin{proof}
Use rational endpoints and interval arithmetic with Arb and Acb at $210$ bits, enclosing all rounding errors. The input coefficients are in Appendix~\ref{sec:rational-inputs}. Start with $e_j=2\cdot10^{-11}$ and check $m_->100D_j$ and $B_->u_*$ at every level.

Along the real axis take steps of length $\min(x'-1.94,0.21,(x'-1.922)/5)$ starting at $x'=6$. This gives $33$ steps. Divide each into $120$ equal parts. At their left endpoints subtract $D_0,E_1$ from the lower bounds for the two polynomials to bound the product of negative powers from above. At $1.94$ repeat the test with radius $10^{-5}$, using $M_1/b$ to enclose $b_2$.

For the complex calculation divide $0.035\le t\le8$ into $31$ closed strips. The first $17$ endpoints, in units of $10^{-3}$, are
\[
 35,46,60,76,98,125,160,205,265,335,415,520,680,870,1110,1400,1760.
\]
Append $2120+420j$ for $0\le j\le13$ and then $8000$ in the same units. Set $a_0=0.15$, $\Lambda_-=1.9126$ and $\Lambda_+=1.9214$. On each strip $[l,r]$ continue from $6+i(l+r)/2$ horizontally to abscissa $\max(a_0,\Lambda_--4r)$. Start each step with $s$ equal to the smaller of $0.245$ and the remaining distance. Put
\[
 \eta=0.002+s/24,\ R=\sqrt{s^2+(r-l)^2/4}+\eta .
\]
Halve $s$ until $R<0.46$, the level tests hold at both radii $s,R$ with the same incoming errors, $E_1(R)/\eta<0.0005$ and $D_0(s)<5\cdot10^{-7}+1.6e_0$. Use radius $s$ to advance the center. At every step $\Re\xi_0-s-\eta>0.1$. Thus each disk of radius $\eta$ centered in the rectangle lies in the larger disk and the required half-plane. Cauchy's estimate gives the derivative error $E_1(R)/\eta$.

On each rectangle test $\max(\Re M,\Im M)$, $\Re b$, $\Re D$ and $\Re(\sqrt M/b)$ for positivity in that order. Intersect the horizontal interval with $[\Lambda_- -4r,\Lambda_+ -4l]$ and check $4\Re P+\Im P>0$ on this part. At $x'=a_0$ check $-\Im P>0$. If a test is inconclusive, bisect the longer side (vertically in case of a tie). The $783$ steps give $783$ interior rectangles, $81$ on the slanted side and $74$ on the vertical side. Taking minima of the lower bounds gives the strict inequalities in the proposition.

For completeness, sort all vertical endpoints of the $938$ rectangles. For each of the $88$ consecutive intervals $[t_0,t_1]$, keep the rectangles spanning it. Put $l_0=\Lambda_--4t_1$ and $r_0=\Lambda_+-4t_0$. Merging the closed horizontal intervals in order of left endpoint gives coverage of $[\max(a_0,l_0),6]$ for the interior, $[\max(a_0,l_0),r_0]$ for the slanted side when nonempty and $\{a_0\}$ for the vertical side if $l_0\le a_0$. These rational comparisons include every corner $t=(\Lambda-a_0)/4$ and both one-sided derivatives.

Consecutive enlarged disks share the exact center germ of the second. Their intersection clipped to $\Re\xi>0.1$ is convex, hence the solutions coincide. The first disk at $\xi=6+i(l+r)/2$ agrees with the initial series on a convex intersection. Each horizontal slice therefore carries its original right-hand datum all the way to both closed endpoints. Since $M,b,D$ avoid the nonpositive real axis,
the principal branch in $P=\sqrt D/(\sqrt b\,\sqrt M\,\sqrt{\sqrt M})$ agrees with the right-hand branch.
\end{proof}

\paragraph{The real axis and the critical disk}
If $\Lambda\ge1.94$ then at $\Lambda$ the limit of $M$ would be zero, contradicting Proposition~\ref{sh:certificate}. Hence $\Lambda<1.94$. By positivity of coefficients $M,b$ increase on $[1.94,6]$, making the left sum an upper sum, so $\int_{1.94}^6 M^{-3/4}b^{-1/2}<5.033$. Use real variable $\xi$ with $b_c=b(\Lambda)$. From $1.94$ leftwards to $\max(1.90,\Lambda)$,
as long as $b\ge0.902$ we have $0<b'\le M_1'/b_2\le(0.963-0.902)/0.902^3<0.084$, preserving $b>0.902$. With $m=M$ as variable, $\dd\xi/\dd m=mb/(b^2-m)$ decreases with $b$. The bound $\int_0^{0.2023} 0.902m/(0.902^2-m)\,\dd m<0.0274$ first excludes $\Lambda\le1.90$. Using $0.1707,0.9065$ instead gives the lower bound $0.0186$.

Indeed put $y=m_0/b^2<1$. Then
\[
 \int_0^{m_0}\frac{bm}{b^2-m}\,\dd m
 =\frac{m_0^2}{b}\left(\sum_{i=0}^{23}\frac{y^i}{i+2}+R_{24}\right),
 \ 0<R_{24}\le\frac{y^{24}}{26(1-y)} .
\]
Thus $0.0186<1.94-\Lambda<0.0274$. Since $M<b^2$ we have $P\le M^{-3/4}b^{-1/2}+b'/2$. Integrating the leading term on the last interval gives at most $\int_0^{0.2023} m^{1/4}\sqrt{0.902}/(0.902^2-m)\,\dd m<0.149$ by 24 geometric terms and a tail bound. Also $\int_\Lambda^6 b'/2\le(1-b_c)/2<0.049$, giving $\mathcal Y(\Lambda)>5.591-5.033-0.149-0.049=0.36$.

On $|w|\le0.15$ the series for $b=1-G(x_c e^{-S(w+L)})$ gives $|b'|\le1/(1.85e)<0.2$. Regard $b$ as a function of $w$ and write $M=\sqrt{2b_c w}\,g(\sqrt w)$. Integration of the squared equation gives
\[
 g(\sqrt w)^2=\int_0^1\frac{b(tw)}{b_c}\,\dd t
 -\sqrt{\frac{2w}{b_c}}\int_0^1\frac{\sqrt t\,g(\sqrt{tw})}{b(tw)}\,\dd t .
\]
Put $\tau_w=\sqrt w$. On $|\tau_w|\le\sqrt{0.15}$ use the closed ball $\|g\|\le1.36$ of continuous functions holomorphic inside with the supremum norm. Interpret $\sqrt{tw}$ as $\sqrt t\,\tau_w$. From $b_c\ge0.75$ we have $|b(tw)|\ge0.72$. The first term differs from one by at most $0.2\cdot0.15/(2\cdot0.75)=0.02$ and the operator norm of the second is at most $\sqrt{0.30/0.75}\,(2/3)/0.72<0.586$. Hence the right side differs from one by at most
$0.02+0.586\cdot1.36<0.82$. The principal root has modulus below $\sqrt{1.82}<1.36$ and derivative bounded by $1/(2\sqrt{0.18})$, giving contraction factor below $0.70$. The fixed point is analytic in $\sqrt w$ with value one at zero. By $M^2\sim2b_c w$ the original solution obeys the same contraction on a short positive interval. On this branch
\[
 |\arg g|\le\tfrac12\arcsin(0.82)<0.49,\ |\arg b|\le\arcsin(0.04)<0.041,\ |D-1|\le0.2\cdot1.36\sqrt{0.30}<0.15.
\]
On $w=(-4+i)t$ for $0<t\le0.035$ put $\alpha=(\pi-\arctan(1/4))/2$, so $1.448<\alpha<1.449$. From $\arg M=\alpha+\arg g$ we obtain $0.917<\arg(M/b)<1.980<\pi$. Thus the subtracted integral $\int_0^1 M(sw)/(b_c b(sw))\,\dd s$ has positive imaginary part. Since $\Im(g^2)\le0.02$ and $\Re(g^2)>0.18$, $\arg g\le\tfrac12\arctan(0.02/0.18)<0.056$.

Using $|\arg D|\le\arcsin(0.15)<0.151$ gives
\[
 -1.23<-\tfrac34(1.449+0.056)-0.096
 <\arg P=-\tfrac34\arg M+\tfrac12(\arg D-\arg b)
 <-\tfrac34(1.448-0.49)+0.096<0.
\]
For $0<|t|\le0.035$ the entire segment from the boundary to $\Re w=0$ satisfies $|w|\le\sqrt{17}\cdot0.035<0.15$. Take the square root positive on the positive axis with $|\arg w|<\pi$. On this segment and a neighborhood to the right $g,b,D$ do not vanish. For $\Re w\ge0$ positivity gives $|1-M|\le1$, strictly except at the periodic endpoints since $c_n x_c^n$ are positive at adjacent indices. Also $|b'|\le1/(2e)$, so $D$ stays nonzero. At other points on $\Re w=0$ the function $M$ is continuous and nonzero with analytic reflected input,
hence continues by local uniqueness.

\begin{proof}[Proof of Lemma~\ref{lem:shallow}]
Fix $S$ and put $T=2\pi/S$,
\[
 \tau_T(t)=\operatorname{dist}(t,T\mathbb Z),\ a_S(t)=\max(0.15,\Lambda-4\tau_T(t)),\ \mathcal U_S=\{x'+it:x'>a_S(t)\}.
\]
The map $(x',t)\mapsto(x'-a_S(t),t)$ carries $\mathcal U_S$ homeomorphically onto the right half-plane. Every rightward horizontal ray stays in the domain.

Take $0\le t\le T/2$ and use conjugation for the rest. Starting at $\Re\xi\ge6$ use the convergence disk and critical disk for $0\le t\le0.035$, requiring at $t=0$ only $\xi>\Lambda$. For $0.035\le t\le8$ use Proposition~\ref{sh:certificate}. For $7\le t\le T/2$ the three large-angle steps continue $M,b$ and for $t\ge8$ give $|D-1|<0.008$. Here $T/2\ge9\pi>8$. All constructions solve the same three equations.

Since $\Re(\xi+L)\ge0.15+2>\Lambda$, the higher levels near the critical disk lie in the convergence disk. Elsewhere the reflection equations identify them by uniqueness. At $t=0.035$ the critical disk reaches the slanted side and extends past $\Re w=0$. The constructions agree on overlapping horizontal segments there and for $7\le t\le8$. At $t=\pm T/2$ periodic data and uniqueness identify the translated germs. Every noncritical boundary point has a neighborhood where $M,b,D$ stay nonzero, permitting continuation across it.

For $\xi\in\mathcal U_S$ cover the compact horizontal path by a finite chain of agreeing local solution disks. A small vertical translation and perturbation of the endpoint still use the same disks and the same analytic initial function. This defines a holomorphic solution on $\mathcal U_S$. Uniqueness identifies it with continuation along any path.

Translation by $iT$ preserves the solution by agreement on the right. On $\mathcal U_S$ take logarithms of $M,b,D$ tending to zero on the right. Their differences under translation are constant and vanish as $\Re\xi\to\infty$. Thus $P$ is periodic with the prescribed branches. The integral $\mathcal J(P-1)$ is holomorphic and periodic by locally uniform convergence at infinity, with $\mathcal Y'=P$. Hence $\zeta=x_s\exp(-S\mathcal Y)$ is single-valued with $\zeta/x\to1$.

Returning to $x=x_s e^{-S\xi}$ and filling in $x=0$ gives a star-shaped domain with continuous positive radial boundary. We count preimages in Lemma~\ref{lem:count}.
The calculation covers $0<S\le1/9$. For uniform neighborhoods fix $h_*>0$ and restrict to $h_*\le h\le\operatorname{arctanh}(1/9)$ when nonempty. Continuity of $F$ on the initial line and to its right follows from the recursion and $\Lambda<1.9214$. Indeed $F(\xi)$ is a sum with weights totaling one, $\sum_n G_n x_c^n e^{-nS(\xi-\Lambda)}$, with a common geometric tail when $\Re\xi$ stays above $1.9214$ by a fixed margin. Each term also equals $G_n x_s^n e^{-nS\xi}$.

From $1.94$ to the endpoint use $\dd\xi/\dd M=Mb/(b^2-M)$ with $b=1-F(\xi+L)$ given by the series on a common neighborhood and $b^2-M\ge0.902^2-0.2023>0$. Hence $\Lambda=\xi(0)$ varies continuously and the endpoint disks can be chosen uniformly. Elsewhere use continuous dependence in finite chains and compactness, without continuation in the parameter at $S=0$.

Since $P=O(|w|^{-3/8})$, the function $\mathcal Y$ has a continuous endpoint limit. Put $t_c=(\Lambda-0.15)/4\in(0.44065,0.44285)$ and $\Delta_Y(t)=\mathcal Y(\Lambda)-\Re\mathcal Y(a_S(t)+it)$. On the upper half-period we have
\[
\begin{array}{c|c|l}
 t &\text{boundary}&\text{estimate}\\ \hline
 (0,0.035] &\text{slanted side in the disk}&\Delta_Y'(t)>0.1\,t^{-3/8}\\
 {}[0.035,t_c]&\text{slanted side}&\Delta_Y'=4\Re P+\Im P>0.0203\\
 {}[t_c,8]&\text{vertical side}&\Delta_Y'=\Im P<-0.000187\\
 {}[8,\pi/S]&\text{far vertical side}&\Delta_Y>0.037
\end{array}
\]
Use one-sided derivatives at the corner. The middle rows follow from Proposition~\ref{sh:certificate} and $\mathcal Y'=P$. The last uses $0.36$ and $0.323$. In the first row $0<t\le0.035$ gives $w=(-4+i)t$, so the critical disk estimates yield
\[
 |M|\le1.36\sqrt{2\sqrt{17}\,t}<4\sqrt t,\ |D|>0.85,\ |b|\le1.03,\ |P|>0.3\,t^{-3/8}.
\]
For $-1.23\le\arg P\le0$ we have $4\cos(\arg P)+\sin(\arg P)>0.38$ by bounding $\cos(1.23)$ below through degree six and $\sin(1.23)$ above through degree five. Thus $-\dd\Re\mathcal Y/\dd t>0.1t^{-3/8}$. Integration gives $\mathcal Y(\Lambda)-\Re\mathcal Y\ge0.16t^{5/8}$ with $0.16(0.035)^{5/8}>0.018$. The difference increases on the remaining slanted segment. On the vertical segment up to $t=8$ the minimum is at $8$,
where and beyond it the difference is at least $0.36-0.323=0.037$. Use $\log(|\zeta|/\zeta_c)=S(\mathcal Y(\Lambda)-\Re\mathcal Y)$ to conclude. Finally $0.15-\Lambda>-2\ge-L$ places every reflection strictly inside.
\end{proof}

\subsection{Continuation at positive amplitude}\label{sec:continued}
We return to the notation of Section~\ref{sec:physical-branch}. In particular, $\xi$ is again the transport coordinate, $D=\rho c\,\partial_{\log u}$ and $b$ is the coefficient in \eqref{eq:wave}. The contours constructed in $u$ and $x$ have the following common properties.

\begin{lemma}\label{lem:basecharts}
For every $0\le q<1$ at $\ee^2=\theta=0$ there is a star-shaped domain centered at zero satisfying the conditions around \eqref{eq:phase-gap}. On compact subsets excluding zero and the endpoint but allowing other boundary points, $M,a_1,v$ extend holomorphically and are bounded away from zero. In the endpoint coordinate $M$ the factors $a_1,v$ remain units. For $q=0$ there is also a direct proof.
\end{lemma}

\begin{proof}
For $0\le q\le4/5$ use the $u$ disk of Proposition~\ref{prop:physical-branch}. Since $R>1$ the reflection series and $M$ converge beyond the circle. At the endpoint $\partial_{\log u}M=-a_1/S\ne0$, so $M$ is a regular coordinate.

For $4/5\le q<1$ apply Lemma~\ref{lem:shallow}. Let $x_c$ be the positive endpoint of $G$ and $\Lambda_h$ denote the value of $\Lambda$ in that lemma. Put $w=-S^{-1}\log(x/x_c)$ and $t=\Im w$. Use the conformal domain
\[
 \Re w=\max(-4|t|,0.15-\Lambda_h),\ |t|\le\pi/S,
\]
with interior toward increasing $\Re w$. Put $b_{\rm ref}=1-G(qx)$. Then
\[
 v=(1+M\partial_w b_{\rm ref})/b_{\rm ref},\ \partial_w\log\zeta=-S\,\ell/M=-S M^{-3/4}\sqrt{v}.
\]
This is the same phase normalized by $\zeta/x\to1$. Thus the lemma gives the unit assertions for $M,a_1,v$, the real endpoint and \eqref{eq:phase-gap}. Since $M^2\sim2a_1(x_c)w$ we have $\alpha=(\pi-\arctan(1/4))/2$. As $\Re w\ge0.15-\Lambda_h$ and $-\log q/S\ge2$ the entire closed domain satisfies
\[
 |qx|/x_c=\exp\big(-S(\Re w-S^{-1}\log q)\big)<e^{-0.2286 S}<1 .
\]
This margin is uniform for fixed $h_*>0$, with no uniform amplitude assertion as $h\to0^+$. Positivity gives $|G|<1$ on each strict inner disk. By $\partial_w M^2=2b_{\rm ref}-2M/b_{\rm ref}$, the derivative of $M$ with respect to $\sqrt w$ is nonzero at the origin, so $b_{\rm ref}$ and $v$ are units in $M$. Both domains admit neighborhoods across the regular boundary by strict interiority of the reflections
and local existence for $M\ne0$. Compactness gives the bounds.
For $q=0$ the direct proof below works even for small $\theta\ge0$.
\end{proof}

Away from the endpoint the strict modulus gap persists on compact arcs. Near it we move the boundary with the parameters.

\begin{lemma}
In a chart $T$ centered at $T=0$ on the outer boundary of a closed annulus, disjoint from the inner circle, suppose the two arcs for $0<t=|T|\le4\delta$ are given by $\arg T=\phi_\pm^0(t)$ with $C^1$ angle functions taking values $\pm\alpha$ at zero. The interior between them contains the positive ray. Choose $\eta>0$ with
\[
 2\pi/5<\alpha-3\eta<\alpha+3\eta<3\pi/5,
\]
then $\delta$ with $|\phi_\pm^0(t)\mp\alpha|<\eta$. As parameters approach their base values suppose the following hold.
\begin{enumerate}
\item On the closed region $\delta/2\le|T|\le7\delta/2$ between the arcs and a fixed open neighborhood, a holomorphic coordinate $m=m(T)$ converges in $C^1$ to $T$. There is also an endpoint disk in $m$, $|m|<4\delta$. Source data agree under this change on the overlap.
\item On the retained region and endpoint sector there is a compatible nonvanishing holomorphic differential $\omega$ away from the endpoint, with period $2\pi i$ on the positive inner circle. In the sector $\omega=-\dd(m^{5/4}E(m))$ where $E$ is analytic in the disk, $E(0)$ is uniformly positive and $E(m)-E(0)=O(|m|)$ uniformly. On fixed compact parts including the overlap, the differential and initial values converge continuously, and $E$ varies continuously. The limiting phase has its unique minimum modulus on the outer boundary at the endpoint.
\end{enumerate}
Under the first assumption the endpoint sector can be replaced at $|m|=2\delta$, leaving an annulus of opening $2\alpha$ for $|m|\le\delta$. Under the second, $\dd\log\zeta=\omega$ gives a nonvanishing single-valued phase. Both circles in the same generator direction map once around zero. Write $\zeta_c$ for the endpoint value. For small fixed $\delta$ and then small parameter neighborhoods the new outer circle satisfies
\[
 \log|\zeta/\zeta_c|\ge
 \begin{cases}
 c_1 |m|^{5/4}, &\text{new arcs},\\
 \gamma, &\text{retained arcs},
 \end{cases}
 \ c_1,\gamma>0 .
\]
\end{lemma}

\begin{proof}
On a slightly larger compact neighborhood $m$ is eventually injective. Equal images would force distances to tend to zero by $m-T=o(1)$. The joining segment then lies in the open neighborhood and integration contradicts $|m'-1|<1/2$. On the arcs $T=t e^{i\phi_\pm^0(t)}$,
\[
 \frac{\dd}{\dd t}|m(T)|
 =\Re\!\left(\frac{\overline m}{|m|}m'(T)
                  e^{i\phi_\pm^0(t)}(1+it(\phi_\pm^0)'(t))\right)=1+o(1),
\]
so each radius $\delta\le v=|m|\le3\delta$ intersects each arm transversely once. The new angles $\phi_\pm(v)$ satisfy $|\phi_\pm(v)\mp\alpha|\le2\eta$. The two cuts $|T|=\delta/2,7\delta/2$ map beyond opposite ends of this range. Each circle therefore cuts a single interior arc between $\phi_-(v)$ and $\phi_+(v)$. Indeed the segment $[\delta,3\delta]$ has a fixed tubular neighborhood in the region.

On small circles centered at $T=v$ use $m-T=o(1)$ and Rouch\'e's theorem to locate an interior preimage of $m=v$. Only the two transverse intersections change membership. The overlap is thus connected.

Take a smooth cutoff $\chi$ zero for $v\le5\delta/4$ and one for $v\ge3\delta/2$ with values in $[0,1]$. Cut along the arc $v=2\delta$ and insert
\[
 0<v\le2\delta,\ \psi_-(v)\le\arg m\le\psi_+(v),\ \psi_\pm(v)=(1-\chi(v))(\pm\alpha)+\chi(v)\phi_\pm(v)
\]
together with the origin, setting $\psi_\pm=\pm\alpha$ for $v<\delta$. The charts agree on $3\delta/2<v<2\delta$ and slightly beyond the cut. The cut and old arms enclose a Jordan disk missing the inner circle. The new sector is another disk. The cut identification extends to an orientation-preserving boundary homeomorphism and then radially across disk coordinates. This preserves the annulus and its generator. The analytic structure comes from the open overlap.

There the arms agree, $m'(T)\ne0$ and $m$ is univalent. Every cut point thus has a neighborhood with transition $m(T)$ and its inverse, and the data agree holomorphically. Coincidence of projected points entails no further identifications.

Integrals of $\omega$ between the same endpoints differ by multiples of $2\pi i$, so exponentiation gives a single-valued phase. At the endpoint $\zeta=\zeta_c\exp(-m^{5/4}E(m))$ is continuous and nonzero. Homotopy gives equal winding numbers. Since $\cos(5\psi_\pm/4)$ is uniformly negative, small $\delta$ gives the new bound. Remove $|T|<\delta$ from the old boundary, call the remaining arc $J_\delta$ and set
\[
  2\gamma=\min_{J_\delta}\log|\zeta_0/(\zeta_c)_0|>0 .
\]
The retained arc lies in $J_\delta$ since $|m-T|<\delta/2$. Integrate along finitely many paths with neighborhoods on the compact part, evaluating $\zeta_c$ from the positive overlap by the endpoint formula. Uniform continuous dependence preserves the bound $\gamma$ once $\delta$ is fixed.
\end{proof}

\begin{lemma}\label{lem:surface}
Fix $q_0$ and a limiting domain of Lemma~\ref{lem:basecharts} with endpoint half-angle $\alpha$. For physical $(q,\ee^2,\theta)$ near $(q_0,0,0)$ with $\ee>0$, the same real germ continues to an annulus $\mathcal D$ bounded inside by the real wave circle. Both $u$ and $\dd\log u$ are nonvanishing and $B,V$ are units. The function $m=M+\theta/c^2$ vanishes only at one outer boundary point and is a local coordinate there. The normalized phase $\zeta$ is continuous on the closure, holomorphic and nonzero inside with no critical points there.

Both boundary images have winding one in the generator direction. The inner image is $|\zeta|=r_{\ee}$ and the outer endpoint has image $\zeta_c>r_{\ee}$ analytic in $(q,\ee^2,\theta)$ through the base point. There are constants $\delta,\gamma,c_1>0$ such that
\[
 \log|\zeta/\zeta_c|\ge
 \begin{cases}
 c_1 |m|^{5/4}, & \text{on the endpoint arcs, }0<|m|\le2\delta,\\
 \gamma, & \text{on the remaining arcs}.
 \end{cases}
\]
In the endpoint chart for $|m|\le\delta$ the interior is $|\arg m|<\alpha$, and $L,E$ of Theorem~\ref{th:physical-branch} are units on common disks.
\end{lemma}

\begin{proof}
Reserve a small disk at zero and an endpoint chart. In transport coordinates $x=u\exp(-\mathcal IC)$, and in conformal coordinates use $x$ itself. Hence $0<d_1\le|x|\le d_2<\infty$ on the remaining compact part. Fix the endpoint disk and then the overlap radius $\delta$. Enlarge the remaining compact part slightly, avoiding the endpoint, before shrinking parameters.

For the transport circle take the number $L$ of reflections from Proposition~\ref{prop:physical-branch}, and in conformal coordinates $L=1$. Including the overlap in the compact set choose $d$ so
\[
 \max|q_0^L x|<d,\ G(d)<1,\ G\ \text{analytic on a disk of radius greater than }d.
\]
Choose between $Y$ and $Y_+$ in the former case, below $x_c$ in the latter. At the base point on $|x|\le d$ the factors $1-G(x),1-G(q_0x)$ are bounded away from zero. Choose $1<\kappa<1/q_0$ with $\kappa |Q_H|<1$. Enlarge from $d_0$ to $d$ in finitely many steps of ratio at most $\kappa$. First take the inner radius below $q_0^L d_1/2$ and $q_0d_0/2$, then restrict parameters, keeping open overlaps. On each added annulus $Q_Hx$ lies inside the preceding chart and we can solve
\[
 c^2\partial_{\log x}M=1/a_1-a_1/M,\ a_1=a_0(Q_Hx),\ a_0=M/a_1 .
\]
The initial identity follows from \eqref{eq:reflection} on a common subannulus. Each step starts inside the preceding one. Use this construction only strictly inside, away from $M=0$.

Put $A_1=a_1$. In transport coordinates for $q_0>0$ set $A_j=a_0(Q_H^jx)$, $B_j=\partial_{\log x}A_j$. On the base annulus $A_j=1-g_j$ and $B_j=-h_j$, so Proposition~\ref{prop:physical-branch} gives precisely these initial values and $1-c^2MB_1=D_v$. Obtain $A_L,B_L$ as above, then use
\[
 \begin{aligned}
 &c^2 A_{j+1}B_j=1/A_{j+1}-1/A_j-c^2 A_j B_{j+1}\ (1\le j<L),\\
 &D A_j=c^2 M B_j,\ D\log x=c^2 M,\ D M=M/A_1-A_1,\ v=(1-c^2 M B_1)/A_1
\end{aligned}
\]
successively from inside out, solving simultaneously for $A_1,\ldots,A_{L-1},x,M$. The first identity follows by conformal differentiation at level $j$. Only $c^2$ and $A_1,\ldots,A_L$ occur in denominators and these are bounded away from zero by Proposition~\ref{prop:physical-branch} and positivity of speed. For $1\le j<L$ define $B_j$ by the first line after leaving the initial annulus and substitute $c^2MB_j$ in the second. At $D\log x=0$ this avoids dividing $DA_j$ by $D\log x$ to recover $B_j$.

Initially place $x$ and $Q_H^jx$ for $0\le j\le L$ in the Laurent annulus, possible for fixed $q_0>0$ by decreasing $r_{\ee}$ since $L$ is finite. Beyond it continue on the same radial path without reselecting a germ on the possibly noninjective $x$ projection. For the conformal domain use the preceding conformal equation with interior reflected input off the endpoint.

For $q_0=0$ set $B_1=\partial_{\log x}a_1$ and use the second series of \eqref{eq:reflection} directly near $d_1\le |x|\le d_2$. Make $C|Q_H|d_2$ and $Cr_{\ee}^2/d_1$ smaller than $1/2$. The terms of index $n$ are bounded by $(C|Q_H x|)^n$ and $(Cr_{\ee}^2/|x|)^n$. Thus $a_1^{-1}$ and its first logarithmic derivative tend uniformly to one and zero. After inversion $A_1=a_1$ and $B_1$ are analytic with limiting values one and zero.

Even when $Q_H=0$ keep the terms $(r_{\ee}^2/x)^n$. Only $x,M$ must be solved for, without imposing an inner annulus constraint on $Q_Hx$.

\paragraph{Radial continuation}
Fix the outer overlap before excluding a smaller endpoint region. In $|w|\le1$ the segment from zero to $w$ stays at distance at least $|1-w|/2$ from $1$ by projection of $1$. In the conformal domain move inwards by $w\mapsto w+s$ for $s\ge0$. For $\Re w\ge0$ use $|w+s|\ge|w|$ and otherwise $|w+s|\ge|\Im w|\ge|w|/\sqrt{17}$ since $\Re w\ge-4|\Im w|$.

Thus all radial paths to the retained region and overlap stay in a compact set avoiding the endpoint. The equations are holomorphic near each limiting trajectory. Finitely many overlapping disks give local existence, uniqueness and analytic dependence for neighboring angles. Extend the segments slightly past the outer boundary, also at corners. Adjacent sectors overlap along rays reaching the initial annulus, so uniqueness and the identity theorem identify the solutions there, also for the first and last sectors. In the conformal chart recover $\xi$ by $\dd\log u=(\rho/(cM))\dd\log x$ and exponentiate,
using the generator period $2\pi i$ on the initial annulus. In the transport chart use $u$ directly. In both cases $\dd\log u$ is nonzero.

\paragraph{Matching at the moving endpoint}
At the base endpoint in transport coordinates $DM=M/A_1-A_1$ equals $-A_1\ne0$. Use $M$ directly. In the conformal case start from the same positive overlap datum and solve
\[
 \frac{\dd\log x}{\dd M}=\frac{c^2M}{M/A_1-A_1},\ \frac{\dd\log u}{\dd M}=\frac{\rho c}{M/A_1-A_1}.
\]
Here $A_1(x)$ is analytic by interior reflection. Both equations are regular at $M=0$ where $\dd\log x/\dd M=0$ but $\dd\log u/\dd M=-\rho c/A_1\ne0$. Write $T$ for the limiting $M$. Locally use $p$ for the radial variable, $p=u$ in transport and $p=x$ in conformal coordinates. Let $p_0(T)$ be its projection from the base endpoint chart. In the former case $u_0'(0)\ne0$. In the latter $w=T^2/(2A_1(x_c))+O(T^3)$, the square of $T$ times a unit
positive at zero. Choose $\eta$ as above with $\alpha+3\eta<\pi/2$ in the conformal case. On a small disk the map multiplying by the unit is injective and takes $|\arg T|\le\alpha+2\eta$ into the right half-plane, where squaring remains injective. The boundary arms in $T$ are one-sided regular real analytic arcs, parametrized in the conformal case by $\sqrt{|w|}$.

Set $a_*^0=|(A_1)_0(0)|>0$ at the base endpoint. Choose a disk with $|M/A_1-A_1|>a_*^0/2$ and reflections still in their open domains. Dividing by $DM$ allows $M$ as variable also in the transport system. Choose $\delta$ so $|T|\le 6\delta$ lies in this disk with the required angular and error bounds. For perturbed parameters ${\mathbf a}=(q,\ee^2,\theta)$ start at the radial solution at $p_0(3\delta)$ and solve the regular system in $m=M+\theta/c^2$. The starting $m$ tends to $3\delta$.

Take $6\delta$ below half the common local existence radius near the base data, then shrink parameters to obtain a solution near the entire disk $|m|\le4\delta$ with denominator at least $a_*^0/4$. Denote its projection by $p_{\mathbf a}^{\rm end}(m)$.

Only forward composition is required. Let $M_{\mathbf a}^{\rm rad}$ denote the radial solution. The image under $p_0$ of the closed overlap is covered by the radial construction. Choose a connected open neighborhood $N$ whose closure $\overline N$ still projects into the common domain with $0<|T|<15\delta/4$. Set
\[
 m_{\mathbf a}(T)=M_{\mathbf a}^{\rm rad}(p_0(T))+\theta/c^2 .
\]
On $\overline N$ this converges uniformly to $T$, hence on shrinking $N$ we get $C^1$ convergence by Cauchy estimates. Thus $|m_{\mathbf a}(T)|<4\delta$. Near $3\delta$ both systems differ by a regular change, so uniqueness gives $p_{\mathbf a}^{\rm end}(m_{\mathbf a}(T))=p_0(T)$ and equality of all source data. For each $F=x,u,A_j,M$ compare $F_{\mathbf a}^{\rm end}(m_{\mathbf a}(T))$ and $F_{\mathbf a}^{\rm rad}(p_0(T))$.

Both are holomorphic on $N$ and agree near $3\delta$, hence throughout $N$. The reflection identities give agreement of $B_j,v$ and the same roots and $\dd\log u$ fix the phase differential. Thus agreement holds on an open neighborhood of the cut. In particular $p_0'(T)\ne0$ on $\overline N$, hence $(p_{\mathbf a}^{\rm end})'(m_{\mathbf a}(T))\,m_{\mathbf a}'(T)=p_0'(T)\ne0$.

This change is only needed away from $T=0$ on the overlap, without inverting the perturbed projection throughout the disk. Take the real circle $|p|=r_{\ee}$ as inner boundary and replace the endpoint region at $|m|=2\delta$ as above to obtain $\mathcal D$.

In this chart $1-Y_{\rm s}/U=c^2 m/(2U)$. Choose roots on the side $m>0$, giving
\[
 \ell=m^{1/4}L(m),\ s=\log(\zeta_c/\zeta)
 =-\int_0^m\frac{\rho c\,t^{1/4}L(t)}{M(t)/A_1(t)-A_1(t)}\,\dd t
 =m^{5/4}E(m).
\]
The units are analytic in $m$ and the parameters on common disks with $L(0)>0,\ E(0)=\frac45\rho c L(0)/(A_1(0)-M(0)/A_1(0))>0$ at $m=0$. Integrate from a fixed positive point of the initial annulus to the positive overlap and apply the endpoint formula. As $m$ stays away from zero there, $\zeta_c>0$ is analytic in $(q,\ee^2,\theta)$. Reduce amplitude so $\zeta_c>r_{\ee}$. For Lemma~\ref{lem:turn} take $\theta/c^2<\delta/2$.

For $\theta>0$ the point $M=0$ corresponds to the interior point $m=\theta/c^2$. In conformal coordinates $B_1$ comes from differentiating the interior input. In transport coordinates $B_1$ comes from the recursion. Both are analytic with $DA_1=c^2MB_1$. Thus $B,V$ continue across this point with $\ell$ nonzero. Up to $m=0$ use $M$ without inverting $x\mapsto M$.

On the initial annulus $M,a_1,v$ are close to one. In the endpoint disk $A_1,v,\dd\log u/\dd m$ are units. On the intervening compact part $K$ including the overlap, with subscript $0$ for base values, put
\[
 d_K=\min_K\min\{|M_0|,|v_0|,|(A_1)_0|,\ldots,|(A_L)_0|\}>0 .
\]
Include only the required reflection levels and for $q_0=0$ just $(A_1)_0=1$. Positivity follows from Lemma~\ref{lem:basecharts} and the strict interior margin, also on a neighborhood of $K$. Restrict the parameters so $M,m,v,A_j$ differ from their base values by less than $d_K/2$. Thus $B=cA_1/\rho,\ V=v/(\rho c)$ never vanish and $1-Y_{\rm s}/U=c^2m/(2U)$ vanishes only at the outer endpoint. Since $m$ is a coordinate near it and bounded away from zero elsewhere,
there is no second zero. Both $m$ and $V$ are positive on the real circle so have winding zero and single-valued logarithms, fixing the branches of $F_{\rm tr}/\sqrt{\beta}=(c/\rho)\sqrt m$ and $\ell$. On $K$ take local coordinate $\tau=\log p$ and put $N_\ell=\av{\sqrt V(1-Y_{\rm s}/U)^{1/4}}_\xi$. Then
\[
 |\partial_\tau\log u|\ge
       \min\{1,\rho/(c\sup_K|M|)\},\ |\ell|\ge\frac1{N_\ell}\left(\frac{d_K}{2\rho c}\right)^{1/2}
                  \left(\frac{c^2d_K}{4U}\right)^{1/4}.
\]
These lower bounds are uniform. On the initial annulus the two factors are near one. In the endpoint sector,
\[
  \left|\ell\frac{\dd\log u}{\dd m}\right|
   =|m|^{1/4}\frac{\rho c|L(m)|}{|M/A_1-A_1|}
   \asymp |m|^{1/4}.
\]
Thus $\omega=\ell\,\dd\log u$ never vanishes inside. The periods of $\dd\log u$ and of the phase differential computed on the real circle are
\[
 \oint\dd\log u=2\pi i,\ \oint\ell\,\dd\log u=i\int_0^{2\pi}\ell\,\dd\xi=2\pi i .
\]
At a fixed positive point of the initial annulus the odd primitive provides an analytic initial value. The same positive ray fixes the roots on the overlap. The limiting gap \eqref{eq:phase-gap} and the sector replacement lemma yield the global phase, winding numbers and bounds. On the real line $y_\xi=\ell>0$, so the inner image traces $|\zeta|=r_{\ee}$ once positively.
\end{proof}

\subsection{Counting preimages and matching the inverse branches}
The outer boundary need not be a simple curve in the image plane. Its winding number and the strict modulus inequality suffice to count preimages.

\begin{lemma}\label{lem:count}
In the annulus of Lemma~\ref{lem:surface} every $r_{\ee}<|\zeta'|\le\zeta_c,\ \zeta'\ne\zeta_c$ has exactly one interior preimage, simple. The inverse is single-valued and holomorphic and extends across the outer circle except at $\zeta_c$. Its leading nonconstant term is a nonzero multiple of $s^{4/5}$, and $\zeta_c$ has no interior preimage.
\end{lemma}

\begin{proof}
Orient both circles $\Gamma_{\rm in},\Gamma_{\rm out}$ in the generator direction. The outer image winds once about zero, with modulus $\zeta_c$ at the positive endpoint and strictly larger elsewhere by Lemma~\ref{lem:surface}. For $r_{\ee}<|\zeta'|\le\zeta_c,\ \zeta'\ne\zeta_c$ the segment $[0,\zeta']$ misses this image, so its winding about $\zeta'$ equals its winding about zero.

The inner winding about $\zeta'$ is zero. The argument principle gives
\[
 \#\{\zeta=\zeta'\}
 =\operatorname{wind}(\zeta(\Gamma_{\rm out}),\zeta')
  -\operatorname{wind}(\zeta(\Gamma_{\rm in}),\zeta')=1-0=1 ,
\]
counting multiplicities. The target has positive distance from both compact boundary images. By continuity the circles can first be pushed inwards, losing no preimages or winding. Self-intersections do not affect the argument.

Simplicity gives local inverses agreeing by uniqueness. On the inner circle $\partial_{\log|u|}\log|\zeta|=\Re\ell>0$ and the circle maps bijectively, identifying the outward inverse with the physical germ. For noncritical outer targets the preimage remains interior, giving continuation across the circle. Pull back $u/r_{\ee}$ to the simply connected strip in $y$ and take the logarithm with lift $\xi(0)=0$.

Since $\xi(y+2\pi)-\xi(y)$ is continuous with values in $2\pi\mathbb Z$, the real normalization gives $2\pi$ throughout.
At the endpoint $m\mapsto mE(m)^{4/5}$ has nonzero derivative. Equate it to $s^{4/5}$ with branch fixed by $s>0$, giving inverse sectors of half-angle below $5\alpha/4$, in particular $\pi/2+\eta_0$. The inverse lands inside for small $s>0$. Fix $\pi/2+\eta_0<5\alpha/4$ and reduce the common radius so $|\arg m|\le(4/5)(\pi/2+\eta_0)+o(1)<\alpha$. Uniqueness on the overlap with $\Re s>0$ identifies the inverse and covers
both short arcs on $\Re s=0$. If $\zeta_c$ also had an interior preimage, slightly smaller positive targets would have two preimages, one in a compact interior disk and one tending to the endpoint. By $u=r_{\ee} e^{i\xi}$, writing $\xi_c$ for the real-ray limit,
\[
 \xi(y)=\xi_c+
 \frac{\rho c\,E(0)^{-4/5}}{i\big(M(0)/A_1(0)-A_1(0)\big)}
 s^{4/5}+O(s^{8/5}),
\]
where $M(0)=-\theta/c^2$ and all values are at $m=0$. The fractional coefficient is nonzero even at $\theta=0$ where $M$ and $m$ vanish together.
\end{proof}

\begin{lemma}\label{lem:match}
Overlapping parameter neighborhoods give the same physical inverse, endpoint image and analytic germ of $\mathfrak S$, including the two constructions at $q=4/5$.
\end{lemma}

\begin{proof}
Normalize both by $\xi(0)=0$ and $y(0)=0$. They contain the same real germ. Assume $\Sigma_1\le\Sigma_2$. The strips $\mathcal S_j=\{y:-\Sigma_j<\Im y<0\}$ satisfy $\mathcal S_1\subset\mathcal S_2$. Local inversion near the real axis gives agreement on an open part of $\mathcal S_1$, hence throughout $\mathcal S_1$. If $\Sigma_1<\Sigma_2$ then $-i\Sigma_1$ lies inside $\mathcal S_2$,
giving continuation across a nonremovable singularity by Lemma~\ref{lem:count}. Thus $\Sigma_1=\Sigma_2$ and $\zeta_{c,1}=\zeta_{c,2}$. The functions $u,x,M,B,V$ of $y$ agree throughout. As $s\to0^+$ both values of $m$ approach zero with equal limits for $u,x$. Choosing branches by $s>0$, the function $m$ of $s^{4/5}$ has nonzero derivative at zero. Thus the common coordinate $m$ identifies the endpoint germs.

At $q_0=4/5$ both calculations have strict margins, giving open complex polydisks about $(4/5,0,0)$. With smaller radii $a,b,d$ their intersection contains
\[
 (4/5-a,4/5+a)\times(0,b)\times(0,d)
 \ \text{in }(q,\ee^2,\theta),
\]
with $a$ small enough for $0<q<1$. Applying the one-variable identity theorem successively gives agreement in the smaller polydisk. The same argument works on every overlap. Positive logarithms identify the germs of $\mathfrak S$ through zero amplitude and angle.
\end{proof}

\begin{proof}[Proof of Theorem~\ref{th:physical-branch}]
For each $q_0$ Lemma~\ref{lem:basecharts} gives a limiting arc and opening. Lemma~\ref{lem:surface} carries the modulus gap and period to positive amplitude. Lemma~\ref{lem:count} gives the physical branch and unique first critical image. Lemma~\ref{lem:match} identifies the solutions on overlaps, including $q=4/5$. Since $r_{\ee}=\ee/2$ and the endpoint value is analytic, so is $\mathfrak S=\log(2\zeta_c)$.

For targets outside a fixed neighborhood of the endpoint, $|s|\le C|m|^{5/4}$ keeps preimages outside a common small disk. The near-identity estimates cover the long inner annulus. Cover the rest by finitely many local disks with branches $\mathcal Z=\log\zeta$. These may cross the boundary by extended sectors, the overlap $N$ and local roots away from $m=0$. Cover the compact set by half-radius disks. The differential bounds from Lemma~\ref{lem:surface} and Cauchy estimates give
common constants $|\mathcal Z'|\ge a_*>0,\ |\mathcal Z''|\le A_*$. Take common radius $\delta_*>0$ with $A_*\delta_*<a_*/2$. Linearization and Rouch\'e's theorem give inverse disks of radius $a_*\delta_*/2$, also in $y$ since $\dd\mathcal Z=i\,\dd y$. Bounds for $B,V,\ell,F_{\rm tr}/\sqrt\beta$ and reciprocals transfer to the inverse disks.

At the endpoint take the germ $s=\log(\zeta_c/\zeta)$ vanishing there. For $s>0$ choose $m>0$ and continue the logarithm $\log s$ in $|\arg s|<\pi/2+\eta_0$. Thus $m=s^{4/5}J(s^{4/5})$ for a unit $J$ with $J(0)=E(0)^{-4/5}>0$. Choosing roots from the positive side gives $\ell=s^{1/5}J^{1/4}L$ and $F_{\rm tr}/\sqrt\beta=(c/\rho)s^{2/5}J^{1/2}$.

These are the continued branches by uniqueness. On a smaller sector for $\Re s\ge0$ and $s\ne0$ disks of radius $c_*|s|$ lie in the original sector. Since $\dd s=-i\,\dd y$ this gives the required $y$ disks for Section~\ref{sec:normal}. The formulas hold for nearby complex parameters with fixed relative coordinate $\zeta/\zeta_c$. Take a finite subcover of $[0,e^{-2h_*}]$, fixing endpoint radii and angles, compact lower bounds and boundary gaps before choosing parameter neighborhoods.

Taking positive minima of the amplitude, angle, inverse radius and sector margins gives common constants. In particular $\sup|\mathfrak S|<\infty$ before choosing the strip width in Section~\ref{sec:normal}.
\end{proof}

\subsection{A direct proof for deep water}\label{sec:deepcircle}

\begin{corollary}\label{cor:deep-inverse}
There is $q_{\rm d}>0$ such that Theorem~\ref{th:physical-branch} on $0\le q\le q_{\rm d}$ requires no interval calculation. In particular for the allowed $\theta$,
\[
  \mathfrak S(0,0,\theta)=\log(1+\theta)+\frac{\pi}{2}+3\log 2-4 .
\]
\end{corollary}

\begin{proof}

In deep water we obtain $A_1(x)=a_1(x)$ on a fixed annulus by taking the reciprocal of the second series in \eqref{eq:reflection}. Along radial lines in $u$,
\[
 \rho c\,u x_u=c^2 Mx,\ \rho c\,u M_u=M/A_1(x)-A_1(x),\ \rho c V=\frac{1-c^2 M x\partial_x A_1}{A_1}.
\]
At $q=\ee^2=0$ we have $c=\rho=A_1=1$. The explicit solution in Section~\ref{sec:physical-branch} gives
\[
 M_0=1-2u,\ x_0=u e^{-2u},\ Y_{\rm s}=u,\ \ell_0=(1-u/u_c)^{1/4},\ u_c=(1+\theta)/2 .
\]
Here $u$ is held fixed. At $q=0$ and positive amplitude the terms $(r_{\ee}^2/x)^n$ remain in $A_1^{-1}$. Here $x\partial_x A_1$ is $B_1$ of Lemma~\ref{lem:turn}.

Fix $d>0$ small so $r_{\ee}\le |u|\le 2d$ is covered by the initial inversion. On $d\le|u|\le3/4$ the modulus of $x_0$ is bounded above and away from zero. Take an open neighborhood of its compact image whose closure avoids zero. For small $|q|,|\ee^2|$ both $C|Q_Hx|,C|r_{\ee}^2/x|$ are below $1/2$. The series tends uniformly to one, so its reciprocal $A_1$ is holomorphic there and $A_1\to1,\ \partial_x A_1\to0$ on smaller neighborhoods. The equation is analytic in a fixed neighborhood of the limiting trajectories
without division by $M$. The radial logarithmic lengths are at most $\log(3/(4d))$. Starting at $|u|=d$ write $Y=(x,M)$ in $\log u=t+i\psi$, with $Y_t=F(Y)$. Let $L$ bound the Lipschitz constant, $T=\log(3/(4d))$ and $\eta$ bound both initial and vector field errors along the limiting path. Until first exit the difference is bounded by $(1+T)e^{LT}\eta$. Reducing parameters makes this less than half the available radius, excluding exit. By smooth dependence $Z=Y_\psi-iY_t$ satisfies $Z_t=F_YZ$.

Initially $Z=0$, proving the Cauchy--Riemann equations throughout. Translation by $2\pi$ preserves initial values, hence the solution. No inversion at $x_0'(1/2)=0$ is involved.
Compare $m=M+\theta/c^2$ with $1-2u$ on a small circle about $1/2$. Rouch\'e's theorem, compact separation elsewhere and the inner estimates give a single simple zero $u_e$ of $m$. This zero varies analytically in $(q,\ee^2,\theta)$ and is positive real by symmetry. Both $B,V$ stay close to one. By $1-Y_{\rm s}/U=c^2m/(D_{\rm B}+\theta)$ the zeros of $\ell$ come from $m$. Use only $r_{\ee}\le |u|\le u_e$.

On the inner circle $m,V$ are positive, so both have zero winding in the open annulus and admit single-valued roots. Since $\oint\ell\,\dd\log u=2\pi i$ the primitive defining $\zeta$ is single-valued. The inner circle maps once positively onto $|\zeta|=r_{\ee}$.

Put $w=u/u_e$. In the model $\ell_0=1-\sum_{n\ge1}b_nw^n$ with $b_n>0$, $b_1=1/4$ and $\sum b_n=1$ by the limit from below. Since $\dd\log\zeta=\ell\,\dd\log u$,
\[
 \log|\zeta(u_e e^{it})/\zeta(u_e)|=
 \sum_{n\ge1}\frac{b_n}n(1-\cos nt)\ge (1-\cos t)/4
 \ (q=\ee^2=0).
\]
At positive amplitude near $w=1$ write $m=(1-w)P(w)$ with $P(1)>0$. Separating the real fourth root gives $\ell=(1-w)^{1/4}\widetilde L(w)$ with $\widetilde L$ a unit. Hence
\[
 s=\int_w^1(1-v)^{1/4}\widetilde L(v)\,\frac{\dd v}{v}
 =(1-w)^{5/4}H_e(w),\ H_e(1)=4\widetilde L(1)/5>0 .
\]
The units and derivatives have common bounds. Along $w=e^{it}$, since $\cos(5\pi/8)<0$ we get $-\Re s\ge c_1|t|^{5/4}$ on a uniform short arc. On the rest use the strict model gap and continuity. Let $\zeta_c=\zeta(u_e)>0$. The initial $\zeta/u$ fixes the constant. Removing $(1-w)^{1/4}$ from the final integral gives analytic parameter dependence with an integrable majorant. Thus $\mathfrak S=\log(2\zeta_c)$ is analytic near the closed box and
$\log(\zeta_c/r_{\ee})=\log(1/\ee)+\mathfrak S$.
For $r_{\ee}<|\zeta'|\le\zeta_c,\ \zeta'\ne\zeta_c$ move the target radially to zero without meeting the outer image. The outer and inner winding numbers at the initial target are one and zero. Approximate the outer circle from inside using positive distance. The argument principle gives one simple preimage. Since $\ell\ne0$ the local inverses agree by uniqueness. At the inner circle $\partial_{\log|u|}\log|\zeta|=\Re\ell>0$ and the argument increases strictly by one turn, identifying the inverse with the physical germ.

At $m=0$,
\[
 \frac{\dd\log u}{\dd m}=\frac{\rho c}{M/A_1-A_1}\ne0,\ s=m^{5/4}E(m),\ E(0)>0.
\]
Fix $2\pi/5<\alpha<\pi/2$. By $P(1)>0$ the source in $m$ contains a common sector of this half-angle. Invert $mE(m)^{4/5}$ to get a sector in $s$ wider than the right half-plane. The inverse agrees on the positive ray by counting. Another interior preimage of the critical value would give two after a small decrease of the target. Lifting $\log(u/r_{\ee})$ from the real normalization gives $\xi(y+2\pi)=\xi(y)+2\pi$. Since $\dd\log u/\dd m$ is nonzero, the term in $s^{4/5}$ of $\xi$ does not vanish.

Away from the endpoint the inner annulus already has uniform inverse disks. On the remaining compact set $\ell$ is bounded away from zero with uniformly bounded derivatives nearby. Take the germ $H(t)=\log(\zeta(u_0 e^t)/\zeta(u_0))$ vanishing at zero. On $|t|<a$ let $|H''|\le L$ and $|H'(0)|\ge b>0$. Choose $0<d_0<\min(a/2,b/(2L))$. On $|t|=d_0$ the linearization error is at most $bd_0/4$, so for $|v|<bd_0/2$ Rouch\'e's theorem gives one simple root of $H(t)=v$ and a common $y$ disk.

First shrink the source endpoint disk so its image lies in the excluded neighborhood. Near the endpoint take a smaller sector to obtain disks along $\Re s\ge0$ of radius $c_2|s|$. Reduce $q_{\rm d}$ to make all choices uniform for $0\le q\le q_{\rm d}$.

For the endpoint constant take $q=0$ and fixed small $\theta\ge0$ and let $\ee^2\to0^+$. Evaluating continuously at $m=0$ gives
\[
 \zeta_c=u_c e^{J_*},\ J_*=\int_0^1\frac{(1-t)^{1/4}-1}{t}\,\dd t
   =-\int_0^1\frac{4z^3}{(1+z)(1+z^2)}\,\dd z
   =\frac{\pi}{2}+3\log2-4 .
\]
Here $z=(1-t)^{1/4}$. A primitive in the second integral with its minus sign is $-4z+2\log(1+z)+\log(1+z^2)+2\arctan z$. Using $2u_c=1+\theta$ and $\mathfrak S=\log(2\zeta_c)$ gives $\mathfrak S(0,0,\theta)=\log(1+\theta)+\pi/2+3\log2-4$.
\end{proof}

\clearpage
\section{Exponentially small coupling at high order}\label{sec:normal}
Fix a point at which both diagonal entries of the two-mode Schur complement vanish at $\omega=X$. By \eqref{eq:real-height}, a nonzero entry $S_{21}$ gives positive width at $X$. We expect this entry to have size $p e^{-p\Sigma}$. For $\ee=e^{-p^3}$ this is $p e^{-p^4+O(p)}$, too small for an absolute error $O(e^{-cp^2})$ on the real axis.

We compare the Dirichlet--Neumann operator with a differential expansion on a strip of half-width $\sigma=\log(\delta/\ee)$ with fixed small $\delta>0$. A bounded $\Sigma-\sigma$ means that restoring the critical weight across $p$ modes costs only $e^{O(p)}$. Only the finite differential expressions need continuation to the critical line. Their double pole determines the leading positive Fourier coefficients. A nonnegative triangular matrix controls their accumulation in elimination.

\subsection{Coordinates and the coupling bound}
Constants may depend on $h_*>0$, the angular margin and fixed detuning box, uniformly in $h$ through infinite depth, large $p$ and $0<\ee<\ee_*$. Use horizontal coordinate $z$ and downward depth $s$. Let $\mathcal F(z,s)=(x_{\rm ph},Y_{\rm ph})$ denote the conformal map with bulk Jacobian $J$ and surface value $J_0$. On the surface $(x_{\rm ph},Y_{\rm ph})=(Z(z),W(z))$. Subscripts such as $x_{{\rm ph},z}$ mean $\partial_z x_{\rm ph}$.

Use $a,b$ of \eqref{eq:wave} and restore $m=a^2/b$ and $\rho=\av{1/a}_z^{-1}$. In \eqref{eq:detunings} the variables $r,\upsilon$ measure radial and Bloch detuning, and $\alpha$ is the absolute transverse wave number. The direction is $\theta=X^2/\beta$, whereas the phase shift $\Theta=\theta_p+\upsilon/p$ depends on parity and $\upsilon$. For transport coordinate $\xi$ and phase $y$ set
\[
\begin{aligned}
 &R=p^2,\ X\ge0,\ \nu=X/\rho,\ \beta=\alpha^2,\ \xi_z=\rho/a,\ V=b/(\rho a),\\
 &A=x_{{\rm ph},\xi}+i Y_{{\rm ph},\xi},\ B=x_{{\rm ph},\xi}-i Y_{{\rm ph},\xi},\ F^2=\nu^2+\beta AB,\ \Phi=\av{\sqrt{FV}}_\xi,\\
 &y=g(z),\ \ell=y_\xi=\sqrt{FV}/\Phi,\ G_1=g'=\ell\rho/a,\ a_s^2=V/\ell=(mG_1)^{-1},\\
 &D=-i\partial_y,\ g_1=\nu a_s^2/(2F),\ G=D+\Theta+g_1,\ D'=G+\nu/\ell,\ C_0=\ell/B,\\
 &T=(F-\nu)/(RB),\ N=(F+\nu)/(RB),\ s_0=N+T .
\end{aligned}
\]
Coordinates vanish at zero and roots are positive on the real line. Derivatives in $A,B$ are along the surface. We use $a_s$ as the name of the positive multiplier $(V/\ell)^{1/2}$. Both $G,D'$ are first-order operators. We retain the subscripts in $G_{\mu,\alpha}$ for the Dirichlet--Neumann operator and write $K$ for its transform. Since $x_{{\rm ph},\xi}-i Y_{{\rm ph},\xi}=(a/\rho)/a_0=c a_1/\rho$ the factor $B$ agrees with Theorem~\ref{th:physical-branch}, and $AB=c^2 M/\rho^2$ with $M=J_0^{-1}$. Hence $F=F_{\rm tr}$ and $y,\ell,V$ agree with those of Section~\ref{sec:physical-branch},
including their analytic germs. Take $0\le X/R\le\chi_*$ for fixed small $\chi_*>0$. Put $\Phi^2=R/4+r$ and require $\beta/R^2$ in a fixed compact subinterval of $(0,\infty)$. Since $\Phi^2(X,0)=\kappa X$ with $\kappa=\av{(am)^{-1/2}}_z^2\asymp1$ choose $\chi_*$ so $4\kappa X/R$ is small throughout.

At the flat wave with $s_h=\tanh h$ we have $\Phi^2/R=s_h^{-1}\sqrt{X^2/(s_h R^2)+\beta/R^2}$, and for $X=r=0$ this gives $\beta/R^2=s_h^2/16$. For small $4\kappa X/R$ and amplitude, continuity gives $\beta/R^2$ in a fixed compact interval with $\theta=X^2/\beta$ in Theorem~\ref{th:physical-branch}. Thus $\alpha$ is comparable to $R$, separated from the endpoint $\alpha=0$
where Theorem~\ref{th:coupling} makes no assertion. The derivative of $\Phi^2/R$ in $\beta/R^2$ is uniformly positive by the integral formula. Thus the fixed $r$ box extends analytically to $|r|\le cR$ with normalized coefficients close to real values for small $c$. For even and odd $p$ take $\theta_p=0,1/2$ respectively. Start with real bounded $r,\upsilon$ and $\omega=X$. Choose a lift $\mu$ and a periodic phase $\phi$ defining $U$ by
\[
 l=G_1 g_1,\ \mu=\av{X/a+l}_z+\Theta,\ \phi'=X/a+l+\Theta G_1-\mu,\ \phi(0)=0,\ U f=e^{i\phi}a_s f\circ g .
\]
Pull the multipliers in $U$ back by $y=g(z)$. Write $U_0 f=e^{i\phi} f\circ g$, so $U=U_0 a_s$.

\begin{proposition}
At fixed real parameters $U_0,U$ are isomorphisms from the $y$ to the $z$ periodic $L^2$ spaces and on $H^2$. Write $P=(D_\mu-X/a)m(D_\mu-X/a)-G_{\mu,\alpha}$, $D_\mu=-i\partial_z+\mu$. Here $G_{\mu,\alpha}$ takes the top $-\partial_s$ trace of the solution of $(-\partial_s^2+D_\mu^2+\beta J)w=0$ with Neumann bottom or $H^2$ extension at infinite depth.

If $w$ solves $\mathscr B w=0$ with $w(0)=f$ and the same bottom condition, then $K:H^2(\mathbb T)\to L^2(\mathbb T)$ and
\begin{equation}\label{eq:normal-body}
 \mathscr B=-\partial_s^2+(G_1D')^2+\beta J,\ Kf=-G_1^{-1}w_s(0),\ \mathcal A=U^* P U=a_s(Ga_s^{-2}G-K)a_s .
\end{equation}
Thus $U$ identifies the graph domains of $\mathcal A$ and $P$.
\end{proposition}

\begin{proof}
Since $G_1=g'$ is positive and bounded away from zero and $\av{G_1}_z=1$, we have $\av{\phi'}_z=0$. Smooth changes of coordinate and nonvanishing factors give the isomorphisms. For fixed parameters elliptic regularity or the inverse and lifting below take $H^2$ traces into bulk $H^2$ with normal trace in $H^{1/2}$. The depth $s$ is unchanged. On smooth columns,
\[
 \begin{aligned}
 &U_0^{-1}D_\mu U_0
   =G_1D+\phi'+\mu=G_1(D+\Theta+g_1)+X/a=G_1D',\ U_0^{-1}(D_\mu-X/a)U_0=G_1G,\ U_0^*U_0=G_1^{-1},\\
 &U_0^*G_{\mu,\alpha}U_0 f= -G_1^{-1}\partial_s w(0)=Kf,\ U_0^*P U_0=G(mG_1)G-K .
\end{aligned}
\]
On the right compose all $z$ multipliers with $g^{-1}$. Since $mG_1=a_s^{-2}$ we obtain \eqref{eq:normal-body} on $H^2$ by density. The comparison $\|\mathcal A f\|\asymp\|P U f\|$ follows from invertibility of $U^*$ on $L^2$. These equivalences may depend on $p$.
\end{proof}
The normal term in $\mathcal A f$ is therefore $-a_s K(a_s f)$. Extract the constant principal part by writing $\mathcal A=(D+\Theta)^2-\Phi^2+E$. We use $\widehat f_j=\av{e^{-\mathrm i j y}f(y)}_y$. Relative index $j$ represents actual mode $\kappa_j=j_-+j$, $j_-=-p/2-\theta_p$. Write $S$ for the Schur complement in retained order $0,p$. Thus $S_{21}$ is in column $0$ and row $p$.

The difference $k=i-j$ between column $j$ and row $i$ is unchanged by reindexing.

The proof uses two distinct strips of analyticity.
\begin{enumerate}
\item By Lemma~\ref{lem:wave} the amplitude coefficients of $x_{\rm ph}(z,0)-z,Y_{\rm ph}(z,0)$ and the periodic coefficients at degree $n$ contain only $|k|\le n$. The same bounds hold for coordinate derivatives throughout the bulk. Take $\sigma=\log(\delta/\ee)\ge2$ with arbitrarily small fixed $\delta$. The strip $|\Im y|\le\sigma$ widens as $\ee\to0^+$. On $|\Im y|\le\sigma+6\tau$ for fixed $\tau>0$,
coordinate derivatives, inverse Jacobians, normalized coefficients and fixed derivatives differ from flat values by $O(\delta)$. Indeed on a slightly wider strip in $z$ each order costs $O((C\delta)^n)$ times a fixed polynomial in $n$. Both $e^{-ns}$ and $e^{-n(2H-s)}$ are at most one for depth $H$. The zero mean of $g'-1$ gives a periodic primitive by division by nonzero frequencies with constant fixed on the real axis. Thus $g-z=O(\delta)$. With one extra unit of width in $z$
we may arrange $|g-z|,|g'-1|<1/4$. For each $y$ the map $z\mapsto y-(g(z)-z)$ contracts $|z-y|\le1/2$. Denote its fixed point by $z(y)$. Since $J_0=1+O(\delta)$,
\[
 \sup_{|\Im y|\le\sigma+6\tau}
 |M(z(y))-1|=\sup_{|\Im y|\le\sigma+6\tau}|J_0(z(y))^{-1}-1|\le C\delta<1/2 .
\]
The branch agrees with Section~\ref{sec:physical-branch}. All zeros of $M$ stay at distance at least $3\tau$ from $|\Im y|\le\sigma+3\tau$ uniformly as $\theta\to0^+$. We use phase derivatives only, requiring no complex bound for $e^{i\phi}$.
\item For the same wave and radial parameter, Theorem~\ref{th:physical-branch} gives $\Sigma=\log(1/\ee)+O(1)$. Reducing $\delta$ gives $1\le\Sigma-\sigma\le K_0$ for fixed $K_0$ since the difference is $\mathfrak S-\log\delta$. Set $y_e=-i\Sigma$ and $z_e=y-y_e$. We use the following consequences in Proposition~\ref{prop:jump}.
\end{enumerate}
We have $\sqrt\beta/R\asymp1$. Write $m_{\rm e}=M+\theta/c^2$ for the endpoint coordinate to distinguish it from $m=a^2/b$. The identity $F^2/R^2=\beta c^2 m_{\rm e}/(R^2\rho^2)$ gives a simple zero in this coordinate at $m_{\rm e}=0$. When $\theta>0$ the interior turn $M=0$ has $m_{\rm e}=\theta/c^2$, $F=\nu$, $T=0$ and $N+T=2\nu/(RB)\ne0$. These factors remain regular although $a=cM$ vanishes and $G_1=\ell\rho/a$ diverges. Away from the endpoint $B,V,\ell,F/R$ and reciprocals have uniform disks, while at the endpoint their powers of $-iz_e$ are respectively $0,0,1/5,2/5$ times analytic units in $(-iz_e)^{4/5}$.

We solve the bulk equation only on the first strip and continue the finite differential expressions beyond it.

\begin{theorem}\label{th:coupling}
Fix $h_*>0$, the angular range above and $0<M_0<\infty$. There exist $P_0,\ee_*>0$ such that for every integer $p\ge P_0$, $h_*\le h\le\infty$, $0<\ee<\ee_*$, $0\le X/p^2\le\chi_*$ and $(r,\upsilon)\in[-M_0,M_0]^2$, the compression at $\omega=X$ to the complement of the two modes is invertible and
\begin{equation}\label{eq:coupling}
 \frac{e^{p\Sigma}}{p}|S_{21}|\ge \frac{9}{200}.
\end{equation}
Here $\Sigma$ is the actual distance to the critical image. The thresholds $P_0$ and $\ee_*$ depend only on the given data.
\end{theorem}
Choose any simultaneous zero $(r_0,\upsilon_0)$ of the diagonal entries as in Lemma~\ref{lem:tworeal}. With $X$ and the corresponding $\alpha$ fixed, evaluate $b_*=S_{21}$ and $\Sigma_*$ at this point. The condition $\partial_\varpi\mathfrak D=0$ at $\varpi=0$ selects $\upsilon_c$. When $F_p>0$, the nonreal root occurs at $\upsilon(F_p)$.

At $\upsilon_0$ only off-diagonal products contribute to the frequency derivative of the determinant. Thus \eqref{eq:sign} and the lemma give
\[
 |\upsilon_c-\upsilon_0|\le C|b_*|/p,\ |D_p-|b_*|^2|\le C|b_*|^2/p^2,\ |F_p-D_p|\le C|D_p|/p .
\]
Hence $b_*\ne0$ implies $\sqrt{F_p}\ge(1-C/p)|b_*|$ however small the coupling. Section~\ref{sec:synthesis} identifies the two reductions for \eqref{eq:all-orders}. The proof of \eqref{eq:coupling} itself requires no nonreal root.

Fix the geometry and $C_\Sigma\ge\sup|\mathfrak S|$ first. Choose $\tau>0$, $0<4\gamma<\tau$ and an upper bound $\delta_{\max}$ ensuring $|M-1|,|J-1|,|G_1-1|<1/2$. Then choose $\delta$ small and the truncation fraction $\eta>0$ small for the inverse and Lemma~\ref{lem:normal-compare}, with $-\log\delta-C_\Sigma\ge1+6\tau$. Put $K_0=C_\Sigma-\log\delta$. Take $A_0>16$, $A>0$ with $\gamma A_0/2>6K_0+1$ and $\gamma A>1$. Reduce $\ee_*$ so $\log(\delta/\ee_*)\ge\max(2,(1+K_0)/2)$. Finally increase $P_0$ for the radial and complementary bounds, $4p\le\lfloor\eta p^2\rfloor/4$ and the final error estimate.

Thus $2\sigma-K_0\ge1$ with no restriction on $p\ee$, $p\ee^2$ or $\log(1/\ee)$.

\subsection{The bulk inverse and the bottom correction}
Translate all coefficients of \eqref{eq:normal-body} by $y\mapsto y+\varkappa$ with complex $\varkappa$ and frequency fixed at $\omega=X$. Use superscript $\varkappa$ when needed. The variable $y$ remains real and periodic, and $s$ ranges over $(0,H)$. Replace the real $J=|\det D\mathcal F|=x_{{\rm ph},z}^2+Y_{{\rm ph},z}^2$ under translation by the analytic product
\[
 J^\varkappa(y,s)=
 \big[(x_{{\rm ph},z}+i Y_{{\rm ph},z})(x_{{\rm ph},z}-i Y_{{\rm ph},z})\big]_{z=g^{-1}(y+\varkappa),\,s},
\]
at the same point. Both factors on $|\Im\varkappa|\le\sigma+6\tau$ are $1+O(\delta)$. Reducing $\delta_{\max}$ ensures $\Re (G_1^\varkappa)^2\ge1/2$ and $\Re J^\varkappa\ge1/2$ for the principal part and large potential. Translate coefficients of \eqref{eq:normal-body} without taking new adjoints. Use $|\Im\varkappa|\le\sigma+3\tau$ for the bulk and trace estimates
and $|\Im\varkappa|\le\sigma+2\tau$ for complementary inverses. Use bulk norms on $\mathbb T\times(0,H)$ and boundary norms on $\mathbb T$, both $L^2$. Put $\mathcal D_R=H^2(\mathbb T)$ and $\|f\|_{\mathcal D_R}=\|f\|+R^{-1}\|D^2 f\|$. Write
\[
 \|v\|_{2,R}=R^2\|v\|+R\|\nabla v\|+\|\nabla^2 v\| .
\]
The homogeneous domain is $H^2$ with $v(0)=0$ and at finite depth $v_s(H)=0$. At infinite depth take $H^2$ on the half-cylinder. The reference operator $-\partial_s^2+(D+\nu)^2+\beta$ controls $\xi_s^2+k^2+R^2$ for vertical and horizontal frequencies $\xi_s,k$ since $\beta\ge cR^2$ and $|\nu|\le CR$. Invert by horizontal Fourier series and vertical mixed sine series,
or the sine transform at infinite depth. In $G_1D'-(D+\nu)$ the first- and zeroth-order coefficients are $O(\delta)$ and $O(1+R\delta)$, also after fixed derivatives. Since $J-1=O(\delta)$ the relative error is $O(\delta+1/R)$. Neumann inversion gives
\begin{equation}\label{eq:normal-inverse}
 R^2\|w\|+R\|\nabla w\|+\|\nabla^2 w\|
       +R^{1/2}\|w_s(0)\|\le C\|\mathscr B w\| .
\end{equation}
Integrate the derivative of $\|w_s(s)\|^2$ on $[0,S]$. For finite $S=H$ the bottom derivative vanishes. Otherwise use $w_s\in L^2$ to take $S_j\to\infty$ with $\|w_s(S_j)\|\to0$. Both give $\|w_s(0)\|^2\le 2\|w_s\|\,\|w_{ss}\|$ for homogeneous conditions.

Throughout the strip,
\begin{equation}\label{eq:normal-K}
 K=F/\ell+(\nu/F)D+O_{\mathcal D_R\to L^2}(1),\ \|E\|_{\mathcal D_R\to L^2}\le C .
\end{equation}
Fix $b_0>0$ with $6b_0<H$, for instance $b_0=\min(1,h_*/16)$ after reducing amplitude so $H\ge h_*/2$. Take smooth $\chi$ equal to one on $[0,b_0]$ and zero on $[2b_0,\infty)$. Put $L=G_1F/\ell$, $q=G_1\nu/\ell$ and $D_z=G_1D$. Here $q$ is $X/a$. For inputs on actual modes $|k|\le R$ take the trial extension $\chi e^{-Ls}(f-s(\nu/F)D_z f)$.

We have $L^2=q^2+\beta J_0$ and $\Re L\gtrsim R$. Set $C_f=(\nu/F)D_z f$, $h_f=f-sC_f$ and $b_1=G_1(\Theta+g_1)$. Where $\chi=1$ expand
\[
 e^{Ls}\mathscr B(e^{-Ls}h_f)=
 \left[(D_z+q+b_1+is\partial_z L)^2-q^2+\beta(J-J_0)\right]h_f-2LC_f ,
\]
preserving product order, with $\partial_z=G_1\partial_y$. The term $2qD_z f$ cancels $-2LC_f$. With $B_s=b_1+is\partial_zL$ and $Q_s=D_z+B_s$ the remaining terms are
\[
 Q_s^2h_f+(D_zq)h_f+2qB_sh_f-2sqD_z C_f+\beta(J-J_0)h_f ,
\]
where $(D_zq)$ differentiates only $q$. Cutoff derivatives occur only at $s\ge b_0$. Since $J-J_0=O(s)$ and fixed derivatives of $L,q$ are $O(R)$, absorbing powers of $(1+Rs)$ bounds each slice by
\[
 C e^{-cRs}\big(R\|f\|+\|Df\|+\|D^2 f\|+R^{-1}\|D^3 f\|\big)
 \le CR e^{-cRs}\|f\|_{\mathcal D_R}.
\]
For $|k|>R$ use $\chi e^{-Rs}f$ and $R^2\|f\|+R\|Df\|\le2\|D^2 f\|$ to obtain the same final bound. The $L^2$ norm in $s$ gives a bulk residual at most $C\sqrt R\|f\|_{\mathcal D_R}$, so \eqref{eq:normal-inverse} bounds the trace error. The high-mode trial trace differs from the principal expression within this bound. In \eqref{eq:normal-body} use $a_s^2 F/\ell=\Phi^2$ and $2g_1=a_s^2\nu/F$ to cancel the large and first-order terms.

To fix domains at each $R$ use $L_*f=\chi e^{-Rs}f$. Denote the homogeneous operator by $\mathscr B^\varkappa_{\rm hom}$ and the translated extension by $\mathcal P^\varkappa$. Then
\[
 \mathcal P^\varkappa=L_*-(\mathscr B^\varkappa_{\rm hom})^{-1}\mathscr B^\varkappa L_* .
\]
Both corrected trials agree with this expression by homogeneous uniqueness. The lift may depend on $R$. Uniform bounds come from the residual. The inequality $2\|Df\|\le\sqrt R\|f\|_{\mathcal D_R}$ shows that multipliers with two bounded derivatives preserve the domain norm. Thus the extension, normal trace and translated entries are holomorphic. Real translation covariance continues entrywise to
\begin{equation}\label{eq:normal-shift}
 \mathsf B^\varkappa_{ij}=e^{\mathrm i(i-j)\varkappa}\mathsf B^0_{ij},
 \ \mathsf B^\varkappa\in\{K^\varkappa,E^\varkappa\}.
\end{equation}
Only individual entries are continued. For $\mathsf B=E$ or $K-F/\ell-(\nu/F)D$ these estimates hold on $|\Im\varkappa|\le\sigma+3\tau$. From $|\Im\varkappa|\le\sigma+2\tau$ shift further by $-\mathrm i\tau\,\operatorname{sgn}(i-j)$ to obtain
\[
 |\mathsf B^\varkappa_{ij}|\le C d_j e^{-\tau|i-j|},\ d_j=1+j^2/R .
\]
Here $i,j$ are actual indices. Since $d_j/d_i\le2(1+|i-j|^2)$, weighting the left by $e^{4\gamma|i-j|}/\min(d_i,d_j)$ gives bounded row and column sums for $4\gamma<\tau$, also for infinite intermediate sums without output projection.

\begin{proposition}\label{prop:compress}
Let $Q$ project onto any subset of Fourier modes remaining after deletion of relative indices $0,p$, possibly the entire complement. On $Q\mathcal D_R$ the operator $Q\mathcal A^\varkappa Q$ is invertible for $|\Im\varkappa|\le\sigma+2\tau$, with inverse holomorphic near this closed strip and
\[
 \sup_{|\Im\varkappa|\le\sigma+2\tau}
 \|(Q\mathcal A^\varkappa Q)^{-1}\|_{QL^2\to Q\mathcal D_R}\le C/p ,
\]
uniformly in the subset. Two-mode Schur complements are holomorphic. Both their entries and those of the complementary inverse obey \eqref{eq:normal-shift}.
\end{proposition}

\begin{proof}
Write $\mathcal A^\varkappa=-\diag(\Delta_j)+E^\varkappa$ and $\kappa_j=j_-+j$. Then
\[
 \Delta_j=\Phi^2-(\kappa_j+\Theta)^2
 =j(p-j)+r-2\upsilon(j-p/2)/p-\upsilon^2/p^2 .
\]
For $|j|\le3p$ the correction is $O(1)$ with $j\ne0,p$ implying $|j(p-j)|\ge p-1$. Outside, $|\Delta_j|\gtrsim j^2$. Thus $D_Q=-Q\diag(\Delta_j)Q$ satisfies
\[
 \|D_Q^{-1}\|_{QL^2\to Q\mathcal D_R}\le
 2\sup_{j\ne0,p}\frac{1+\kappa_j^2/R}{|\Delta_j|}\le C/p .
\]
Translated coefficients are holomorphic in $\varkappa$ on a wider strip in all required fixed derivative norms. The fixed-domain bulk inverse, lift and trace bound give holomorphy of $E^\varkappa$ in $\mathcal D_R\to L^2$. Thus $\|Q E^\varkappa Q D_Q^{-1}\|_{QL^2\to QL^2}\le C/p<1/2$ with inverse given by $D_Q^{-1}(I+Q E^\varkappa Q D_Q^{-1})^{-1}$. Back substitution uses only bounded maps and insertion and evaluation of retained modes. For real shifts $Q$ commutes with translation.

The identity theorem extends covariance entrywise.
\end{proof}
At fixed shift use the diagonal $W_{jj}=1+j^2/R$ in actual indices and the equivalent $\mathcal D_R$ norm $\|Wf\|_2$. Write $e_j$ for a Fourier basis vector. For bounded $B:\mathcal D_R\to L^2$ and $C:L^2\to\mathcal D_R$,
\[
 \sum_j |B_{ij}C_{jk}|
 \le \|(BW^{-1})^*e_i\|_2\,\|WC e_k\|_2 .
\]
Thus intermediate sums are taken between bounded translated maps. Fourier projections commute with $W$ and do not increase the bound. Apply \eqref{eq:normal-shift} entrywise only after establishing boundedness.

\begin{lemma}\label{lem:normal-factor}
Write $\mathcal P$ for the bulk extension in \eqref{eq:normal-body} and $\operatorname{Tr}$ for top trace. For $|\Im\varkappa|\le\sigma+2\tau$ and $f\in\mathcal D_R$ the translated $w=\mathcal P f$ satisfies
\[
 \|w\|_{H^2(\mathbb T\times(2b_0,H))}
 \le C e^{-cR}\|f\|_{\mathcal D_R}.
\]
On the same line define first for $f\in C^\infty(\mathbb T)$
\[
 \mathcal R_{\rm b} f=(K-D')C_0(K+D')f-\beta (A/\ell)f .
\]
At infinite depth $\mathcal R_{\rm b}=0$. At finite depth it is the normal trace of the correction below. In both cases the difference has a unique bounded extension $\mathcal D_R\to L^2$ with $\|\mathcal R_{\rm b}\|_{\mathcal D_R\to L^2}\le Ce^{-cR}$.
\end{lemma}

\begin{proof}
Choose smooth nondecreasing $\psi$ equal on $[0,b_0]$ to $s$ and constant on $[2b_0,\infty)$, with $0\le\psi\le s$. Put $t=\nu_0R\psi$ for fixed $0<\nu_0<1/2$. Multiplication by $e^t$ preserves homogeneous conditions and is bounded on the half-cylinder at fixed $R$. Directly,
\[
 e^t\mathscr B e^{-t}=\mathscr B+2t'\partial_s+t''-(t')^2,\ \|(2t'\partial_s+t''-(t')^2)v\|\le C(\nu_0+\nu_0^2)\|v\|_{2,R}.
\]
Choose $\nu_0$ small and absorb by \eqref{eq:normal-inverse}. For $L_f=\chi e^{-Rs}f$ the slice norm of $e^t\mathscr B L_f$ is bounded by
\[
 C e^{-Rs/2}\big(R^2\|f\|+R\|Df\|+\|D^2 f\|\big).
\]
Thus $v=e^t(w-L_f)$ satisfies homogeneous conditions and $\|v\|_{2,R}\le C R^{3/2}\|f\|_{\mathcal D_R}$. On $s\ge2b_0$ we have $L_f=0$ and $t$ constant at least $\nu_0 R b_0$. Remove the weight and absorb $R^{3/2}$ in the exponential.

Write $\Delta_{\rm ph}=\partial_{x_{\rm ph}}^2+\partial_{Y_{\rm ph}}^2$ for the physical planar Laplacian and set $M_\pm=\partial_{Y_{\rm ph}}\pm i\partial_{x_{\rm ph}}$. Use $[A,B]=AB-BA$. The following differential identities with total phase removed
\[
 M_+M_-=\Delta_{\rm ph},\ [\Delta_{\rm ph}-\beta,M_-]=0,\ \mathscr B=-J(\Delta_{\rm ph}-\beta)
\]
persist under simultaneous translation. From $x_{{\rm ph},s}=Y_{{\rm ph},z},\ Y_{{\rm ph},s}=-x_{{\rm ph},z}$ we get $-\partial_s\pm(-i\partial_z)=(x_{{\rm ph},z}\mp i Y_{{\rm ph},z})M_\mp$ before phase removal. Divide by $G_1$, remove the phase and take the top trace of the same bulk solution to obtain
\[
 K+D'=(B/\ell)\operatorname{Tr} M_-\mathcal P,\ K-D'=(A/\ell)\operatorname{Tr} M_+\mathcal P .
\]
Explicitly the resulting expressions are
\[
 M_\pm=(x_{{\rm ph},z}\pm iY_{{\rm ph},z})^{-1}(-\partial_s\mp G_1 D').
\]
At the top $x_{{\rm ph},z}+iY_{{\rm ph},z}=G_1 A/\ell$ and $x_{{\rm ph},z}-iY_{{\rm ph},z}=G_1 B/\ell$. Put $A_\pm=x_{{\rm ph},z}\pm i Y_{{\rm ph},z}$ and $L_\pm=-\partial_s\mp G_1D'$. The total phase $e^{i(\mu z+\phi)}$ is independent of $s$ and removing it replaces $-i\partial_z$ by $G_1D'= -iG_1\partial_y+G_1(\Theta+g_1+\nu/\ell)$. Thus for any multiplier $b_2$,
\[
 [L_\pm,b_2]=-\partial_s b_2\pm iG_1\partial_y b_2,\ [\partial_s,G_1D']=0 .
\]
Zeroth-order terms cancel. Conformality gives $\partial_s A_\mp=\pm iG_1\partial_yA_\mp$, hence $[L_\pm,A_\mp^{-1}]=0$, also after translation. Reversing the factors preserves the ordered square $(G_1D')^2$ including the derivative of $G_1$. Thus
\[
 M_+M_-=M_-M_+=J^{-1}\big(\partial_s^2-(G_1D')^2\big).
\]
From $\mathscr B w=0$ obtain $(M_+M_--\beta)w=0$, then commute $M_-$ and multiply back by $-J$ to get $\mathscr B M_-w=0$. This does not assume $[\mathscr B,M_-]=0$. In general $M_-\mathcal P f$ violates the bottom condition, so composition of the trace formulas requires a correction.

For smooth $f$ horizontal difference quotients and the inverse give $\partial_y^j w\in H^2$ at every fixed order since commutators involve at most two derivatives of lower differences. The equation recovers vertical derivatives. These higher norms are used only for regularity.

At infinite depth for fixed $R$ we have $w=\mathcal P f\in H^3$. Thus $M_-w\in H^2$ after phase removal solves the same bulk equation with trace $C_0(K+D')f$. By uniqueness and $M_+M_-=\Delta_{\rm ph}$,
\[
 \mathcal P C_0(K+D')f=M_-w,\ (K-D')C_0(K+D')f=(A/\ell)\operatorname{Tr}M_+M_-w
 =\beta (A/\ell) f .
\]
This proves the identity on smooth columns. Only the difference extends to $\mathcal D_R$.

Take $\chi_1\in C^\infty([0,\infty))$ equal to one on $[0,2b_0]$ and zero on $[3b_0,\infty)$, with $\|\partial_s^j\chi_1\|_\infty\le C_j b_0^{-j}$. Set
\[
 g_f=C_0(K+D')f,\ v_1=\mathcal P g_f-\chi_1 M_-w .
\]
Both terms have trace $g_f$. The second vanishes near a finite bottom, giving $v_1(0)=0$ and $(v_1)_s(H)=0$ with zero $H^{1/2}$ boundary error. At infinite depth $v_1\in H^2$. Since $\mathscr B M_-w=0$,
\[
 \mathscr Bv_1=(\chi_1''+2\chi_1'\partial_s)M_-w .
\]
On $I=(2b_0,3b_0)$ the first-order coefficients of $M_-$ and their first derivatives are bounded. The zeroth-order ones and derivatives are $O(R)$. By the decay estimate,
\[
 \|\mathscr Bv_1\|\le C(1+R)\|w\|_{H^2(\mathbb T\times I)}
 \le C e^{-c'R}\|f\|_{\mathcal D_R}.
\]
At the top $\operatorname{Tr} M_+(\chi_1 M_-w)=\beta f$ and both the tangential derivative and value of $v_1$ vanish. Thus
\[
 (K-D')g_f-\beta(A/\ell) f
   =(A/\ell)\operatorname{Tr}M_+ v_1=-G_1^{-1}(v_1)_s(0).
\]
The trace constant is independent of depth. Indeed $3b_0<H$ and the commutator uses in $I$ at most two derivatives of $w$. Integrate from $H$ or along $s_n\to\infty$ with $\|(v_1)_s(s_n)\|\to0$. By \eqref{eq:normal-inverse},
\[
 \|(v_1)_s(0)\|^2
 \le 2\|(v_1)_s\|\,\|(v_1)_{ss}\|
 \le C R^{-1}\|\mathscr Bv_1\|^2 .
\]
Multiply by $G_1^{-1}$ and apply the commutator bound. Extend the difference by density.
\end{proof}

\subsection{Exponential accuracy of the differential expansion}
The factorization retains every intermediate Fourier mode. We subtract on smooth columns before restricting the two free indices. To preserve product order write
\[
 \mathsf X=(K-D')C_0/R,\ L_1=2D'C_0/R=N-T+2G C_0/R .
\]
Multiply on the right by $C_0/R^2$ and use $TN=\beta A/(R^2 B)$ to get
\[
 \mathsf X(\mathsf X+L_1)=TN+\mathcal R,\ \mathcal R=R^{-2}\big[(K-D')C_0(K+D')-\beta A/\ell\big]C_0 .
\]
The fixed derivative bounds make $C_0$ a bounded multiplier on $\mathcal D_R$ by the product rule and $2\|Df\|\le\|f\|+\|D^2f\|$. Lemma~\ref{lem:normal-factor} therefore gives $\|\mathcal R\|_{\mathcal D_R\to L^2}\le Ce^{-cR}$ for the difference. Write $e_j=e^{ijy}$ for actual modes and take $m_0=\lfloor\eta R\rfloor$. Then
\[
 \sup_{|j|\le m_0}\|\mathcal R e_j\|_2
 \le C(1+m_0^2/R)e^{-cR}\le C'e^{-cR/2}.
\]
This allows the initial $O(R)$ loss by decreasing the exponential rate. With formal variable $v$ approximate $\mathsf X$ by $W(v)=\sum_{n\ge0}v^nW_n$, solving successively
\begin{equation}\label{eq:normal-series}
 W(v)\big(W(v)+N-T+2vG C_0\big)=TN,\ W_0=T,\ W_nN+T W_n=-2W_{n-1}G C_0-\sum_{j=1}^{n-1}W_jW_{n-j}.
\end{equation}
Here $W_n$ has order at most $n$. Indeed write the right side as $H_n=\sum_{l=0}^n h_lD^l$ and put $W_n=\sum_{l=0}^n w_lD^l$. The coefficient equation at order $l$ is
\[
 s_0 w_l=h_l-\sum_{j=l+1}^n \binom{j}{l}\,w_j (D^{j-l}N),\ l=n,n-1,\ldots,0 .
\]
Lower terms give $H_n$ of order at most $n$ by addition of derivative orders. Starting at $s_0 w_n=h_n$, descend uniquely wherever $s_0=N+T\ne0$. Compare formal coefficients on smooth periodic functions. For fixed $n$ we have a bounded map $W_n:H^{t+n}(\mathbb T)\to H^t(\mathbb T)$ for $t\ge0$. Substitute $v=R^{-1}$ only into finite sums. For $n>2$ we do not use a global bound $W_n:\mathcal D_R\to L^2$.

On a local analytic disk take a positive circle $\Gamma$ enclosing the range of $N$ with $-T$ outside. For a differential operator $H_1$ define
\[
 \mathscr S H_1=\frac1{2\pi i}\oint_\Gamma
        (\eta+T)^{-1} H_1(\eta-N)^{-1}\,\dd\eta .
\]
Both resolvents are multipliers and $H_1$ differentiates the right one as well. Left multiplication by $T$ and right multiplication by $N$ give in sum $H_1(\eta-N)^{-1}-(\eta+T)^{-1}H_1$. Thus $(\mathscr S H_1)N+T(\mathscr S H_1)=H_1$. Uniqueness in \eqref{eq:normal-series} identifies the local solutions.

\begin{lemma}\label{lem:shrink}
Fix total order $n\ge1$. About $y_0$ take a disk of radius $r_0$ with coefficients holomorphic on a larger disk. Let $s_c=|s_0(y_0)|>0$ and suppose $T,N$ vary by at most $s_c/10$ from their central values. Conjugate simultaneously by $P\mapsto P^{[k]}=e^{-iky}Pe^{iky}$, replacing $D$ by $D+k$. For $a=0,\dots,n$ denote by $\mathcal E_a$ the bounded holomorphic functions on the concentric open disk of radius $r_0(1-a/(2n))$ with supremum norm. Put
\[
 [P]_j=\max_{0\le a\le n-j}
 \|P^{[k]}:\mathcal E_a\longrightarrow\mathcal E_{a+j}\|\ (0\le j\le n),\ t=\|T\|_\infty/s_c,\ b=\frac{C\|C_0\|_\infty}{s_c}
 \big(1+|k|+n/r_0+\|g_1\|_\infty\big).
\]
Here $C$ is a sufficiently large absolute constant and $\Theta$ stays bounded. For $j_1+\cdots+j_l\le n$ and local analytic differential operators of orders at most $j_i$ respectively,
\[
 [P_1\cdots P_l]_{j_1+\cdots+j_l}\le\prod_{i=1}^l[P_i]_{j_i},
 \ [W_j]_j\le\frac{s_c}{8}[32b(1+t)]^j\ (1\le j\le n).
\]
\end{lemma}

\begin{proof}
Multipliers cost zero steps. For operators of order at most $j$ with $j\ge1$ the norms are finite by Cauchy estimates. Starting at any allowed $a$ apply the rightmost factor first and pass through disks $a+j_l,\ a+j_l+j_{l-1},\ldots,a+\sum j_i$. Each margin is used once. Since $P\mapsto P^{[k]}$ preserves order of multiplication, taking norms and maximizing over $a$ gives the first inequality. For $UN+TU=H_1$,
\[
 s_0(y_0)U=H_1-(T-T(y_0))U-U(N-N(y_0)),\ [U]_j\le\frac{5}{4s_c}[H_1]_j .
\]
The multiplier $N-N(y_0)$ acts on the input disk, already accounting for all derivatives taken by $U$. Only $s_c$ is needed even if $T$ vanishes.

Write $u_j=[W_j]_j/s_c$. From disk $a$ to disk $a+1$ apply Cauchy to $C_0 f$ at cost $2n/r_0$. Thus $[GC_0]_1\le b s_c$. By \eqref{eq:normal-series} we have $u_0\le t$ and
\[
 u_j\le 3b u_{j-1}+2\sum_{l=1}^{j-1}u_lu_{j-l}\ (1\le j\le n).
\]
Set $z=[32b(1+t)]^{-1}$ and $U_m=\sum_{j=1}^m u_j z^j$. The truncated convolution uses only $l,j-l\in[1,m-1]$ so induction from $U_0=0$ gives
\[
 U_m\le3bz(t+U_{m-1})+2U_{m-1}^2
 \le 3/32+2/64=1/8,\ [W_n]_n\le\frac{s_c}{8}\,[32b(1+t)]^n .
\]
Use $u_j z^j\le U_j$ for $j\le n$. The total $n$ and the disks stay fixed throughout, with no convergence assumption on the formal series.
\end{proof}
On the strip $N,-T$ are close to two separated constants, leaving a fixed analytic margin. For shifts $\varkappa$ with $|\Im\varkappa|\le\sigma+2\tau$ and actual indices $i,k$ there exists $\gamma>0$ such that
\begin{equation}\label{eq:normal-cost}
 |(W_n)_{ik}|\le C^{n+1}(1+|k|+n)^n e^{-4\gamma|i-k|}.
\end{equation}
Indeed take a fixed small radius $r_0$ throughout a wider strip. The oscillation bound holds uniformly with $s_c\asymp1,\ t\le C,\ b\le C(1+|k|+n)$. Apply the conjugated operator to one and shift the Fourier integral within the remaining margin, choosing $0<4\gamma<\tau$ small. For $n=0$ use $T$ directly. For $W_j W_{n-j}$ and $W_{n-1}G C_0$, also with a fixed number of bounded analytic multipliers on either side, use total order $n$ on the same disks.

We next estimate intermediate modes outside a finite interval without projecting the output.

\begin{lemma}\label{lem:matrix-localization}
For integer $m\ge1$ put $I_a=\{j\in\mathbb Z:|j|\le a\}$ and let $\Pi_a$ be its projection. Suppose on $i,j\in I_m$ that $\mathsf X\mathsf Z+\mathsf Z\mathsf Y=\mathcal E$, summing the intermediate indices over $\mathbb Z$. Set $a_0=\max_{i,j\in I_m}|\mathcal E_{ij}|$ and assume $|x_*+y_*|\ge b_*>0$. For $j\in I_m$ and every $i\in\mathbb Z$ require
\[
 |(\mathsf X-x_*\Id)_{ij}|+|(\mathsf Y-y_*\Id)_{ij}|
 \le\epsilon_0 e^{-4\gamma|i-j|}.
\]
For arbitrary $i,k,j\in\mathbb Z$ assume
\[
 |\mathsf X_{ik}|+|\mathsf Z_{ik}|
 \le C e^{-4\gamma|i-k|}L_k,\ L_k\le C e^{2\gamma\operatorname{dist}(k,I_m)},\ |(B_0)_{kj}|\le C e^{-4\gamma|k-j|}.
\]
If $\gamma>0$ and $2\epsilon_0\sum_{l\in\mathbb Z}e^{-3\gamma|l|}\le b_*/2$ then
\[
 \|\mathsf Z\Pi_{m/2}\|_{2\to2}
 +\|\mathsf Z B_0\Pi_{m/4}\|_{2\to2}
 \le C'(1+m)(a_0+e^{-\gamma m/2}),
\]
with constants depending only on $C,b_*,\gamma$.
\end{lemma}

\begin{proof}
Put $d_i=m-|i|$ for $i\in I_m$. For $i,j\in I_m$ and $k\notin I_m$ write $n=|k|-m\ge1$, so $|i-k|\ge d_i+n,\ |k-j|\ge d_j+n$. Absorbing the constants in $L_k$ and $C,\epsilon_0$ into $C_1$ gives
\[
 |\mathsf X_{ik}|+|\mathsf Z_{ik}|\le C_1 e^{2\gamma n-4\gamma|i-k|},\ |\mathsf Z_{kj}|+|\mathsf Y_{kj}|\le C_1 e^{-4\gamma|k-j|}.
\]
The second bound uses $j$ inside and $k\ne j$ so $\mathsf Y_{kj}$ has no constant diagonal term there. Each $n$ gives two possible $k$. Thus for integers $L\ge m$,
\[
 \sum_{|k|>L}\big(|\mathsf X_{ik}\mathsf Z_{kj}|+|\mathsf Z_{ik}\mathsf Y_{kj}|\big)
 \le \frac{2C_1^2e^{-6\gamma(L+1-m)}}{1-e^{-6\gamma}}\,
 e^{-4\gamma(d_i+d_j)} .
\]
This proves absolute convergence and bounds the discarded tail. With $L=m$ it gives $C'e^{-\gamma(d_i+d_j)}$. Write $U=\mathsf X-x_*\Id$ and $V_*=\mathsf Y-y_*\Id$. Subtract the exterior intermediate terms from $\mathcal E_{ij}$ to obtain $F_{ij}$. Then
\[
 (x_*+y_*)\mathsf Z_{ij}
 = F_{ij}-\sum_{k\in I_m}(U_{ik}\mathsf Z_{kj}+\mathsf Z_{ik}(V_*)_{kj}).
\]
Set $H_{ij}=a_0+e^{-\gamma(d_i+d_j)}$ and $M=\max_{I_m^2}|\mathsf Z_{ij}|/H_{ij}$. We have $|F_{ij}|\le C'H_{ij}$. Since $|d_i-d_k|\le|i-k|$,
\[
 \frac{H_{kj}}{H_{ij}}\le e^{\gamma|i-k|},\ \frac{H_{ik}}{H_{ij}}\le e^{\gamma|j-k|}.
\]
Divide by $H_{ij}$ and take the maximizing pair to obtain $b_*M\le C'+2\epsilon_0 M\sum_l e^{-3\gamma|l|}$. Absorption gives $|\mathsf Z_{ij}|\le C''H_{ij}$ independently of $a_0$.

If $|j|\le m/2$ then $d_j\ge m/2$, giving interior column norm at most $C\sqrt{2m+1}(a_0+e^{-\gamma m/2})$. Outside use $|i-j|\ge m/2$ and entry decay. Cauchy--Schwarz in the input columns proves the first assertion. For the second, on $|k|\le m/2$ apply the first with $\|B_0\|_{2\to2}\le C'$. For $|j|\le m/4$ we have
\[
 \sum_{|k|>m/2}\|\mathsf Z e_k\|_2\,|(B_0)_{kj}|
 \le C\sum_{|k-j|\ge m/4} e^{-2\gamma|k-j|}\le C'e^{-\gamma m/2}.
\]
Here $\operatorname{dist}(k,I_m)\le|k-j|$. Sum squares over input columns to conclude.
\end{proof}

\begin{lemma}\label{lem:normal-compare}
Put $f_*=\sqrt{(\nu/R)^2+\beta/R^2}$, $x_*=f_*-\nu/R$ and $y_*=f_*+\nu/R$. Fix small $\eta>0$, $m_0=\lfloor\eta R\rfloor$ and $W=\sum_{n=0}^{m_0}R^{-n}W_n$. Let $\Pi_a$ project onto actual frequencies $|j|\le a$. On each translated line $|\Im\varkappa|\le\sigma$,
\begin{equation}\label{eq:normal-long}
 \big\|a_s(K-D'-R W C_0^{-1})a_s\Pi_{m_0/4}\big\|_{L^2\to L^2}
 \le Ce^{-cR}.
\end{equation}
In particular this controls entries for actual $|i|,|j|\le m_0/4$. The algebraic argument needs only $2f_*=x_*+y_*\gtrsim1$, allowing $x_*=0$. The true factorization error uses $\beta\gtrsim R^2$. Sufficient conditions are \eqref{eq:normal-cost} and the associated product bounds, column norms for $\mathcal R$ on $|j|\le m_0$ of order $O(e^{-cR})$, and $T,N$ within $C\delta$ of $x_*,y_*$ on a slightly wider strip,
with $G-D,C_0,C_0^{-1},a_s$ bounded there and
\[
 |\mathsf X_{ij}|\le C(1+|j|/R)^2 e^{-4\gamma|i-j|},\ |(\mathsf X-x_*\Id)_{ij}|\le C(\delta+\eta+o(1)) e^{-4\gamma|i-j|}
                      \ (|j|\le m_0),
\]
for small $\delta,\eta$ and possibly reduced $\gamma$.
\end{lemma}

\begin{proof}
In the central range \eqref{eq:normal-K}, \eqref{eq:normal-shift} and \eqref{eq:normal-cost} imply these assumptions. Indeed $\mathsf X=T+R^{-1}((\nu/F-1)D-\Theta-g_1)C_0+ O_{\mathcal D_R\to L^2}(R^{-1})$ with error on mode $j$ of order $O(R^{-1}+j^2/R^2)$. Shift a fixed distance both ways to obtain the exponential. Put $\mathsf Y=W+L_1$. On $|j|\le m_0$ use \eqref{eq:normal-cost}
and $\sum_{1\le n\le m_0}[C(1+2m_0)/R]^n=O(\eta)$ to obtain
\[
 |(\mathsf Y-y_*\Id)_{ij}|\le
 C(\delta+\eta+R^{-1})e^{-4\gamma|i-j|}.
\]
For $\mathsf Z=\mathsf X-W$ subtract the full products on smooth columns, giving
\[
 \mathsf X\mathsf Z+\mathsf Z\mathsf Y=\mathcal E,\ \mathcal E=\mathcal R+TN-W(W+L_1).
\]
At fixed $R$ the operators $W$, $\mathsf X$ and $L_1$ preserve smooth functions. Expand associatively on each Fourier mode, retaining all intermediate indices. By \eqref{eq:normal-series} only orders $m_0<n\le2m_0$ occur in $TN-W(W+L_1)$. For $|j|\le m_0$ sum over all output rows in $\ell^2$ using \eqref{eq:normal-cost} to bound each column by
\[
 C\sum_{m_0<n\le2m_0} [C(1+3m_0)/R]^n\le C e^{-cR}
\]
absorbing the number of terms into $C^n$. By the column bound for $\mathcal R$ and Cauchy--Schwarz, $\|\mathcal E\Pi_{m_0}\|_{L^2\to L^2}\le C\sqrt{2m_0+1}\,e^{-cR}$, also from $\mathcal D_R$ to $L^2$. This needs the input projection.

In Lemma~\ref{lem:matrix-localization} restrict only the two free indices of the difference equation to $I_{m_0}$. Take $x_*+y_*=2f_*$ with common lower bound $b_*\le\inf 2f_*$ and $b_*>0$. By the entry bound on $\mathsf X$ and the bound on $\mathsf Y$ take $\epsilon_0=C_3(\delta+\eta+R^{-1})$. Put $S_\gamma=\sum_{l\in\mathbb Z}e^{-3\gamma|l|}$.

Choose $C_3(\delta+\eta)\le b_*/(8S_\gamma)$ and increase $P_0$ so $C_3/R\le b_*/(8S_\gamma)$. The constant $C_3$ uses only bounds at $\delta_{\max}$ and the fixed $\gamma$. For arbitrary input $k$ the growth condition follows from the entry bound on $\mathsf X$ and \eqref{eq:normal-cost} with
\[
 L_k=(1+|k|/R)^2+\sum_{n=0}^{m_0}[C(1+|k|+n)/R]^n .
\]
Write $l=\operatorname{dist}(k,I_{m_0})$. For $1\le n\le m_0$ use $|k|\le m_0+l$ and $\sup_{l\ge0}l e^{-2\gamma l/n}=n/(2e\gamma)$ to obtain
\[
 (1+|k|+n)e^{-2\gamma l/n}\le1+2m_0+n/(2e\gamma).
\]
Thus $e^{-2\gamma l}L_k\le C_\gamma+ C\sum_{n=1}^{m_0}[C_\gamma(1+2m_0)/R]^n$. Fix $\gamma$ then take $\eta$ small to obtain a common bound for all $k$. Hence for $i,j\in I_{m_0}$ in the localization lemma with $m=m_0$ and $d_i=m_0-|i|$,
\[
 \sum_{|k|>m_0}\big(
 |\mathsf X_{ik}\mathsf Z_{kj}|+
 |\mathsf Z_{ik}\mathsf Y_{kj}|\big)\le C e^{-\gamma(d_i+d_j)}.
\]
Take $B_0=C_0^{-1}a_s$, with entry decay from the margin $4\gamma$. The terms in $\mathsf Z B_0$ agree with the sums in the lemma since at fixed $R$ the partial sums of $B_0e_j$ converge in $H^{m_0+2}$, enough to apply $\mathsf X$ and all $W_n$ with $n\le m_0$. Since $a_0\le Ce^{-cR}$ and $m_0=\lfloor\eta R\rfloor$ both bounds are $O(e^{-c'R})$ after reducing $c'>0$ to absorb fixed powers.

Finally multiply on the left by $R a_s$ and use $R a_s\mathsf Z B_0=a_s(K-D'-R W C_0^{-1})a_s$ to obtain \eqref{eq:normal-long}. Only the inputs are restricted to $I_{m_0/4}$. All intermediate and output indices have been included.
\end{proof}
To recover the exponential weight at the critical image we keep the index difference in each entry.

\begin{lemma}\label{lem:weight}
Use relative $i,j$ with actual modes $\kappa_i=j_-+i,\ \kappa_j=j_-+j$. Suppose $|i|,|j|\le3p$ and $1\le k=i-j\le6p$. For $W^{[p]}=\sum_{n=0}^{p}R^{-n}W_n$ the estimate \eqref{eq:normal-recover} below holds with right side smaller than every fixed inverse power uniformly under Theorem~\ref{th:coupling} and in both indices.
\end{lemma}

\begin{proof}
Both $\kappa_i,\kappa_j$ have modulus below $4p$. Thus $e^{i\kappa_j y}$ belongs to the input window in \eqref{eq:normal-long}, which already includes $C_0^{-1}a_s$ on the right. Beyond order $p$ use the product bounds following \eqref{eq:normal-cost} with both multipliers on the same disks. Truncating from $m_0$ to $p$ costs per entry throughout the strip at most
\[
 CR\sum_{p<n\le m_0}[C(1+4p+n)/R]^n
       \le \exp(-p\log p+O(p)).
\]
The successive ratio is at most $eC(2+4p+m_0)/R$, below $1/2$ for small $\eta$. Put $\mathcal D=a_s(K-D'-R W^{[p]} C_0^{-1})a_s$. Each differential expression has periodic analytic coefficients and obeys \eqref{eq:normal-shift} since real translations commute with differentiation. The ratio of output and input factors is $e^{\mathrm i(\kappa_i-\kappa_j)\varkappa}=e^{\mathrm i k\varkappa}$,
becoming $e^{k\sigma}$ on shifting down by $\varkappa=-\mathrm i\sigma$ for positive differences. Hence
\[
 e^{k\Sigma}\mathcal D^0_{ij}=e^{k(\Sigma-\sigma)}\mathcal D^{-\mathrm i\sigma}_{ij}.
\]
Apply \eqref{eq:normal-long} at $\varkappa=-i\sigma$ with the truncation bound to obtain
\begin{equation}\label{eq:normal-recover}
 e^{k\Sigma}\left|\big[a_s(K-D'-R W^{[p]} C_0^{-1})a_s\big]_{ij}\right|
 \le e^{6p(\Sigma-\sigma)}
       \left(Ce^{-cR}+\exp(-p\log p+O(p))\right).
\end{equation}
The right side is at most $e^{6p K_0}(C e^{-cp^2}+\exp(-p\log p+O(p)))$, hence for each $A>0$ it is $o(p^{-A})$. Translation cancels the diverging part as $\ee\to0^+$ exactly through the factor involving $\sigma$.
\end{proof}

\subsection{Fourier coefficients near the critical line}

\begin{proposition}\label{prop:jump}
Under Theorem~\ref{th:coupling} for relative $|i|,|j|\le3p$ put $k=i-j$. For $k>0$ the quantity $e^{k\Sigma}E_{ij}/k$ differs from $9/100$ by at most $C k^{-4/5}$. For $k\le0$ we have $e^{\sigma|k|}|E_{ij}|\le C$. The constants are independent of $p,h,\ee$ and the input column in the box.
\end{proposition}
Cancellation at first order leaves a double pole determining the coefficient $9/100$. We choose different contours for higher orders.
Put $\mathcal U=\partial_y\log a_s$, with parentheses indicating when $D$ acts on a single function. By \eqref{eq:normal-series},
\[
 W_1=(\nu/F-1)\big(G C_0-C_0(DN)/s_0\big).
\]
Indeed $G C_0 N=N G C_0+C_0(DN)$, which we substitute into $W_1N+T W_1=-2T G C_0$. For back substitution use $a_s G a_s^{-2} G a_s=G^2+\mathcal U^2-\partial_y\mathcal U$ and
\[
 \tfrac12 D\big((N-T)/s_0\big)-2T(DN)/s_0^2=-D(TN)/s_0^2.
\]
Substitution of $W_1$ gives
\[
 D'+R T C_0^{-1}+W_1 C_0^{-1}
     = F/\ell +(\nu/F)G + 2T(DN)/s_0^2 .
\]
Using $2g_1=a_s^2\nu/F$ cancels the first derivatives and $(Dg_1)-2g_1(Da_s)/a_s$ equals $(a_s^2/2)D(\nu/F)$. Thus replacing $K$ by $D'+R W^{[p]}C_0^{-1}$ turns $E$ into
\[
 \mathscr V_1-\sum_{n=2}^p R^{1-n}a_s W_n C_0^{-1}a_s,\ \mathscr V_1=\mathcal U^2-\partial_y\mathcal U-g_1^2
                   -a_s^2 D(TN)/s_0^2 .
\]
Here $TN=\beta A/(R^2 B)=(F^2-\nu^2)/(R^2 B^2)$. Only these expressions require continuation toward the critical line.

Let $d=\min(1,\operatorname{dist}(y,y_e+2\pi\mathbb Z))$. By Theorem~\ref{th:physical-branch} in local coordinates $z_e=y-y_e$ we have $\log(\zeta_c/\zeta)=-i z_e$. For $\Im z_e>0$ we have $|\arg(-iz_e)|\le\pi/2$, leaving angular margin $\eta_0$. Take $c_2$ small so disks $|y'-y|\le c_2d$ near the endpoint lie inside the sector. Decrease $c_2$ to fit the common inverse disks elsewhere.

All contours lie strictly above the lower boundary. The multipliers are single-valued and periodic by continuation, including the positive real branch of the square root of $V/\ell$. Set $t=-iz_e$. By Theorem~\ref{th:physical-branch} the powers in the second column below are up to units analytic in $t^{4/5}$, bounded with their reciprocals on common disks. Derivative bounds are for each fixed $j\ge1$ with constants depending on $j$.
\begin{center}\small
\begin{tabular}{@{}llll@{}}
\hline
Factor & Power & Modulus bound & Derivative bound of order $j$\\ \hline
$F/R$ & $t^{2/5}$ & $Cd^{2/5}$ & $C_jd^{2/5-j}$\\
$\ell$ & $t^{1/5}$ & $Cd^{1/5}$ & $C_jd^{1/5-j}$\\
$a_s$ & $t^{-1/10}$ & $Cd^{-1/10}$ & $C_jd^{-1/10-j}$\\
$B^{-1}$ & $1$ & $C$ & $C_jd^{4/5-j}$\\ \hline
\end{tabular}
\end{center}
In the last row subtract the endpoint constant before applying Cauchy to the difference $O(d^{4/5})$. Write $a_s=t^{-1/10} A_e(t^{4/5})$. Likewise $TN=(F^2-\nu^2)/(R^2 B^2)$ is analytic in $t^{4/5}$ so $|D(TN)|\le Cd^{-1/5}$ without division by $F-\nu$. Combining with the regular disks gives
\[
 |s_0|\asymp d^{2/5},\ |C_0|\asymp d^{1/5},\ |a_s|\asymp d^{-1/10},\ |g_1|\le Cd^{-3/5}.
\]
For high derivatives use Lemma~\ref{lem:shrink} without summing the constants $C_j$.

\begin{lemma}\label{lem:period}
For $k\ge1$ we have $e^{k\Sigma}\widehat{\mathscr V_1}_k=c_* k+O(k^{1/5})$ with $c_*=9/100$. More generally let $b$ be analytic and periodic in $-\Sigma<\Im y\le0$ and on $y=x-i\Sigma+ia$ satisfy $|b(y)|\le M d^{-6/5}$ for $0<a\le a_*<1$. Then $e^{k\Sigma}|\widehat b_k|\le C M e^{ka}a^{-1/5}$ uniformly in $a,k$.
\end{lemma}

\begin{proof}
Near the closest image $\mathcal U=-1/(10z_e)+O(d^{-1/5})$, with derivative of the remainder $O(d^{-6/5})$ by Cauchy. Thus $\mathcal U^2-\partial_y\mathcal U$ has double pole coefficient $1/100-1/10=-9/100$ and $|g_1|^2+|a_s^2D(TN)/s_0^2|\le Cd^{-6/5}$. On the inner side of the critical line we obtain
\[
 \mathscr V_1=-\frac{9}{400\sin^2(z_e/2)}+O(d^{-6/5}).
\]
Since $-1/(4\sin^2(z_e/2))=\sum_{k\ge1}k e^{ikz_e}$, the leading positive coefficient is $c_*k e^{-k\Sigma}$ with $c_*=9/100$. For general $b$ choose $0<a_*<1$ small with $a_*<\Sigma$, so the endpoint and regular disks cover distances up to $a_*$ from the boundary. For $0<a\le a_*$ periodicity cancels the vertical sides exactly and
\[
 e^{k\Sigma}|\widehat b_k|
 \le \frac{e^{ka}}{2\pi}
       \int_{-\pi}^{\pi} |b(x-i\Sigma+ia)|\,\dd x .
\]
On this line $d=\min(1,\sqrt{x^2+a^2})$, so
\[
 \int_{-\pi}^{\pi}d^{-6/5}\,\dd x
 \le 2\pi+2a^{-1/5}\int_0^\infty (1+t^2)^{-3/5}\,\dd t\le C a^{-1/5}.
\]
Apply this to $\mathscr V_1$ minus its explicit double pole with $a=a_*/(1+k)$ to obtain error $O((1+k)^{1/5})$.
\end{proof}

\begin{lemma}\label{lem:higher}
In the box of Proposition~\ref{prop:jump} for $k=i-j>0$,
\[
 \sum_{n=2}^p e^{k\Sigma}
 \left|\big[R^{1-n}a_s W_n C_0^{-1}a_s\big]_{ij}\right|\le C k^{1/5},
\]
with absolute values taken separately at each order.
\end{lemma}

\begin{proof}

In the disk about $y$ of radius $c_2d$ put $P=F/(RB)$ and $Q=\nu/(RB)$, so $N=Q+P$ and $-T=Q-P$. Let $\nu_\theta=\sqrt\theta$. Since $\nu/R\asymp\nu_\theta$, bounds on the analytic units and their derivatives give
\[
 |P|\asymp d^{2/5},\ |\partial_yP|\le Cd^{-3/5},\ |Q|\le C\nu_\theta,\ |\partial_yQ|\le C\nu_\theta d^{-1/5},\ |T|+|N|\le C(d^{2/5}+\nu_\theta),\
 |g_1|\le C\nu_\theta d^{-3/5}.
\]
Here we use that $Q$ has derivative controlled through analyticity of $B^{-1}$ in $(-iz_e)^{4/5}$. Decrease $c_2$ so the oscillations of $N,T$ are bounded by $Cc_2(d^{2/5}+\nu_\theta d^{4/5})\le |s_0(y)|/10$ independently of $\nu_\theta/d^{2/5}$. With center $y$ and $s_c=|s_0(y)|$ take in the contour formula the circle centered at $N(y)$ of radius $s_c/2$. For $\eta$ on the circle and $y'$ in the disk,
\[
 |\eta-N(y')|\ge s_c/2-s_c/10,\ |\eta+T(y')|\ge s_c-s_c/2-s_c/10 .
\]
Both lower bounds are $2s_c/5$ even if $T$ vanishes. Use this fixed circle throughout the disk. In Lemma~\ref{lem:shrink} take total order $n$, $r_0=c_2d$ and actual input $\kappa_j=j_-+j$ with $|\kappa_j|\le4p$. Here $k=i-j$ denotes only the difference. For an operator $H$ write $b_{H,j}(y)=e^{-i\kappa_j y}H(e^{i\kappa_j y})$. Then the coefficient of $b_{H,j}$ at index $k$ is entry $(i,j)$.

The units have common upper and lower bounds and $|s_0|\asymp s_c$. From $a_s^2s_0/C_0=2\Phi^2/R$ and $|C_0|\asymp d^{1/5}$,
\[
 \|a_s\|_\infty^2\|C_0^{-1}\|_\infty\le C/s_c .
\]
This cancels $s_c$ in the bound for $[W_n]_n$. Put the right multiplier on the initial disk and the left on the smallest to obtain for $n\ge1$
\[
 \left|b_{R^{1-n}a_s W_n C_0^{-1}a_s,j}(y)\right|
 \le CR
 \left[\frac{C\|C_0\|_\infty(s_c+\|T\|_\infty)}
 {R s_c^2}\big(p+n/d+\|g_1\|_\infty\big)\right]^n .
\]
For order zero, $-R a_sW_0 C_0^{-1}a_s=-a_s^2(F-\nu)/\ell$ combines with $-a_s^2\nu/\ell$ in $-a_sD'a_s$ to give $-a_s^2 F/\ell=-\Phi^2$, already extracted after \eqref{eq:normal-body}.

For $2\le n\le p,\ 1\le k\le6p$ integrate term $n$ at distance $a_n=\min(a_*,n/(1+k))$ from the boundary. Since $1+k\le7p$ and $n/p\le1$ we have $d\ge a_n\ge c_3 n/p$ with $c_3=\min(a_*,1/7)$. On the disk of radius $c_2d$ one step costs a margin $c_2d/(2n)\ge c_2c_3/(2p)$, hence $n/d\le Cp$ and $\|g_1\|_\infty\le Cp^{3/5}$.

Denote the bracket in the preceding local bound by $J_n$. From $\|C_0\|_\infty\le Cd^{1/5}$, $s_c+\|T\|_\infty\le C(d^{2/5}+\nu_\theta)$ and $s_c^2\gtrsim d^{4/5}$,
\[
 J_n\le \frac{C}{p}\big(d^{-1/5}+\nu_\theta d^{-3/5}\big).
\]
Throughout the integration lines $J_n\le C d^{-3/5}/p\le C'p^{-2/5}$, without lower bounds for $T$ or $N$. Reserving two factors and $R$ gives $RJ_n^2\le C(d^{-2/5}+\theta d^{-6/5})\le C'd^{-6/5}$. By Lemma~\ref{lem:period} and $ka_n\le n$ the weighted cost of order $n$ is at most
\[
 C e^n (C' p^{-2/5})^{n-2} a_n^{-1/5}
 \le C'' e^2 (C'e\,p^{-2/5})^{n-2}(1+k)^{1/5}.
\]
Increase $P_0$ so $C'e P_0^{-2/5}\le1/2$. The sum is then at most $2 C''e^2 (1+k)^{1/5}$.
\end{proof}

\begin{proof}[Proof of Proposition~\ref{prop:jump}]
The actual remainder equals $\mathscr V_1$ minus the differential sum from $2$ through $p$ and the difference $\mathcal D$ of Lemma~\ref{lem:weight}. For positive differences apply Lemmas~\ref{lem:period} and \ref{lem:higher} and estimate \eqref{eq:normal-recover}. For $|i|,|j|\le3p$ and $k=i-j$ on the real axis we get
\[
 e^{k\Sigma}E_{ij}=c_*k+O(k^{1/5})\ (k>0),\ |E_{ij}|\le C e^{-\sigma |k|}\ (k\le0).
\]
For the second estimate use $\varkappa=i\sigma$ directly on the true operator. By \eqref{eq:normal-K} and \eqref{eq:normal-shift} we have $e^{\sigma|k|}|E_{ij}|\le C(1+|j_-+j|^2/R)\le C$.
\end{proof}

\subsection{Elimination on the full lattice}
Prescribe the components at $0,p$ and solve the remaining equations. The column on a finite interval generally differs from the projection of the full solution. Pairing two columns expresses the discrepancy in terms of two tails.

\begin{lemma}\label{lem:column}
Under Theorem~\ref{th:coupling} every compression on a Fourier subset excluding $0,p$ has real-axis inverse from $L^2$ to $\mathcal D_R$ of norm $O(1/p)$. On relative indices $|j|\le3p$ denote the two-mode Schur complement by $S^{\rm fin}$. Then
\[
 |S_{21}-S^{\rm fin}_{21}|\le Cp^{-1}e^{-(5p+2)(\sigma+\tau)}.
\]
\end{lemma}

\begin{proof}
The first assertion follows from Proposition~\ref{prop:compress} at $\varkappa=0$. Write $\mathcal A=-\diag(\Delta_j)+E$. Let $P_I$ project onto $I=\{|j|\le3p\}$ and $P_*$ onto $0,p$, and set $Q=1-P_*$ and $Q_I=P_I-P_*$. Index $e_j=e^{i\kappa_j y}$ relatively. For $t=\sigma+\tau$ solve on $|\Im\varkappa|\le t$ and a neighborhood
\[
 f^\varkappa=e_0-(Q\mathcal A^\varkappa Q)^{-1}QE^\varkappa e_0,\ g^\varkappa=e_p-(Q_I\mathcal A^\varkappa Q_I)^{-1}Q_IE^\varkappa e_p ,
\]
on the corresponding ranges, extending the finite column by zero. Since $1+|j_-|^2/R$ and $1+|j_-+p|^2/R$ are bounded, Proposition~\ref{prop:compress} gives
\[
 \|f^\varkappa-e_0\|_{\mathcal D_R}+\|g^\varkappa-e_p\|_{\mathcal D_R}\le C/p,
 \ \|E^\varkappa g^\varkappa\|_2\le C .
\]
Both columns are holomorphic in $\varkappa$. Set $f=f^0,\ g=g^0$ and write $f_I$ for the finite column on the real axis with retained part $(1,0)$. For real shifts covariance and uniqueness give
\[
 f_j^\varkappa=e^{ij\varkappa}f_j,\ (E^\varkappa g^\varkappa)_j=e^{i(j-p)\varkappa}(Eg)_j .
\]
The inputs $0,p$ cancel the common offset $j_-$ in the differences. For fixed $j$ the identities extend to the strip. Use $\varkappa=-it$ for the positive tail and $\varkappa=it$ for the negative. Outside the interval $|j|\ge3p+1,\ |j-p|\ge2p+1$, hence summing squares twice gives
\[
 \|(1-P_I)f\|_2\le Cp^{-1}e^{-(3p+1)t},\ \|(1-P_I)Eg\|_2\le Ce^{-(2p+1)t}.
\]
Pair now on the real axis only. Since $\mathcal A=U^*P(X)U$ the operator $\mathcal A$ is symmetric on $H^2$ containing $f,f_I,g$. In order $0,p$ we have $S_{21}=\langle e_p,\mathcal A f\rangle$ and $S^{\rm fin}_{21}=\langle e_p,\mathcal A f_I\rangle$. As $\mathcal A f,\ P_I\mathcal A f_I,\ P_I\mathcal A g$ lie in the retained space
and $P_*g=e_p,\ P_*(f-f_I)=0$, we obtain
\[
 S_{21}-S^{\rm fin}_{21}
 =\langle g,\mathcal A(f-f_I)\rangle
   =\langle\mathcal A g,f-f_I\rangle =\langle(1-P_I)Eg,(1-P_I)f\rangle .
\]
Here $g,f_I$ are supported in the interval and the diagonal preserves support. The complementary equation for $(\mathcal A g)_j=0$ holds only for $j\in I\setminus\{0,p\}$. Outside, its residual is $(Eg)_j$. Cauchy--Schwarz proves the estimate. On restoring weights,
\[
 p\Sigma-(5p+2)(\sigma+\tau)
 =p(\Sigma-\sigma)-4p\sigma-2\sigma-(5p+2)\tau\le -p(4\sigma-K_0),
\]
hence
\[
 e^{p\Sigma}|S_{21}-S^{\rm fin}_{21}|
 \le Cp^{-1}e^{-p(4\sigma-K_0)}\le C e^{-p(2\sigma-K_0)} .
\]
Our choices give $2\sigma-K_0\ge1$. We used symmetry only on the real axis and translation on specific columns, without bounding the full inverse on $\Im y=-\Sigma$.
\end{proof}

\begin{lemma}\label{lem:last-row}
Let $D_0$ be strictly lower triangular of size $p$ with $0\le (D_0)_{ij}\le c/p$ and $0<c<1$. Consider the block matrices
\[
 D_{\rm app}=\begin{pmatrix} D_0&0\\ D_1&0\end{pmatrix},
 \ \|D_1\|_\infty\le C,\ \|D_{\rm act}-D_{\rm app}\|_\infty\le C p^{-4/5}.
\]
Use the maximum absolute row sum. If $\|h\|_\infty\le C$ and $|h_i-c|\le C i^{-4/5}$ for $1\le i\le p$, then for large $p$ the system $v=h+D_{\rm act}v$ has a unique solution with
\[
 \left|v_p-\big[(I-D_0)^{-1}c\mathbf1\big]_p\right|\le C' p^{-4/5},
\]
uniformly in the exterior dimension, with constants depending only on $C,c$.
\end{lemma}

\begin{proof}
Let $L=(I-D_0)^{-1}$. Since $\|D_0\|_\infty\le c$ we have $\|L\|_\infty\le(1-c)^{-1}$. Block inversion yields $(I-D_{\rm app})^{-1}=\left(\begin{smallmatrix}L&0\\D_1L&I\end{smallmatrix}\right)$ with norm at most $(1+C)/(1-c)$. Set $\delta_p=\|D_{\rm act}-D_{\rm app}\|_\infty$. When $2(1+C)\delta_p\le1-c$ the triangle inequality for any $v$ gives
\[
 (1-c)\|v\|_\infty\le2(1+C)\|(I-D_{\rm act})v\|_\infty .
\]
In finite dimension this gives invertibility. For the solution $v$ the norm of $v-(I-D_{\rm app})^{-1}h=(I-D_{\rm app})^{-1}(D_{\rm act}-D_{\rm app})v$ is $O(p^{-4/5})$. For the interior source error, if $z=g+D_0z$ then $|z_i|\le |g_i|+(c/p)\sum_j|z_j|$. Sum first over all rows and substitute back to get
\[
 \sum_j |z_j|\le \frac{\sum_j|g_j|}{1-c},\ |z_i|\le |g_i|+\frac{c}{p(1-c)}\sum_{j=1}^p|g_j|.
\]
Thus only the mean absolute error and final component are needed. We use $\sum_{j=1}^p j^{-4/5}\le5p^{1/5}$ by integral comparison.

Take $g_i=h_i-c$, $z=Lg$ and apply this to row $p$. Adding the inverse perturbation proves the bound even with order-one errors in early rows.
\end{proof}

\subsection{The last row of the finite system}
We now need only directional entry bounds, allowing an unbounded difference between $\Sigma$ and $\sigma$.

\begin{proposition}\label{prop:finite}
Fix $0<c_*<1$ and $C\ge1$. There exist $P,M$ depending only on $c_*,C$ such that for every integer $p\ge P$ and $\Sigma\ge\sigma\ge2$ the following holds. Set $I=\{-3p,\ldots,3p\}$ and $k=i-j$ for $i,j\in I$. Suppose the complex matrix $E$ and the numbers $\Delta_j$ satisfy
\[
\begin{aligned}
 &|\Delta_j-j(p-j)|\le C\ (j\in I\setminus\{0,p\}),\\
 &|e^{k\Sigma}E_{ij}-c_* k|\le Ck^{1/5}\ (k>0),\ |E_{ij}|\le Ce^{-\sigma|k|}\ (k\le0).
\end{aligned}
\]
Then $f_0=1,\ f_p=0,\ \Delta_jf_j=(Ef)_j$ for $j\ne0,p$ on $I$ has a unique solution and
\[
 \left|\frac{e^{p\Sigma}}p(Ef)_p-v_p^0\right|\le M p^{-4/5},
 \ c_*\le v_p^0\le c_*/(1-c_*),
\]
where $v_i^0$ is given recursively by $v_i^0=c_*+\sum_{1\le j<i}c_*(i-j)v_j^0/[i(p-j)]$ for $1\le i\le p$. Symmetry of $E$ is unnecessary.
\end{proposition}

\begin{proof}
Take $p\ge2C+2$. Since $|j(p-j)|\ge p-1$ we have $|\Delta_j|\ge\max(p/2,|j(p-j)|/2)$ for $j\ne0,p$. Set
\[
 m_i=\min(p,\max(0,i)),\ a_i=\max(1,m_i),\ w_i=e^{m_i\Sigma}/a_i,\ v_i=w_i(Ef)_i,\ h_i=w_i E_{i0}.
\]
Set columns $0,p$ to zero and otherwise define $\mathcal T_{ij}=w_i E_{ij}/(w_j\Delta_j)$. Substitution gives $v=h+\mathcal T v$. Conversely from a fixed point set $f_0=1,f_p=0$ and otherwise $f_j=v_j/(w_j\Delta_j)$. Every row including $0,p$ satisfies $w_i(Ef)_i=h_i+(\mathcal T v)_i=v_i$. This proves equivalence with $v_p=e^{p\Sigma}(Ef)_p/p$.

For $k>0$ we have $e^{k\Sigma}|E_{ij}|\le2Ck$. Thus $\|h\|_\infty\le2C$ and $|h_i-c_*|\le Ci^{-4/5}$ for $1\le i\le p$. For $i\le0$ use the nonpositive difference bound and for $i>p$ use $(i/p)e^{-(i-p)\Sigma}\le1$.

For $1\le j<i\le p$ write $k=i-j$, $d=j(p-j)$ and $U=e^{k\Sigma}E_{ij}$. Then $1\le k\le d$ and $pk\le i(p-j)$. Exact subtraction gives
\[
 \mathcal T_{ij}-\frac{c_* k}{i(p-j)}
 =\frac{j}{i\Delta_j}
     \left[U-c_*k-\frac{c_* k}{d}(\Delta_j-d)\right].
\]
The bracket has modulus at most $2Ck^{1/5}$ and the prefactor at most $2/(pk)$. Thus set
\[
 \mathcal T^0_{ij}=c_*\frac{i-j}{i(p-j)},\ 0\le\mathcal T^0_{ij}\le c_*/p,\ |\mathcal T_{ij}-\mathcal T^0_{ij}|\le\frac{4C}p(i-j)^{-4/5}.
\]
Set $\mathcal T^0$ zero elsewhere in the interior. The power sum bound in Lemma~\ref{lem:last-row} gives row errors at most $20Cp^{-4/5}$.

For $1\le j<p<i$ write $r=i-p$. Then
\[
 |\mathcal T_{ij}|\le
 \frac{4C}p \frac{i-j}{p-j}e^{-r\Sigma}
 \le\frac{4C}p(1+r)e^{-r\Sigma}\le\frac{4C}p.
\]
Keep this entire block as $D_{\rm out}$, padding the exterior rows $i\le0$ with zeros. Its maximum absolute row sum is at most $4C$.

Let $K(l)=e^{-|l|}$ and $S_1=\sum_{l\in\mathbb Z}K(l)$. Outside these two regions,
\[
 |\mathcal T_{ij}|\le\frac{4C}p\big(K(i-j)+K(-j)\big).
\]
Zero columns are immediate. If $i\le j$ then $w_i\le w_j$ since $a_j/a_i\le 1+m_j-m_i \le e^{(m_j-m_i)\Sigma}$. Use the nonpositive difference and denominator bounds. For $j<i$ only $j<0$ or $j>p$ remain. Put
\[
 b=(i-j)-(m_i-m_j)\ge0 .
\]
If $j<0$ and $i\le0$, or if $j>p$, then $b=i-j$ and $a_i=a_j$. For $j<0<i$ we have $b=i-m_i+|j|\ge|j|$ and $a_j=1$. In either case $(a_j/a_i)(i-j)\le1+b$. Thus
\[
 |\mathcal T_{ij}|\le \frac{4C}p(1+b)e^{-b\Sigma}
 \le \frac{4C}p e^{-b}.
\]
Summation for fixed $i$ over $j$ gives $8CS_1/p$.
Order $1,\ldots,p$ first, then the other $5p+1$ rows. Let $L_C=20C+8CS_1$. In the row sum norm,
\[
 \mathcal T_{\rm app}=
 \begin{pmatrix}\mathcal T^0&0\\D_{\rm out}&0\end{pmatrix},\ \|\mathcal T-\mathcal T_{\rm app}\|_\infty\le L_C p^{-4/5}.
\]
Take $P$ so for $p\ge P$ we have $2(1+4C)L_Cp^{-4/5}\le 1-c_*$. By Lemma~\ref{lem:last-row} the solution is unique with $\|v\|_\infty\le 4C(1+4C)/(1-c_*)$. Let $\Pi$ restrict to interior rows and set $z=\Pi v-v^0$. Then $z=\mathcal T^0z+g$, where
\[
 g=\Pi h-c_*\mathbf1+\Pi(\mathcal T-\mathcal T_{\rm app})v,\ |g_i|\le G(i^{-4/5}+p^{-4/5}),\ G=C+\frac{4CL_C(1+4C)}{1-c_*}.
\]
Hence $\sum_i|g_i|\le6Gp^{1/5}$ and $|g_p|\le2Gp^{-4/5}$. The row average estimate of Lemma~\ref{lem:last-row} gives $M=2G+6c_*G/(1-c_*)$. Finally $\mathcal T^0$ is nonnegative and strictly lower triangular, so the finite Neumann sum bounds $v^0$ on both sides.
\end{proof}

\begin{proof}[Proof of Theorem~\ref{th:coupling}]
The two bounds in Proposition~\ref{prop:jump} and the denominator estimate in Proposition~\ref{prop:compress} give the assumptions of Proposition~\ref{prop:finite} with $c_*=9/100$. On the real axis $f_I$ has retained components $(1,0)$. Since $\mathcal A=-\diag(\Delta_j)+E$ its other rows solve precisely the finite system. Thus $f_I$ on $I$ is the unique solution of Proposition~\ref{prop:finite}. We keep $f_I$ distinct from $P_I f$.

Since $(f_I)_p=0$, $S_{21}^{\rm fin}=(Ef_I)_p$ with $f_I$ extended by zero.
With constants $C_f,C_g$ in the two tails of Lemma~\ref{lem:column} the real-axis pairing bounds the normalized error by
\[
 \frac{e^{p\Sigma}}p |S_{21}-S_{21}^{\rm fin}|
 \le\frac{C_f C_g}{p^2} e^{p\Sigma-(5p+2)(\sigma+\tau)}
 \le\frac{C_f C_g}{p^2}e^{-p(4\sigma-K_0)} .
\]
This uses $\Sigma-\sigma\le K_0$ and $\sigma,\tau\ge0$. By $2\sigma-K_0\ge1$ it is at most $C_f C_g p^{-4/5}$. Hence
\[
 \left|\frac{e^{p\Sigma}}p S_{21}-v_p^0\right|\le(M+C_f C_g)p^{-4/5}.
\]
All constants precede the choice of $p,h,\ee,X,r,\upsilon$. Increase $P_0$ so the error is at most $9/200$. Since $v_p^0\ge9/100$ we obtain \eqref{eq:coupling}. Complementary invertibility follows from Proposition~\ref{prop:compress}.
\end{proof}

\begin{proposition}
Under the hypotheses of Theorem~\ref{th:coupling}, for each integer $p\ge P_0$ at $\omega=X$,
\[
 \sup_{\substack{h_*\le h\le\infty,\ 0<\ee<\ee_*\\
                  0\le X/p^2\le\chi_*,\ |r|,|\upsilon|\le M_0}}
 \left|\frac{e^{p\Sigma}}p S_{21}-\frac{\sin(\pi/10)}{\pi}\right|
 \le C p^{-4/5}.
\]
Here $\Sigma$ varies with the actual wave and radial parameter.
\end{proposition}

\begin{proof}
In the triangular kernel $\mathcal T^0$ and the constant source replace $c_*$ by a variable $c$ and denote the solution by $v^0(c)$. The recurrence extends $L_i=i v_i^0(c)/c$ polynomially to $c=0$ by
\[
 L_0=0,\ L_i=i+c\sum_{j=1}^{i-1}\frac{(i-j)L_j}{j(p-j)} .
\]
Hence $L_1=1$ and $L_p$ has degree at most $p-1$ with constant term $p$. Second differences give
\[
 i(p-i)(L_{i+1}-2L_i+L_{i-1})=cL_i,\ 1\le i<p .
\]
On the grid with zero endpoints the vectors $i(p-i)i^m$, $0\le m\le p-2$ form a basis by polynomial interpolation after division by $i(p-i)$. In degree order the operator on the left is triangular with diagonal $-(m+1)(m+2)$. An eigenvector has nonzero first interior entry by the recurrence. Normalize it to one. Each eigenvalue is then a root of $L_p$. These $p-1$ distinct roots give
\[
 v_p^0=c_*\prod_{j=1}^{p-1}
       \left(1+\frac{c_*}{j(j+1)}\right)
       =\frac{\sin(\pi/10)}{\pi}+O(1/p).
\]
Indeed $j(j+1)+c_*=(j+1/10)(j+9/10)$. By the gamma recurrence, ratio asymptotics and reflection formula the infinite product times $c_*$ equals $c_*/(\Gamma(11/10)\Gamma(19/10))=\sin(\pi/10)/\pi$ and the logarithm of the omitted tail is $O(1/p)$. Substitute in the last-row estimate for $S_{21}$.
\end{proof}
Replacing $\mathfrak S(q,\ee^2,\theta)$ by $\mathfrak S(q,0,\theta)$ would introduce an $O(p\ee^2)$ error in the exponent, which need not be small at fixed positive amplitude.

\section{Proofs of the main theorems}\label{sec:synthesis}

\begin{proof}[Proof of Theorem~\ref{th:main}]
Fix $h_*>0$. By symmetry take $X\ge0$. Choose the common regions for real parameters before the amplitude threshold, then let $p$ grow without bound. For $q=e^{-2h}$ the two closed depth ranges meet at $q=4/5$. Their strict margins extend to open neighborhoods, where Lemma~\ref{lem:match} identifies the inverse and critical image.

By Lemma~\ref{lem:wave} the constants in Theorem~\ref{th:resolvent} are uniform in depth. Indeed the bulk projection is contractive and the lower estimate for $T_j\tanh(HT_j)$ is needed only for large $T_j$, requiring a lower bound on $H$ alone. The coordinate bounds and shift constraints are uniform. Corollary~\ref{cor:plane} identifies $\sigma(\mathcal L)$ with the real fiber union, purely continuous and containing the imaginary axis. Theorem~\ref{th:resolvent} gives
\begin{equation}\label{eq:upper}
 |Y|\le C\sqrt{1+X+\alpha}\,(C\ee)^{c\sqrt{X+\alpha}},
 \ X+\alpha\ge N .
\end{equation}
Choose $N$ so Theorem~\ref{th:high} applies and this bound is at most $C\ee^4$. Section~\ref{sec:high} uses real $\mu$, avoiding uniform complex neighborhoods from Section~\ref{sec:two-mode} as $H\to\infty$. On $X+\alpha\le N+1$ Theorem~\ref{th:compact}, proved in Sections~\ref{sec:compact} and~\ref{sec:origin}, gives $|Y|\le C\ee^2$ after a further reduction of the amplitude threshold. Set $L=1+\log(1/\ee)$. Take $\ee$ small enough for $\log(1/(C\ee))\ge L/2$,
absorb polynomial factors and decrease the exponent constant on the compact set to get
\[
 |Y|\le C e^{-cL(1+\sqrt X)}.
\]
By Corollaries~\ref{cor:compact-index} and \ref{cor:index}, the pencil $P(X)$ in the fiber of each off-axis root is invertible with $\operatorname{ind}_-P(X)=p$. Thus the orders agree on overlaps. For fixed $X,\mu$ the form of $P(X)$ is nonincreasing in $\alpha$, so two distinct orders occur in increasing order of $\alpha$.

Fix $X$. If the supremum at one order or over all fibers is positive, \eqref{eq:upper} bounds the transverse wave numbers of a maximizing sequence. Compactness in $\mu$ and closedness of fiber roots give a positive limit root. Its negative index is locally constant, so the specified order also attains its supremum.

At high frequency increase $r$ in the feasible interval until the first zero of $F_p$, solving continuously for $\upsilon$ by Lemma~\ref{lem:tworeal}. The right endpoint has $F_p(X,M)<0$. In an ordinary interior neighborhood keep $A=X$ and increase the flat detuning. At a longitudinal endpoint or near the origin increase $\alpha$ and solve for the longitudinal parameter.

Theorem~\ref{th:compact} keeps these bounded-frequency paths inside the larger neighborhoods. The ordinary contour retains both roots, the slow circle stays separated from the fast roots and the complement remains invertible. On the positive slow segment $X\ne0$, so it avoids $\mu=\alpha=0$. Parametrize each path by $t$ and denote the signed square by $B(t)$, using $\rho^2 F_p(X,r(t))/p^2$ at high frequency. From $t_0$ proceed toward the negative endpoint $t_1$ and take $t_*=\min\{t\in[t_0,t_1]:B(t)\le0\}$.

Then $B(t_*)=0$ and every $0<y\le\sqrt{B(t_0)}$ occurs in $[t_0,t_*)$ by continuity. The pair is simple until the first zero. Along this segment $P(X):H^2\to L^2$ varies continuously with trivial kernel and $\langle v,P(X)v\rangle\ge c\|v'\|^2-C\|v\|^2$. A fixed local contour encloses the negative spectrum without zero. The projection has locally constant rank, hence constant rank on the positive segment.

Conjugation gives opposite growth and reflection gives $X\mapsto-X$. Each section is therefore a closed interval, possibly degenerate at this stage. With half-width $\mathcal H_h(X)$ we obtain \eqref{eq:main} and $\mathcal H_h$ is even. At order $2$ the local height and the order-two lower bound of Theorem~\ref{th:fixed-order} give
\[
 c\ee^2\le \sup_{X\in\R}\mathcal H_h(X)\le C\ee^2 .
\]
To prove the Lipschitz estimate, start with a positive growth rate $Y$ at high frequency. Put $R=p^2$ and $X'=X+\Delta\ge0$. Keep $\mu,\alpha$ fixed. For $|\Delta|\le c_1/R$,
\[
 r'-r=O(|\Delta|),\ \upsilon'-\upsilon=O(p|\Delta|).
\]
Indeed the definitions of $q=X/a$, $l=q/(2mF)$ and $\Phi$ in Lemma~\ref{lem:localize} give, at fixed $\alpha$, uniform bounds on $\partial_X\Phi^2$ and $\partial_X\av{q+l}$. Reserve unit margins beyond the common bounds on $|r|,|\upsilon|,|pY/\rho|$ before choosing the real intervals and frequency disk, then raise the lower limit on $p$. Since $p|\Delta|\le c_1/p$, choosing $c_1$ small keeps the new coordinates inside.

The same choice works at $\alpha=0$. Retain the lift of $\mu$ and the two integer modes. Write primes for quantities centered at $X'$. Then
\[
 \upsilon'=\upsilon-p\av{(q'+l')-(q+l)},\ \varpi'=\varpi-p\Delta/\rho .
\]
Although the phase and determinant may change, the original fiber roots in the new disk remain zeros by invertibility of the transformation and complement. Set $\eta=pY/\rho,\ \tau=-p\Delta/\rho$. At center $X'$ the conjugate roots give ${\mathfrak D}(\upsilon',\tau+i\eta)={\mathfrak D}(\upsilon',\tau-i\eta)=0$. By Corollary~\ref{cor:realinv} shifting their midpoint to zero changes the even part and odd divided difference
by $O(|\tau|)$. The second estimate uses ${\mathfrak D}''$ without a factor $1/\eta$. Hence
\[
 |\eta^2-F_p(X',r')|\le Cp|\Delta|,\ Y^2\le\frac{\rho^2}{p^2}\max\{0,F_p(X',r')\}+C|\Delta|/p
     \le\mathcal H_h(X')^2+C|\Delta|/p .
\]
For $|\Delta|>c_1/R$ use $Y^2\le C/R$. At bounded frequencies hold the free parameter fixed. Theorem~\ref{th:compact} gives $Y^2\le\mathcal H_h(X')^2+C|\Delta|$ by taking the positive part, using the global height bound beyond the common radius. Taking the supremum over starting heights and interchanging the points gives by evenness
\[
 |\mathcal H_h(X)^2-\mathcal H_h(X')^2|\le C|X-X'| .
\]
Thus the boundary is continuous and by \eqref{eq:upper} tends to zero at infinity, so the positive maximum is attained.

To insert Theorem~\ref{th:coupling} into \eqref{eq:real-height} first fix the bounds of Theorem~\ref{th:high} on $r,\upsilon$, namely $|r|\le M,\ |\upsilon|\le U_0$. In Theorem~\ref{th:coupling} take $M_0\ge\max(M,U_0)$. Choose an integer $P_0$ and put
\[
 p_0(X)=\max\{P_0,\lceil\sqrt{X/\chi_*}\rceil\}.
\]
Write $\chi=X/p^2$ and $w=\beta/p^4$. Then $X^2/\beta=\chi^2/w$ for $w>0$. For $p\ge p_0(X)$ the radial equation is
\[
 \av{\frac{(\chi^2/a^2+wJ_0)^{1/4}}{\sqrt m}}^{\,2}
       =\frac14+\frac r{p^2}.
\]
The left side increases strictly in $w$, equals $\kappa\chi$ at $w=0$ and is comparable to $\sqrt{\chi^2+w}$. Take $\chi_*$ small and then $P_0$ large. The entire box is feasible, $w$ stays between positive constants and $\theta=\chi^2/w$ lies in Theorem~\ref{th:physical-branch}. Increase $P_0$ once the box is fixed to apply Theorem~\ref{th:coupling} throughout. Here $\alpha=p^2\sqrt w\asymp p^2$, away from $\alpha=0$.

We check the two real Schur complements agree. Write $F_z=(X^2/a^2+\beta J_0)^{1/2}$ with $F$ as in Section~\ref{sec:normal}. Since $J_0=c/a$,
\[
 F_z=(\rho/a)F,\ g'=G_1=\ell\rho/a,\ (mg')^{-1/2}=a_s,\ l=G_1g_1=\frac{\nu}{2mF}=\frac{X/a}{2mF_z}.
\]
At $\varpi=0$ the phases, both multipliers, change of measure and retained order in \eqref{eq:phase-conjugation} and \eqref{eq:normal-body} agree. Even at the flat wave $a_s^2=1/\tanh h$, so both multipliers matter.

By Theorem~\ref{th:high} choose a point where both diagonals vanish. Denote its critical distance by $\Sigma_*$ and its entry $21$ by $b_*$. By \eqref{eq:real-height} and \eqref{eq:coupling},
\begin{equation}\label{eq:all-orders}
 H_p(h,\ee,X)\ge H_p^{\rm box}(X)
   \ge\frac{\rho}{p}(1-C/p)|b_*| \ge\frac{9\rho}{200}(1-C/p)e^{-p\Sigma_*}
   \ge c\,\exp[-p(\log(1/\ee)+C)] .
\end{equation}
The last step uses the uniform bound on $\mathfrak S$ in Theorem~\ref{th:physical-branch} and $\inf\rho>0$. Here both $b_*$ and $\Sigma_*$ are evaluated at $\upsilon_0$. The sign persists at $\upsilon_c$ and the root occurs at $\upsilon(F_p)$, varying $\mu$ with $X,\alpha$ fixed.

Take $p=p_0(X)$. Since $p_0(X)\le C(1+\sqrt X)$ this gives the lower bound in \eqref{eq:two-sided}. Let $P_{\rm c}$ bound the orders on $X+\alpha\le N+1$. For $p>P_{\rm c}$ use $p\asymp\sqrt{X+\alpha}$ and \eqref{eq:upper} to get $H_p\le C p e^{-c p L}$. Increasing $C_1$ ensures all $p>C_1(1+\sqrt X)$ give heights strictly below the lower bound in \eqref{eq:all-orders} at $p_0(X)$.

This bounds every maximizing order including ties. For fixed $h_*$ we chose the real neighborhoods, compact cover and angular range in that order, so $\ee_*$ and $P_0$ are independent of $X,h,\ee$. Taking $C_2\ge\max(P_0,\chi_*^{-1/2}+1)$ gives $H_p(h,\ee,X)>0$ for every integer $p\ge C_2(1+\sqrt{|X|})$.
For fixed $h,\ee$ the positive continuous function $\mathcal H_h$ is bounded away from zero on compact intervals. The global Lipschitz bound on its square therefore gives local Lipschitz continuity. The map
\[
 \R\times[-1,1]\longrightarrow\sigma(\mathcal L),\ (X,t)\longmapsto iX+t\mathcal H_h(X)
\]
is a continuous bijection with continuous inverse $Y+iX\mapsto(X,Y/\mathcal H_h(X))$, hence a homeomorphism.
\end{proof}

\begin{proof}[Proof of Theorem~\ref{th:deep-spectrum}]
Start with the real-wave and fiber estimates on $h\ge1$. The interior point of Proposition~\ref{prop:deep-quadratic} for order $2$ and the transport circle of Section~\ref{sec:deepcircle} give open neighborhoods of $q=e^{-2h}=0$. Take $0<q_\dagger\le e^{-2}$ so both apply on $[0,q_\dagger]$ and put $h_d=-\tfrac12\log q_\dagger$.

Take $h_*=h_d$. The fiber estimates in Section~\ref{sec:operator} and the reductions in Sections~\ref{sec:two-mode}--\ref{sec:origin} apply throughout this range. For the lower bound $c\ee^2$, combine the local height formula in Section~\ref{sec:ordinary-bands} with Proposition~\ref{prop:deep-quadratic}. The normalization in Section~\ref{sec:physical-branch} and Corollary~\ref{cor:deep-inverse} supply the geometric hypotheses of Theorem~\ref{th:coupling} without interval calculations.

The proof of Theorem~\ref{th:main} now applies with these two inputs. Choose $\ee_d$ to be the minimum of the resulting positive thresholds.
\end{proof}

The quadratic lower bound in Theorem~\ref{th:main} concerns the maximum over $X$. At infinite depth the section at $X=0$ has a different leading order.

\begin{corollary}
At infinite depth and sufficiently small positive amplitude, only order three attains the boundary at $X=0$, and
\[ \mathcal H_\infty(0)=\frac{75}{128}\ee^3+O(\ee^5). \]
\end{corollary}

\begin{proof}
In Section~\ref{sec:ordinary-bands} take $p=3$ and $I\Subset(-1,1)$ with $0$ interior. Reflection and strict monotonicity give $k=-3/2$. Both positive dispersion frequencies are $3/2$, so $\beta=45/16$, $\alpha=3\sqrt5/4$ and $\mu=1/2\bmod 1$. This differs from the co-periodic collision of \cite{CNS} with $\mu=0$. At $\omega=0$ the flat entries are $(k+j)^2-\sqrt{(k+j)^2+\beta}$, $j=0,3$.

Their Jacobian in $(k,\beta)$ is $J_{\rm c}$ with
\[
 J_{\rm c}=\begin{pmatrix}-7/3&-2/9\\7/3&-2/9\end{pmatrix},\ \det J_{\rm c}=\frac{28}{27}.
\]
Both intervening diagonals equal $-3/2$. The center therefore varies analytically by the implicit function theorem.

Let $x=(\ee/2)e^{iz}$. Keep maximal positive shifts and write $Z=z-iC$. With $\delta=x\partial_x$, Bernoulli gives $1+2\delta W=(1-2W)^{-1}$, hence $W=xe^{2W}$ by integration. Substitution in the formula for $m$ gives $m=1-2W$ and $C=W=x+2x^2+6x^3+O(x^4)$. Set $T=x\partial_x W$, so $\partial_z W=iT$, and put $P=1+T$, $k_j=j-3/2$, $\nu_j=\sqrt{k_j^2+45/16}$, $f_j=\exp((k_j+\nu_j)W)$.

For $i,j$ use $[x^n]$ for the coefficient of $x^n$, zero for $n<0$. Take $[x^{i-j}]\big((k_j+x\partial_x)m(k_j+x\partial_x)f_j-(\nu_jP+k_jT)f_j\big)$ as entry $(i,j)$ of the harmonic extension matrix $B_{\rm col}$. Since the trace matrix $F=([x^{i-j}]f_j)_{i,j=0}^3$ is unit lower triangular, the pencil on traces is
\[
 B_{\rm col}F^{-1}=\begin{pmatrix}
 0&0&0&0\\
 -21/8&-3/2&0&0\\
 -33/64&-3/4&-3/2&0\\
 1863/128&-33/64&-21/8&0
 \end{pmatrix}.
\]
Eliminating the two interior modes gives a column starting with $(1,-7/4,17/32)$, leaving $225/16$. Eliminating directly in $B_{\rm col}$ gives $(1,-5/2,15/8)$ with the same residual since the first coordinate is fixed and the last column vanishes. The normalization $x=(\ee/2)e^{iz}$ contributes a factor $1/8$ to the cubic coefficient. Half-period translation fixes both diagonals, so the center is even with displacement $O(\ee^2)$. The off-diagonal entry is odd of order at least three. Evaluating at the displaced center changes it only at fifth order, giving $b_c=225\ee^3/128+O(\ee^5)$. In \eqref{eq:local-height} divide by
$2\sqrt{f_\infty(r_1)f_\infty(r_2)}=3$ to obtain the stated height.

It remains to exclude competing orders. Choose $M$ so large that \eqref{eq:upper} gives $O(\ee^4)$ for $\alpha\ge M$. If the same bound failed on the remaining compact set outside our neighborhood, a sequence with unbounded $Y/\ee^4$ would converge along a subsequence to a flat multiple root. Section~\ref{sec:origin} excludes the origin by reality of fast roots and the slow cone estimate. At ordinary collisions reflection and monotonicity force $k=-p/2$. Order $p=2$ returns to the origin. For $p\ge4$ Theorem~\ref{th:compact} gives $O(\ee^4)$,
while $p=3$ returns to the interior of the chosen ball and contour. Thus every competing order gives strictly smaller growth. This proves uniqueness of the order without asserting uniqueness of the maximizing fiber.
\end{proof}

\section*{Funding}
This work was supported by the National Natural Science Foundation of China (Grant No.~12471176).

\clearpage
\appendix

\section{Rational coefficients for the shallow-water calculation}\label{sec:rational-inputs}
The table lists the nonzero coefficients $p_{dk}$ of $a^d\omega(z)^k$ in the polynomial $U$ of Section~\ref{sec:shallow}. Its residual bounds enter the continuation estimates in Section~\ref{sec:reflection-bounds}.
\begin{center}
\fontsize{9}{10.6}\selectfont
\setlength{\tabcolsep}{2.4pt}
\begin{tabular}[t]{@{}rrr@{}}\hline
$d$&$k$&$p_{dk}$\\\hline
1&1&\texttt{4/3}\\
2&1&\texttt{1/3}\\
2&2&\texttt{16/9}\\
3&1&\texttt{-16/405}\\
3&2&\texttt{328/405}\\
3&3&\texttt{1472/405}\\
4&1&\texttt{212/10125}\\
4&2&\texttt{1447/30375}\\
4&3&\texttt{73328/30375}\\
4&4&\texttt{265984/30375}\\
5&1&\texttt{-196793/13395375}\\
5&2&\texttt{2194/893025}\\
5&3&\texttt{655132/1488375}\\
5&4&\texttt{103191808/13395375}\\
5&5&\texttt{34468864/1488375}\\
6&1&\texttt{43670831/4018612500}\\
6&2&\texttt{-10025009/2009306250}\\
6&3&\texttt{3838087/1004653125}\\
6&4&\texttt{2277697376/1004653125}\\
6&5&\texttt{5092456192/200930625}\\
6&6&\texttt{13028593664/200930625}\\
7&1&\texttt{-85973263412/10443369234375}\\
7&2&\texttt{44190317792/10443369234375}\\
7&3&\texttt{-11344191248/10443369234375}\\
7&4&\texttt{1961541735856/10443369234375}\\
7&5&\texttt{21559288379008/2088673846875}\\
7&6&\texttt{18200424515584/213129984375}\\
7&7&\texttt{94298877607936/497303296875}\\
8&1&\texttt{159976934707/25141444453125}\\
8&2&\texttt{-1969502622721/581844857343750}\\
8&3&\texttt{487051573121/2036457000703125}\\
8&4&\texttt{1874052341533/2036457000703125}\\
8&5&\texttt{633374292380384/407291400140625}\\
\hline\end{tabular}\hfill
\begin{tabular}[t]{@{}rrr@{}}\hline
$d$&$k$&$p_{dk}$\\\hline
8&6&\texttt{3533928447881984/81458280028125}\\
8&7&\texttt{16772745486381056/58184485734375}\\
8&8&\texttt{2198275847421952/3878965715625}\\
9&1&\texttt{-40436939072670401/8064369722784375000}\\
9&2&\texttt{25498465600512197/9408431343248437500}\\
9&3&\texttt{-273294543519502/2352107835812109375}\\
9&4&\texttt{-41572476064587518/7056323507436328125}\\
9&5&\texttt{29956601798802716/156807189054140625}\\
9&6&\texttt{183878011431599872/16000733576953125}\\
9&7&\texttt{191073096294579024896/1008046215348046875}\\
9&8&\texttt{3370924483593109504/3289661308828125}\\
9&9&\texttt{76381943802893172736/42765597014765625}\\
10&1&\texttt{441443744854982279/109675428229867500000}\\
10&2&\texttt{-63087825144613734019/28789799910340218750000}\\
10&3&\texttt{52981651835845561/719744997758505468750}\\
10&4&\texttt{302502256873917509/57122618869722656250}\\
10&5&\texttt{-304635206575159982303/1799362494396263671875}\\
10&6&\texttt{-2938724622747778740016/1799362494396263671875}\\
10&7&\texttt{2266952026284330804992/85683928304583984375}\\
10&8&\texttt{1012336609864216018337792/1799362494396263671875}\\
10&9&\texttt{96937623009514156392448/32715681716295703125}\\
10&10&\texttt{89512865362118796378112/18175378731275390625}\\
11&1&\texttt{-920351714044887378009401/279998797753002589980468750}\\
11&2&\texttt{250879214299086181909663/139999398876501294990234375}\\
11&3&\texttt{-4751694476110636836487/139999398876501294990234375}\\
11&4&\texttt{-667417705568707220360186/139999398876501294990234375}\\
11&5&\texttt{5778445795782639399824608/27999879775300258998046875}\\
11&6&\texttt{110741573508503038406839672/19999914125214470712890625}\\
11&7&\texttt{41416542118948671855069248/408161512759478994140625}\\
11&8&\texttt{31259009991186110912199139328/27999879775300258998046875}\\
11&9&\texttt{4889497640326378764173312/689227809853544836875}\\
11&10&\texttt{71120780069323649901395968/3107989763048091796875}\\
11&11&\texttt{8131168231692796166144/281903833383046875}\\
\hline\end{tabular}\end{center}

\section*{DATA AVAILABILITY STATEMENT}
The data and computational materials that support the findings of this study are available from the corresponding author upon reasonable request.


\clearpage
\begin{thebibliography}{99}
\setlength{\itemsep}{2pt}
\bibitem{Berti} M. Berti.
\emph{Long time dynamics of space periodic water waves}.
\href{https://doi.org/10.1137/25M1802547}{Proc. Int. Congr. Math. 2026, vol. 5, 213--233}.
\href{https://arxiv.org/pdf/2512.22115\string#page=16}{arXiv:2512.22115}, \S~3.4, $P_{3,3}$.
\bibitem{McLean} J. W. McLean.
\emph{Instabilities of finite-amplitude water waves}.
\href{https://doi.org/10.1017/S0022112082000172}{J. Fluid Mech. \textbf{114} (1982), 315--330}.
\bibitem{BM} T. J. Bridges and A. Mielke.
\emph{A proof of the Benjamin--Feir instability}.
\href{https://doi.org/10.1007/BF00376815}{Arch. Rational Mech. Anal. \textbf{133} (1995), 145--198}.
\bibitem{DO} B. Deconinck and K. Oliveras.
\emph{The instability of periodic surface gravity waves}.
\href{https://doi.org/10.1017/S0022112011000073}{J. Fluid Mech. \textbf{675} (2011), 141--167}.
\bibitem{BMV} M. Berti, A. Maspero and P. Ventura.
\emph{First isola of modulational instability of Stokes waves in deep water}.
\href{https://arxiv.org/abs/2401.14689}{arXiv:2401.14689}.
\bibitem{BCMV} M. Berti, L. Corsi, A. Maspero and P. Ventura.
\emph{Infinitely many isolas of modulational instability for Stokes waves}.
\href{https://arxiv.org/abs/2405.05854}{arXiv:2405.05854}.
\bibitem{RSY} L. M. Rodrigues, C. Sun and Z. Yang.
\emph{Spectral instability of finite-depth Stokes waves of arbitrary amplitude}.
\href{https://arxiv.org/abs/2612.24996}{arXiv:2612.24996}.
\bibitem{CNS} R. P. Creedon, H. Q. Nguyen and W. A. Strauss.
\emph{Proof of the transverse instability of Stokes waves}.
\href{https://doi.org/10.1007/s40818-024-00188-7}{Ann. PDE \textbf{11} (2025), article 4}.
\href{https://arxiv.org/abs/2312.08469}{arXiv:2312.08469}.
\bibitem{CNSfinite} R. P. Creedon, H. Q. Nguyen and W. A. Strauss.
\emph{Transverse Instability of Stokes Waves at Finite Depth}.
\href{https://doi.org/10.1137/24M1684372}{SIAM J. Math. Anal. \textbf{58} (2026), 661--697}.
\href{https://arxiv.org/abs/2408.07169}{arXiv:2408.07169}.
\bibitem{JRSY} Z. Jiao, L. M. Rodrigues, C. Sun and Z. Yang.
\emph{Small-amplitude finite-depth Stokes waves are transversally unstable}.
\href{https://doi.org/10.1007/s00220-025-05428-w}{Comm. Math. Phys. \textbf{406} (2025), article 255}.
\href{https://arxiv.org/abs/2409.01663}{arXiv:2409.01663}.
\bibitem{BMR} M. Berti, A. Maspero and A. M. Radakovic.
\emph{McLean resonances and 3d spectral instability of Stokes waves}.
\href{https://arxiv.org/abs/2607.01939}{arXiv:2607.01939}.
\bibitem{Lannes} D. Lannes.
\emph{The Water Waves Problem: Mathematical Analysis and Asymptotics}.
\href{https://doi.org/10.1090/surv/188}{Mathematical Surveys and Monographs 188}, AMS, 2013.
\end{thebibliography}
\end{document}